\documentclass[11pt,a4paper]{article}
\usepackage[margin=30mm]{geometry}
\usepackage{amsmath,amssymb,amsthm,mathtools}
\mathtoolsset{showonlyrefs=true}
\usepackage{microtype}
\usepackage{mathrsfs}
\usepackage[T1]{fontenc}
\usepackage{lmodern}
\usepackage{enumitem}
\usepackage{cite}
\usepackage[
      colorlinks=true,
      linkcolor=blue,
      citecolor=blue,
      urlcolor=blue
]{hyperref}
\numberwithin{equation}{section}
\newtheorem{theorem}{Theorem}[section]
\newtheorem{lemma}[theorem]{Lemma}
\newtheorem{proposition}[theorem]{Proposition}
\newtheorem{corollary}[theorem]{Corollary}
\theoremstyle{definition}
\newtheorem{definition}[theorem]{Definition}
\theoremstyle{remark}
\newtheorem{remark}[theorem]{Remark}

\newcommand{\R}{\mathbb R}

\newcommand{\C}{\mathbb C}
\newcommand{\Z}{\mathbb Z}
\newcommand{\cC}{\mathcal C}
\newcommand{\cR}{\mathcal R}
\newcommand{\cP}{\mathcal P}
\newcommand{\cQ}{\mathcal Q}
\newcommand{\bD}{\mathbb D}
\newcommand{\curl}{\operatorname{curl}}
\newcommand{\Imm}{\operatorname{Im}}
\newcommand{\fb}{\mathfrak b}
\newcommand{\erad}{e_{\mathrm{rad}}}
\newcommand{\Per}{\operatorname{Per}}
\newcommand{\cH}{\mathcal H^1}
\newcommand{\loc}{\mathrm{loc}}
\newcommand{\supp}{\operatorname{supp}}
\newcommand{\dd}{\,\mathrm{d}}
\theoremstyle{plain}
\newtheorem{theoremA}{Theorem}

\begin{document}

\title{
      Uniqueness and Axial Symmetry of Degree-One Minimizers for the Magnetic Ginzburg--Landau Energy
}

\author{
      {\Large Kazuya Murakami}\thanks{
            Department of Physics, Keio University, Yokohama 223-8533, Japan. 
            \newline\hspace*{1.5em}
            E-mail: \texttt{kazuyamurakami@keio.jp}
      }
}

\thispagestyle{empty}
\maketitle
\begin{abstract}
      We study the magnetic Ginzburg--Landau model (also known as the Abelian--Higgs model) on \(\mathbb R^2\).
      For every coupling constant \(\lambda>0\), we prove that the degree-one axisymmetric vortex is the unique global minimizer among all finite-energy configurations of winding number one, up to translations and gauge transformations.
      The proof is based on a magnetic extension of the quantitative P\'olya--Szeg\H{o} inequality, which allows us to compare a given configuration with an axisymmetric one obtained by rearranging the modulus of the scalar field.
      The equality case yields the axial symmetry of all minimizers.
\end{abstract}

\setcounter{tocdepth}{1}
\tableofcontents

\section{Introduction}\label{sec:intro}

\subsection{The model and background}
The magnetic Ginzburg--Landau model in superconductivity and the Abelian--Higgs model in gauge theory share the same static energy functional \cite{GL,Ab,NO}.
The model involves a complex scalar field coupled to a \(U(1)\) gauge field.
In two spatial dimensions, the energy functional is given by
\begin{align}
      E_\lambda(\phi,A) = 
      \int_{\R^2} \left\{
            \frac{1}{2}|D_A\phi|^2 + \frac{1}{2} B^2 + \frac{\lambda}{8}(1-|\phi|^2)^2
      \right\}\dd x,
      \label{eq:E}
\end{align}
where \(\lambda>0\) is the coupling constant, \(\phi : \R^2 \to \C\) is a complex scalar field, and \(A : \R^2 \to \R^2\) is a vector potential.
Here
\begin{align}
      D_A\phi := \nabla\phi - iA\phi
\end{align}
is the covariant derivative, and
\begin{align}
      B := \curl A = \partial_1 A_2 - \partial_2 A_1
\end{align}
is the magnetic field.
In this normalization, the regimes \(0<\lambda<1\) and \(\lambda>1\) correspond to type-I and type-II superconductivity, respectively.

A fundamental property of the model is its invariance under gauge transformations.
For a real-valued function \(\chi\) on \(\R^2\), the gauge transformation is defined by
\begin{align}
      (\phi, A) \longmapsto (\phi^\chi, A^\chi) := (e^{i\chi}\phi, A + \nabla\chi).
      \label{eq:gauge}
\end{align}
Under this transformation, the covariant derivative transforms as
\begin{align}
      D_{A^\chi}\phi^\chi = e^{i\chi} D_A\phi,
\end{align}
and hence
\begin{align}
      E_\lambda(\phi^\chi, A^\chi) = E_\lambda(\phi, A).
\end{align}
The energy is also invariant under translations and rotations of the plane.

Critical points of \(E_\lambda\) satisfy the static equations of motion and are therefore of physical interest.
The constant configurations
\begin{align}
      (\phi, A) = (e^{i\alpha}, 0), \qquad \alpha\in \R,
\end{align}
are trivial critical points with zero energy.
By gauge invariance, all configurations of the form
\begin{align}
      (\phi, A) = (e^{i(\alpha + \chi)}, \nabla\chi)
\end{align}
are also critical points with zero energy.
These configurations represent the vacuum state of the model.
In this paper, we study nontrivial finite-energy critical points of \(E_\lambda\), known as vortex solutions.

An important feature of finite-energy configurations is that they carry an integer-valued topological invariant, called the winding number or vortex number.
For continuous configurations satisfying \(|\phi(x)| \to 1\) as \(|x| \to \infty\), the winding number is given by
\begin{align}
      N(\phi, A) =  \deg\left(
            \left.\frac{\phi}{|\phi|}\right|_{\partial\bD_R}
      \right) \in \Z
\end{align}
for any sufficiently large \(R\), where \(\bD_R := \{x\in\R^2 \mid |x|<R\}\).
For general finite-energy configurations, however, the pointwise convergence \(|\phi(x)|\to1\) at infinity need not hold.
Nevertheless, a well-defined integer winding number can be associated with such configurations \cite{Ri,CJ}.
It agrees with the topological degree of \(\phi/|\phi|\) on suitably chosen large circles on which \(|\phi|\) is bounded away from zero.
A precise definition and its basic properties are given in Section~\ref{sec:class};
see in particular Lemma~\ref{lem:circle}.

The case \(\lambda=1\), known as the critical coupling or self-dual coupling, is particularly well understood.
At this coupling, the energy admits the Bogomolny decomposition \cite{Bo}:
\begin{align}
      E_1(\phi,A) = \pi N + \frac{1}{2}\int_{\R^2} \left\{
            |(D_1 + iD_2)\phi|^2 +  \left(B - \frac{1 - |\phi|^2}{2}\right)^2
      \right\}\dd x,
\end{align}
where \(N>0\) is the winding number of the finite-energy configuration \((\phi,A)\), and \(D_j := \partial_j - iA_j\) for \(j=1,2\).
In particular,
\begin{align}
      E_1(\phi, A) \geq \pi N,
\end{align}
and equality holds if and only if
\begin{equation}\label{eq:Bogomolny-equations}
      \begin{cases}
            (D_1 + iD_2)\phi = 0,\\[2mm]
            B = \dfrac{1-|\phi|^2}{2}.
      \end{cases}
\end{equation}
These first-order equations are called the Bogomolny equations.
Every finite-energy solution of \eqref{eq:Bogomolny-equations} minimizes the energy within its winding-number class and is therefore a solution of the second-order Euler--Lagrange equations.
As shown by Taubes \cite{T1}, any choice of \(N\) points in \(\R^2\), with repetitions allowed, determines a unique solution of the Bogomolny equations, up to gauge transformations, whose scalar field vanishes precisely at these points to orders given by their multiplicities.
Conversely, Taubes also proved that a smooth finite-energy configuration with positive winding number necessarily satisfies the Bogomolny equations if it solves the second-order Euler--Lagrange equations \cite{T2}; see also \cite{JT}.
These results imply, in particular, that at \(\lambda=1\) the degree-one vortex solution is unique up to gauge transformations and translations.

For \(\lambda\neq1\), the reduction to the first-order Bogomolny equations is no longer available.
The existence, uniqueness, and qualitative properties of vortex solutions must therefore be studied through the second-order Euler--Lagrange equations or directly through the energy functional.
For general positive coupling constants, much attention has been devoted to axisymmetric vortex solutions.
Plohr \cite{Pl} established detailed asymptotic properties of the radial profiles at infinity.
Using variational methods, Berger and Chen \cite{BC} proved the existence of axisymmetric vortices for every positive coupling constant and every positive integer winding number.
The uniqueness of axisymmetric vortex solutions was established by Clemons \cite{Cl} for coupling constants sufficiently close to \(1\).
Alama, Bronsard, and Giorgi \cite{ABG} subsequently proved uniqueness of positive
axisymmetric solutions of winding number \(N\) under the condition \(\lambda\geq4N^2\).
More recently, the author \cite{Mu} established the uniqueness of axisymmetric vortex solutions for every positive coupling constant and every positive integer winding number.
Thus the existence and uniqueness of vortex solutions within the axisymmetric class are now established for the entire range \(\lambda>0\).

In this paper, we address the question of whether the degree-one axisymmetric vortex minimizes the energy among all configurations with winding number \(N=1\), without any symmetry assumption.
Gustafson and Sigal \cite{GS} established the linear stability, and hence local minimality, of axisymmetric vortices of winding number \(N=\pm1\) for every \(\lambda>0\).
They also showed that axisymmetric vortices with \(|N|\geq2\) are linearly stable for \(0<\lambda<1\) and unstable for \(\lambda>1\).
The global minimality of the degree-one vortex, however, is a more delicate problem.
Rivi\`ere \cite[Theorem I.2]{Ri} proved that, for sufficiently large \(\lambda\), the degree-one axisymmetric vortex is the unique global minimizer in the degree-one class, up to gauge transformations and translations.
Czubak and Jerrard \cite[Theorem 4.1]{CJ} established the existence of a minimizer in the degree-one class for \(1/5<\lambda<5\).
For \(\lambda>1\) sufficiently close to \(1\), Wei and Wu \cite[Theorem 1.1]{WW} showed that any classical solution of positive winding number that is a nontrivial least-energy minimizer is the degree-one axisymmetric vortex up to gauge transformations and translations.

In the present paper, we prove that, for every \(\lambda>0\), the degree-one axisymmetric vortex is the unique global minimizer of \(E_\lambda\) among all finite-energy configurations with winding number \(N=1\), up to gauge transformations and translations.
The precise statement is given in Theorem~\ref{thm:mainresult}.

\subsection{Axisymmetric vortices}
\label{sec:axisymmetric}
In this subsection, we introduce the definition of axisymmetric vortex solutions and recall their existence and uniqueness.

Let \((r,\theta)\) be polar coordinates about the origin.
For a positive integer \(n\geq1\), we consider the axisymmetric ansatz
\begin{equation}\label{eq:ansatz}
      \phi = f(r)e^{in\theta}, \qquad
      A = na(r)\nabla\theta,
\end{equation}
where \(f\) and \(a\) are real-valued functions of \(r\), and
\begin{align}
      \nabla\theta = \frac{1}{r}e_\theta, \qquad
      e_\theta = (-\sin\theta, \cos\theta).
\end{align}
Motivated by regularity at the origin and the finite-energy condition, we impose the boundary conditions
\begin{equation}\label{eq:radBC}
      \lim_{r\downarrow0}(f(r),a(r)) = (0,0), \qquad
      \lim_{r\to\infty}(f(r),a(r)) = (1,1).
\end{equation}
Substituting the ansatz \eqref{eq:ansatz} into the energy functional \eqref{eq:E}, we obtain
\begin{align}
      E_\lambda(\phi, A) = \mathcal E_{\lambda, n}(f, a),
\end{align}
where the reduced energy functional is given by
\begin{equation}\label{eq:radenergy}
      \mathcal E_{\lambda,n}(f,a) := 2\pi\int_0^\infty \left\{
            \frac{1}{2} f'^2 + \frac{n^2(1-a)^2f^2}{2r^2} + \frac{n^2a'^2}{2r^2} + \frac{\lambda}{8}(1-f^2)^2
      \right\}r\dd r.
\end{equation}
Under the ansatz \eqref{eq:ansatz}, the Euler--Lagrange equations of \(E_\lambda\) reduce to
\begin{equation}\label{eq:radEL}
      \begin{aligned}
            f'' + \frac{f'}{r} &= \left(\frac{n^2(1-a)^2}{r^2} - \frac{\lambda}{2}(1-f^2)\right)f,\\
            \left(\frac{a'}{r}\right)' &= -\frac{f^2(1-a)}{r}.
      \end{aligned}
\end{equation}
These coincide with the Euler--Lagrange equations of the reduced functional \eqref{eq:radenergy}.
\begin{definition}[Radial solutions]
      A pair \((f,a) \in C^2((0,\infty); \R)^2\) is called a radial solution if it satisfies the equations \eqref{eq:radEL} and the boundary conditions \eqref{eq:radBC}.
      The corresponding configuration \eqref{eq:ansatz} is called an axisymmetric vortex solution of winding number \(n\).
\end{definition}
We now recall the existence and uniqueness results for radial solutions.
To state the existence theorem of Berger and Chen \cite{BC}, we introduce the function classes
\begin{align}
      \mathcal F &:= \left\{
            f\in H^1_{\loc}((0,\infty);\R) \, \middle|\, 
            f\geq0,\, \int_0^\infty \left(f'^2+(1-f)^2\right)r\dd r < \infty
      \right\},\\
      \mathcal A &:= \left\{
            a\in H^1_{\loc}((0,\infty);\R) \, \middle|\,
            \int_0^R \frac{a^2}{r}\dd r < \infty \quad\text{for all }R>0,\, 
            \int_0^\infty \frac{a'^2}{r}\dd r < \infty
      \right\}.
\end{align}
Note that \(\mathcal F\times\mathcal A\) contains pairs with finite reduced energy.
For instance, the profiles
\begin{align}
    f(r) = \min\{r,1\},\qquad
    a(r) = \min\{r^2,1\}
\end{align}
belong to \(\mathcal F\times\mathcal A\) and satisfy \(\mathcal E_{\lambda,n}(f,a)<\infty\).

\begin{theorem}[{Berger--Chen \cite{BC}}]
      \label{thm:BC}
      For every \(n\geq1\) and \(\lambda>0\), there exists a minimizer \((f,a)\in\mathcal F\times\mathcal A\) of the reduced energy functional \(\mathcal E_{\lambda,n}\).
      Moreover, this minimizer satisfies the equations \eqref{eq:radEL} in the weak sense and the boundary conditions \eqref{eq:radBC}.
\end{theorem}
By standard regularity theory for ordinary differential equations, the minimizing pair obtained in Theorem~\ref{thm:BC} belongs to \(C^2((0,\infty);\R)^2\) and is therefore a radial solution in the above sense.

The uniqueness of radial solutions for arbitrary positive coupling constants was established by the author in \cite{Mu}.
\begin{theorem}[\cite{Mu}, Theorem A and Lemmas 2.1 and 2.2(i)]
\label{thm:Mu}
      For every \(n\geq1\) and \(\lambda>0\), there exists a unique radial solution \((f, a)\).
      Moreover, its profiles satisfy
      \begin{align}
            0 < f(r) < 1, \qquad
            f'(r) > 0, \qquad
            0 < a(r) < 1,\qquad
            a'(r) > 0
      \end{align}
      for every \(r>0\), and
      \begin{align}
            f(r) &= O(r^n),&
            f'(r) &= O(r^{n-1}),\\
            a(r) &= O(r^2),&
            a'(r) &= O(r)
      \end{align}
      as \(r\downarrow0\).
\end{theorem}
In particular, the minimizing solution obtained in Theorem~\ref{thm:BC} coincides with the unique radial solution in Theorem~\ref{thm:Mu}.
For \(n=1\), we denote this solution by \((f_\lambda,a_\lambda)\).
In particular,
\begin{align}\label{eq:radminimum}
      \mathcal E_{\lambda,1}(f_\lambda,a_\lambda)
      = \min_{(f,a)\in\mathcal F\times\mathcal A} \mathcal E_{\lambda,1}(f,a)
      < \infty.
\end{align}
We denote the corresponding axisymmetric vortex by
\begin{align}
      V_\lambda = (\phi_\lambda, A_\lambda)
      := \bigl(f_\lambda(r)e^{i\theta}, a_\lambda(r)\nabla\theta\bigr).
\end{align}

\subsection{Main result}
Let \(\widetilde{\cC}^{\,1}\) denote the class of finite-energy configurations of degree one, defined precisely in Section~\ref{sec:class}.
Our main result is the following.
\begin{theoremA}\label{thm:mainresult}
      For every \(\lambda>0\), the axisymmetric vortex \(V_\lambda\) is the unique minimizer of \(E_\lambda\) over \(\widetilde{\cC}^{\,1}\), up to gauge transformations and translations.

      More precisely, a configuration \((\phi, A) \in \widetilde{\cC}^{\,1}\) is a minimizer if and only if there exist \(z\in\R^2\) and \(\chi\in H^1_{\loc}(\R^2;\R)\) such that
      \begin{align}
            \phi(x) = e^{i\chi(x)}\phi_\lambda(x-z), \qquad
            A(x) = A_\lambda(x-z) + \nabla\chi(x)
      \end{align}
      for almost every \(x\in\R^2\).
\end{theoremA}

\paragraph{Outline of the proof.}
The main idea is to rearrange the modulus \(\rho=|\phi|\) into a radially nondecreasing function \(\rho^\#\) whose sublevel sets have the same Lebesgue measures as those of \(\rho\).
This rearrangement preserves the potential energy and does not increase the Dirichlet energy.
The main difficulty is to control the magnetic and current contributions, since rearrangement of the modulus alone does not directly provide a lower bound for these terms.
We overcome this difficulty by deriving a lower bound for the magnetic and current energy in terms of the modulus and the local degrees, and combining it with a quantitative P\'olya--Szeg\H{o} inequality.
The resulting energy comparison also provides the equality conditions needed to characterize all minimizers.

In Section~\ref{sec:class}, we give precise definitions of the configuration classes appearing in the statement of the main theorem and introduce the notion of degree.
We also show that the minimization problem can be restricted to a class of configurations with additional regularity.
In Section~\ref{sec:dual}, we derive a lower bound for the magnetic and current energy in terms of the modulus and the local degrees.
In Section~\ref{sec:unwind}, we prove an \emph{unwinding inequality} that allows us to select a zero \(z_0\) at which a unit degree can be concentrated without increasing the lower-bound quantity.
In Section~\ref{sec:rearr}, we construct the radial rearrangement and an associated axisymmetric comparison configuration.
In Section~\ref{sec:cal}, we construct a Lipschitz function with convex sublevel sets, which we call the \emph{calibrated distance}, and establish geometric estimates for these sets.
In Section~\ref{sec:main-ineq}, we combine these estimates with the lower bound for the magnetic and current energy to establish a magnetic extension of the quantitative P\'olya--Szeg\H{o} inequality (Corollary~\ref{cor:mps}).
We also characterize the equality case.
In Section~\ref{sec:approx}, we extend the comparison inequality to general configurations by approximation.
Finally, in Section~\ref{sec:minimizers}, we prove the existence and characterize all global minimizers, showing that every global minimizer is gauge equivalent to a translate of the axisymmetric vortex \(V_\lambda\).

\paragraph{Notation.}
For \(z\in\R^2\) and \(r>0\), we denote by \(\bD_r(z)\) the open disk of radius \(r\) centered at \(z\), and write \(\bD_r:=\bD_r(0)\).
For a set \(S\subset\R^2\), we denote its interior and closure by \(\operatorname{int}S\) and \(\overline S\), respectively, and its topological boundary by
\(\partial S:=\overline S\setminus\operatorname{int}S\).

For a measurable set \(S\subset\R^2\), we denote its Lebesgue measure by \(|S|\) and its perimeter in the sense of De Giorgi by \(\Per(S)\); see, e.g., \cite{AFP}.
We denote the indicator function of \(S\) by \(\mathbf 1_S\), and the one-dimensional Hausdorff measure by \(\cH\).

For an open set \(\Omega\subset\R^n\), \(C_c^\infty(\Omega)\) denotes the space of smooth compactly supported functions on \(\Omega\), and \(\mathcal D'(\Omega)\) denotes the space of distributions on \(\Omega\), that is, the continuous dual of \(C_c^\infty(\Omega)\).

For \(X,Y\in\R^2\), we set
\begin{align}
      X \times Y := X_1Y_2-X_2Y_1.
\end{align}
For a function \(v:\R^2\to\R\), we write
\begin{align}
      \nabla^\perp v := (-\partial_2v,\partial_1v).
\end{align}
We denote the unit circle in \(\R^2\) by
\begin{align}
      S^1 := \{\omega = (\omega_1,\omega_2)\in\R^2 \mid \omega_1^2 + \omega_2^2 = 1\},
\end{align}
and its arc-length measure by \(d\omega\).
For \(\omega\in S^1\), we set \(\omega^\perp := (-\omega_2,\omega_1)\).

For \(t\in\R\), we set
\begin{align}
      t_+ := \max\{t,0\}, \qquad
      t_- := \max\{-t,0\}.
\end{align}

\section{Configuration classes and degree}\label{sec:class}
Throughout the paper, \(\lambda>0\) is fixed unless otherwise stated.
We first introduce the configuration classes and define the degree of a finite-energy configuration following Czubak and Jerrard \cite{CJ}.
See also Rivière \cite[Section II]{Ri} for an earlier approach to defining the degree.
\begin{definition}[Configuration classes]\label{def:class}
      Let \(\widetilde{\cC}\) be the set of pairs \((\phi,A)\) such that
      \begin{align}
            &\phi \in H^1_{\loc}(\R^2; \C), \qquad
            A \in L^2_{\loc}(\R^2; \R^2),\\
            &D_A\phi \in L^2(\R^2; \C^2), \qquad
            B = \curl A \in L^2(\R^2), \qquad
            1 - |\phi|^2 \in L^2(\R^2).
      \end{align}
      Here \(D_A\phi\) and \(\curl A\) are understood in the distributional sense.
      We define
      \begin{align}
            \cC := \{(\phi, A) \in \widetilde{\cC} \, \mid\, |\phi|\leq1\text{ a.e. in }\R^2\}.
      \end{align}
\end{definition}
Let
\begin{align}
    \mathscr E := \frac{1}{2}|D_A\phi|^2 + \frac{1}{2}B^2 + \frac{\lambda}{8}(1 - |\phi|^2)^2
\end{align}
be the energy density.
By definition, \(\mathscr E\in L^1(\R^2)\) for every \((\phi,A)\in\widetilde{\cC}\).
The class \(\cC\) is invariant under translations and under the gauge transformations \eqref{eq:gauge} with \(\chi\in H^1_{\loc}(\R^2;\R)\).
By the product and chain rules for weak derivatives,
we have
\begin{align}
    \nabla(e^{i\chi}\phi)
    = e^{i\chi}\nabla\phi
    + i e^{i\chi}\phi\nabla\chi.
\end{align}
Since \(|e^{i\chi}|=1\) and \(|\phi|\leq1\),
both terms on the right-hand side belong to
\(L^2_{\mathrm{loc}}\).
Hence \(e^{i\chi}\phi\in H^1_{\mathrm{loc}}\).
Moreover,
\begin{align}
    D_{A+\nabla\chi}(e^{i\chi}\phi)
    = e^{i\chi}D_A\phi.
\end{align}
On \(\widetilde{\cC}\), gauge transformations are understood between admissible configurations.
We will remove the constraint on \(|\phi|\) at the end of this section.

\begin{definition}[Degree]
      For \((\phi,A)\in\cC\), define
      \begin{align}
            \fb := B(1-|\phi|^2) + 2\Imm(\overline{D_1\phi}\,D_2\phi), \qquad
            N(\phi, A) := \frac{1}{2\pi}\int_{\R^2}\fb\dd x.
            \label{eq:degree}
      \end{align}
      Here \(D_j := \partial_j - iA_j\) for \(j=1,2\).
\end{definition}
By the triangle inequality and Young's inequality,
\begin{align}
    |\fb| &\leq |B|(1 - |\phi|^2) + 2|D_1\phi||D_2\phi|\\
    &\leq \frac{1}{2} B^2 + \frac{1}{2}(1 - |\phi|^2)^2 + |D_A\phi|^2\\
    &\leq \left(3 + \frac{4}{\lambda}\right)\mathscr E.
    \label{eq:vorticitybound}
\end{align}
Since \(\mathscr E\in L^1(\R^2)\), we have \(\fb\in L^1(\R^2)\).
Thus the degree \(N(\phi, A)\) is well defined.
Both \(\fb\) and \(N(\phi, A)\) are gauge invariant.
Moreover, \(N(\phi, A)\) is invariant under translations.

For \((\phi,A)\in\cC\), we define the vector field
\begin{align}
    j := \Imm(\bar\phi D_A\phi),
\end{align}
which is called the current.
The following lemma gives a representation of \(\fb\) in terms of \(B\) and \(j\).

\begin{lemma}\label{lem:vorticity}
    Let \((\phi,A)\in\cC\).
    Then \(j\in L^2(\R^2;\R^2)\) and
    \begin{align}\label{eq:bj}
        \fb = B + \curl j
        \quad\text{in }\mathcal D'(\R^2).
    \end{align}
\end{lemma}
\begin{proof}
      Since \(|\phi|\leq1\), we have
      \begin{align}
      |j|\leq|\phi||D_A\phi|\leq|D_A\phi|.
      \end{align}
      Thus \(j\in L^2(\R^2;\R^2)\).

      For smooth configurations, \eqref{eq:bj}
      follows by direct calculation.
      For general configurations in \(\cC\), let \(\varepsilon>0\) and let \(\phi_\varepsilon\) and \(A_\varepsilon\) be standard mollifications of \(\phi\) and \(A\), respectively.
      Then
      \begin{align}
            \phi_\varepsilon &\to \phi &&\text{in } H^1_{\mathrm{loc}} \text{ and a.e.},\\
            A_\varepsilon &\to A &&\text{in } L^2_{\mathrm{loc}},\\
            B_\varepsilon := \curl A_\varepsilon &\to B &&\text{in } L^2_{\mathrm{loc}}.
      \end{align}
      Since \(|\phi|\leq1\), we also have \(|\phi_\varepsilon|\leq1\).
      Writing
      \begin{align}
            A_\varepsilon\phi_\varepsilon-A\phi
            = (A_\varepsilon-A)\phi_\varepsilon + A(\phi_\varepsilon-\phi),
      \end{align}
      we see that the first term on the right-hand side converges to zero in \(L^2_{\mathrm{loc}}\) by the uniform boundedness of \(\phi_\varepsilon\).
      For the second term, we have
      \begin{align}
            A(\phi_\varepsilon-\phi) \to 0 \quad\text{a.e.}
      \end{align}
      Since \(|\phi_\varepsilon|\leq1\) and \(|\phi|\leq1\), we have
      \begin{align}
            |A(\phi_\varepsilon - \phi)|^2 \leq4|A|^2\in L^1_{\loc}.
      \end{align}
      Hence, by the dominated convergence theorem, the second term converges to zero in \(L^2_{\loc}\).
      Consequently,
      \begin{align}
            D_{A_\varepsilon}\phi_\varepsilon \to D_A\phi
            \quad\text{in } L^2_{\mathrm{loc}}.
      \end{align}
      Using the boundedness of \(\phi_\varepsilon\) and \(\phi\) again, we obtain
      \begin{align}
            j_\varepsilon := \Imm(\overline{\phi_\varepsilon} D_{A_\varepsilon}\phi_\varepsilon) \to j
            \quad\text{in } L^2_{\mathrm{loc}}.
      \end{align}
      Moreover, by the Cauchy--Schwarz inequality,
      \begin{align}
            B_\varepsilon(1-|\phi_\varepsilon|^2)
            &\to B(1-|\phi|^2),\\
            \overline{D_{A_\varepsilon,1}\phi_\varepsilon}
            D_{A_\varepsilon,2}\phi_\varepsilon
            &\to \overline{D_1\phi}\,D_2\phi
      \end{align}
      in \(L^1_{\mathrm{loc}}\).
      Thus \(\fb_\varepsilon\to\fb\) in \(L^1_{\mathrm{loc}}\).
      Passing to the distributional limit in the identity
      \begin{align}
            \fb_\varepsilon = B_\varepsilon + \curl j_\varepsilon
      \end{align}
      gives \eqref{eq:bj}.
\end{proof}

The following lemma is based on \cite[Lemmas 2.3 and 2.4]{CJ}, and we follow a similar argument in the proof.
Since we do not assume \(A\in H^1_{\loc}\), some additional justification is needed.

\begin{lemma}\label{lem:circle}
      Let \((\phi,A)\in\cC\), set \(\rho:=|\phi|\), and define
      \begin{align}
            \eta(R) := \int_{\{|x|>R\}}\mathscr E\dd x.
      \end{align}
      For every \(R\geq1\), there exists a measurable set \(G_R\subset(R,2R)\) with \(|G_R|\geq R/2\) such that the following properties hold for every \(r\in G_R\).
      We call the corresponding circles \(\partial\bD_r\) \emph{good circles}.
      Write \(\eta:=\eta(R)\), and let \(\tau\) denote the counterclockwise unit tangent to \(\partial\bD_r\).

      \begin{enumerate}[label=\textup{(\roman*)},leftmargin=2.4em]
            \item The restrictions satisfy \(\phi|_{\partial\bD_r}\in H^1(\partial\bD_r;\C)\)
            and \(A_\tau := A\cdot\tau\in L^2(\partial\bD_r)\), and
            \begin{align}\label{eq:circleenergy}
                  \oint_{\partial\bD_r}\mathscr E\dd s
                  \leq \frac{2\eta}{R}.
            \end{align}
            Moreover, for every smooth real-valued function \(\psi\) defined on a neighborhood of \(\overline{\bD_r}\),
            \begin{align}
                  \int_{\bD_r} (\psi B + \nabla\psi\times A)\dd x
                  &= \oint_{\partial\bD_r}\psi A_\tau\dd s,
                  \label{eq:circleStokesA}\\
                  \int_{\bD_r}\fb\dd x
                  &= \int_{\bD_r}B\dd x + \oint_{\partial\bD_r}j\cdot\tau\dd s.
                  \label{eq:circleStokesj}
            \end{align}

            \item For the continuous representative of \(\rho\) on \(\partial\bD_r\),
            \begin{align}\label{eq:circlemod}
                  \rho\geq 1 - 4\sqrt{\pi\eta} - \sqrt{\frac{8\eta}{\pi\lambda}}.
            \end{align}

            \item If the right-hand side of \eqref{eq:circlemod} is greater than \(1/2\), the winding number \(k\in\Z\) of \(\phi/|\phi|\) on \(\partial\bD_r\) is well defined and satisfies
            \begin{align}
                  2\pi|N(\phi,A) - k|
                  &\leq \left(3 + \frac{4}{\lambda} + \frac{16}{\sqrt{\lambda}}\right)\eta,
                  \label{eq:circledegree}\\
                  \left|\int_{\bD_r}B\dd x - 2\pi k\right|
                  &\leq 8\sqrt{\pi\eta}.
                  \label{eq:circleflux}
            \end{align}
      \end{enumerate}

      In particular, \(N(\phi,A)\in\Z\).
      For all sufficiently large \(R\), the winding number of \(\phi/|\phi|\) on every good circle of radius \(r\in(R,2R)\) is equal to \(N(\phi,A)\).
      Moreover, along such circles,
      \begin{align}\label{eq:fluxlimit}
                  \frac{1}{2\pi}\int_{\bD_r}B\dd x
                  \longrightarrow N(\phi,A)
                  \quad\text{as }R\to\infty.
      \end{align}
\end{lemma}
\begin{proof}
      Fix \(R\geq1\).
      We first construct a measurable set \(G_R\subset(R,2R)\) with \(|G_R|\geq R/2\) such that (i) holds for every \(r\in G_R\).
      We then show that (ii) and (iii) hold for almost every \(r\in G_R\).

      \medskip
      \noindent
      \textit{Step 1.}
      In this step, we construct the set \(G_R\) satisfying (i).
      By Sobolev slicing in polar coordinates and Fubini's theorem, for almost every \(r>0\), we have
      \begin{align}
            \phi|_{\partial\bD_r} &\in H^1(\partial\bD_r;\C),\\
            A|_{\partial\bD_r} &\in L^2(\partial\bD_r;\R^2).
      \end{align}
      In particular, \(A_\tau \in L^2(\partial\bD_r)\).
      Moreover, the tangential derivative of the restriction of \(\phi\) satisfies
      \begin{align}
            \partial_\tau(\phi|_{\partial\bD_r})
            = (\nabla\phi)|_{\partial\bD_r}\cdot\tau
            \quad\text{a.e. on }\partial\bD_r.
      \end{align}
      By the one-dimensional Sobolev embedding, the restriction of \(\phi\) to each such circle admits an absolutely continuous representative.
      We always use this representative on such circles.
      By Fubini's theorem, we may also assume that \(|\phi|\leq1\) and the defining identities for \(D_A\phi\), \(j\), and \(\mathscr E\) hold a.e. on these circles.

      We next justify the Stokes identities \eqref{eq:circleStokesA} and \eqref{eq:circleStokesj}.
      By Definition~\ref{def:class} and Lemma~\ref{lem:vorticity}, we have
      \begin{align}
            A&\in L^2_{\loc}(\R^2;\R^2),\qquad
            j\in L^2(\R^2;\R^2),\\
            \curl A&=B\in L^2(\R^2),\qquad
            \curl j=\fb-B\in L^1_{\loc}(\R^2).
      \end{align}
      Let \(\varepsilon>0\) and let \(A_\varepsilon\) and \(j_\varepsilon\) be standard mollifications of \(A\) and \(j\), respectively.
      Then, as \(\varepsilon\to0\),
      \begin{align}
            A_\varepsilon &\to A
            &&\text{in }L^2_{\loc}(\R^2;\R^2),\\
            j_\varepsilon &\to j
            &&\text{in }L^2_{\loc}(\R^2;\R^2),\\
            \curl A_\varepsilon &\to B
            &&\text{in }L^2_{\loc}(\R^2;\R),\\
            \curl j_\varepsilon &\to\fb-B
            &&\text{in }L^1_{\loc}(\R^2;\R).
      \end{align}
      Since
      \begin{align}
            &\int_R^{2R}\oint_{\partial\bD_r} \left(
                  |A_\varepsilon - A|^2 +|j_\varepsilon - j|^2
            \right)\dd s\dd r\\
            &\qquad= \int_{\{R<|x|<2R\}} \left(
                  |A_\varepsilon - A|^2 + |j_\varepsilon - j|^2
            \right)\dd x
            \longrightarrow 0
            \quad\text{as }\varepsilon\to0,
      \end{align}
      there exists a sequence \(\varepsilon_n\downarrow0\) such that, for almost every \(r\in(R,2R)\),
      \begin{align}
            A_{\varepsilon_n} &\to A &&\text{in }L^2(\partial\bD_r;\R^2),\\
            j_{\varepsilon_n} &\to j &&\text{in }L^2(\partial\bD_r;\R^2).
      \end{align}
      Let \(r\) be such a radius, and let \(\psi\) be a smooth real-valued function defined on a neighborhood of \(\overline{\bD_r}\).
      Applying Stokes' theorem to the smooth vector fields \(\psi A_{\varepsilon_n}\) and \(j_{\varepsilon_n}\), we obtain
      \begin{align}
            &\int_{\bD_r} \left(
                  \psi\curl A_{\varepsilon_n} + \nabla\psi\times A_{\varepsilon_n}
            \right)\dd x
            =\oint_{\partial\bD_r} \psi A_{\varepsilon_n}\cdot\tau\dd s,\\
            &\int_{\bD_r}\curl j_{\varepsilon_n}\dd x
            =\oint_{\partial\bD_r} j_{\varepsilon_n}\cdot\tau\dd s.
      \end{align}
      Passing to the limit as \(n\to\infty\), using the convergence on \(\bD_r\) and \(\partial\bD_r\) established above, we obtain \eqref{eq:circleStokesA} and \eqref{eq:circleStokesj}.
      Note that the exceptional set of radii is independent of \(\psi\), since the subsequence is chosen for \(A_\varepsilon\) and \(j_\varepsilon\) themselves.

      Let \(Z_R\subset(R,2R)\) be the union of the exceptional null sets of radii arising in the preceding arguments.
      We define
      \begin{align}
            G_R := \left\{
                  r\in(R,2R)\setminus Z_R \,\middle|\,
                  \oint_{\partial\bD_r}\mathscr E\dd s
                  \leq\frac{2\eta}{R}
            \right\}.
      \end{align}
      By construction, (i) holds for every \(r\in G_R\).
      It remains to show that \(|G_R|\geq R/2\).
      By Fubini's theorem, we have
      \begin{align}
            \int_R^{2R} \left(
                  \oint_{\partial\bD_r}\mathscr E\dd s
            \right)\dd r
            = \int_{\{R<|x|<2R\}}\mathscr E\dd x
            \leq \eta.
      \end{align}
      If \(\eta>0\), Chebyshev's inequality gives
      \begin{align}
            \left|\left\{ r\in(R,2R) \,\middle|\,
                  \oint_{\partial\bD_r}\mathscr E\dd s > \frac{2\eta}{R}
            \right\}\right|
            \leq \frac{R}{2}.
      \end{align}
      Since \(|Z_R|=0\), it follows that
      \begin{align}
            |G_R| \geq \frac{R}{2}.
      \end{align}
      If \(\eta=0\), then \(\oint_{\partial\bD_r}\mathscr E\dd s=0\) for almost every \(r\in(R,2R)\), and hence \(|G_R| = R\).
      Thus, in either case, we have \(|G_R|\geq R/2\).
      This completes Step 1.

      \medskip
      \noindent
      \textit{Step 2.}
      In this step, we prove the lower bound for \(\rho\) in (ii).
      We first recall the diamagnetic inequality (see, e.g., \cite[Theorem 7.21]{LL})
      \begin{align}
            |\nabla\rho| \leq |D_A\phi| \quad\text{a.e. in }\R^2.
            \label{eq:diamagnetic}
      \end{align}
      For completeness, we give a proof.
      Since the map \(z\mapsto|z|\) from \(\C\) to \(\R\) is \(1\)-Lipschitz, we have \(\rho = |\phi|\in H^1_{\loc}(\R^2)\).
      By the chain rule for weak derivatives,
      \begin{align}
            \nabla\rho
            = \frac{\operatorname{Re}(\bar\phi\nabla\phi)}{\rho}
            = \frac{\operatorname{Re}(\bar\phi D_A\phi)}{\rho}
            \quad\text{a.e. on }\{\rho>0\},
      \end{align}
      where the second equality follows from \(\operatorname{Re}(i|\phi|^2 A) = 0\).
      Hence
      \begin{align}
            |\nabla\rho| \leq \frac{|\phi||D_A\phi|}{\rho}
            = |D_A\phi| \quad\text{a.e. on }\{\rho>0\}.
      \end{align}
      On the other hand, since the weak gradient of a Sobolev function vanishes almost everywhere on each of its level sets, we have \(\nabla\rho = 0\) a.e. on \(\{\rho=0\}\).
      This proves the diamagnetic inequality.

      By Sobolev slicing and Fubini's theorem, for almost every \(r\in G_R\), we have
      \begin{align}
            |\partial_\tau\rho|
            =|\nabla\rho\cdot\tau|
            \leq|\nabla\rho|
            \leq|D_A\phi|
            \quad\text{a.e. on }\partial\bD_r.
      \end{align}
      For such \(r\), by \eqref{eq:circleenergy},
      \begin{align}
            \oint_{\partial\bD_r}|\partial_\tau\rho|^2\dd s
            &\leq\oint_{\partial\bD_r}|D_A\phi|^2\dd s\\
            &\leq2\oint_{\partial\bD_r}\mathscr E\dd s
            \leq\frac{4\eta}{R}.
      \end{align}
      Let \(\gamma:[0,2\pi r]\to\partial\bD_r\) be a counterclockwise arc-length parametrization of \(\partial\bD_r\).
      Since \(\rho\circ\gamma\) is absolutely continuous, for any \(0\leq s_1\leq s_2\leq2\pi r\), we have
      \begin{align}
      |\rho(\gamma(s_2))-\rho(\gamma(s_1))|
      &\leq\int_{s_1}^{s_2}
      |\partial_\tau\rho(\gamma(s))|\dd s\\
      &\leq\oint_{\partial\bD_r}
      |\partial_\tau\rho|\dd s.
      \end{align}
      Since \(s_1\) and \(s_2\) are arbitrary, the Cauchy--Schwarz inequality yields
      \begin{align}
            \sup_{\partial\bD_r}\rho - \inf_{\partial\bD_r}\rho
            &\leq \oint_{\partial\bD_r} |\partial_\tau\rho|\dd s\\
            &\leq (2\pi r)^{1/2}\left(
                  \oint_{\partial\bD_r}|\partial_\tau\rho|^2\dd s
            \right)^{1/2}\\
            &\leq4\sqrt{\pi\eta},
      \end{align}
      where we have used \(r<2R\).
      On the other hand, by the definition of \(\mathscr E\) and \eqref{eq:circleenergy}, we have
      \begin{align}
            \frac{1}{2\pi r} \oint_{\partial\bD_r} (1-\rho^2)^2\dd s
            &\leq \frac{1}{2\pi r}\frac{8}{\lambda} \oint_{\partial\bD_r} \mathscr E\dd s\\
            &\leq \frac{8\eta}{\pi\lambda Rr}
            \leq \frac{8\eta}{\pi\lambda},
      \end{align}
      where the last inequality follows from \(r>R\geq1\).
      Since \(\rho\) is continuous on \(\partial\bD_r\), there exists a point \(x_0\in\partial\bD_r\) such that
      \begin{align}
            (1-\rho(x_0)^2)^2
            &\leq\frac{1}{2\pi r} \oint_{\partial\bD_r}(1-\rho^2)^2\dd s\\
            &\leq\frac{8\eta}{\pi\lambda}.
      \end{align}
      Since \(0\leq\rho\leq1\), it follows that
      \begin{align}
            1 - \rho(x_0)
            \leq 1 - \rho(x_0)^2
            \leq \sqrt{\frac{8\eta}{\pi\lambda}}.
      \end{align}
      Consequently, for every \(x\in\partial\bD_r\), we have
      \begin{align}
            \rho(x) &\geq\rho(x_0) - \left(\sup_{\partial\bD_r}\rho - \inf_{\partial\bD_r}\rho\right)\\
            &\geq 1 - 4\sqrt{\pi\eta} - \sqrt{\frac{8\eta}{\pi\lambda}}.
      \end{align}
      Thus (ii) holds for almost every \(r\in G_R\).

      \medskip
      \noindent
      \textit{Step 3.}
      In this step, we prove the estimates for the degree and the magnetic flux in (iii).

      Let \(r\in G_R\) be a radius satisfying (ii).
      Suppose that the right-hand side of \eqref{eq:circlemod} is greater than \(1/2\).
      Then \(\rho>1/2\) on \(\partial\bD_r\), and hence
      \begin{align}
            u := \frac{\phi}{\rho} \in H^1(\partial\bD_r;S^1).
      \end{align}
      In particular, \(u\) is a continuous map from \(\partial\bD_r\) to \(S^1\), and its winding number \(k\in\Z\) is well defined.

      Let \(\gamma:[0,2\pi r]\to\partial\bD_r\) be a counterclockwise arc-length parametrization.
      There exists a phase function \(\vartheta\in H^1([0,2\pi r];\R)\) such that
      \begin{align}
            u(\gamma(s)) &= e^{i\vartheta(s)},\\
            \vartheta(2\pi r) - \vartheta(0) &= 2\pi k.
      \end{align}
      Set
      \begin{align}
            X_\tau := \frac{j\cdot\tau}{\rho^2} \quad\text{on }\partial\bD_r.
      \end{align}
      By the definition of \(j\) and \(\phi(\gamma(s))=\rho(\gamma(s))e^{i\vartheta(s)}\), we have
      \begin{align}
            X_\tau(\gamma(s)) = \vartheta'(s) - A_\tau(\gamma(s))
            \quad\text{for a.e. }s\in(0,2\pi r).
      \end{align}
      Moreover, since
      \begin{align}
            |j\cdot\tau| \leq |\phi||D_A\phi| = \rho|D_A\phi|
            \quad\text{a.e. on }\partial\bD_r,
      \end{align}
      we have
      \begin{align}
            |X_\tau|^2 \leq \frac{|D_A\phi|^2}{\rho^2}
            \leq 4|D_A\phi|^2
            \leq 8\mathscr E
            \quad\text{a.e. on }\partial\bD_r.
      \end{align}
      Using \eqref{eq:circleStokesA} with \(\psi=1\), we obtain
      \begin{align}
            \oint_{\partial\bD_r}X_\tau\dd s
            &= \int_0^{2\pi r}\vartheta'(s)\dd s - \oint_{\partial\bD_r}A_\tau\dd s\\
            &= 2\pi k - \oint_{\partial\bD_r} A_\tau\dd s\\
            &= 2\pi k - \int_{\bD_r} B \dd x.
      \end{align}
      The Cauchy--Schwarz inequality and \eqref{eq:circleenergy} yield
      \begin{align}
            \left|\int_{\bD_r}B\dd x - 2\pi k\right|
            &\leq (2\pi r)^{1/2}\left(
                  \oint_{\partial\bD_r} |X_\tau|^2\dd s
            \right)^{1/2}\\
            &\leq (4\pi R)^{1/2} \left(\frac{16\eta}{R}\right)^{1/2}\\
            &= 8\sqrt{\pi\eta}.
      \end{align}
      This proves \eqref{eq:circleflux}.

      Next, by \eqref{eq:circleStokesj}, we have
      \begin{align}
            \int_{\bD_r}\fb\dd x
            &=\int_{\bD_r}B\dd x
            +\oint_{\partial\bD_r}\rho^2X_\tau\dd s\\
            &=2\pi k
            +\oint_{\partial\bD_r}(\rho^2-1)X_\tau\dd s.
      \end{align}
      By the Cauchy--Schwarz inequality, the definition of \(\mathscr E\), and \eqref{eq:circleenergy}, we obtain
      \begin{align}
            \left|\int_{\bD_r}\fb\dd x - 2\pi k\right|
            &\leq \left(\oint_{\partial\bD_r}(1-\rho^2)^2\dd s\right)^{1/2}
            \left(\oint_{\partial\bD_r} |X_\tau|^2\dd s\right)^{1/2}\\
            &\leq \left(\frac{16\eta}{\lambda R}\right)^{1/2}
            \left(\frac{16\eta}{R}\right)^{1/2}\\
            &= \frac{16\eta}{\sqrt{\lambda}R}
            \leq \frac{16\eta}{\sqrt{\lambda}}.
      \end{align}
      Furthermore, using \(|\fb| \leq (3+4/\lambda)\mathscr E\) from \eqref{eq:vorticitybound} and \(r>R\), we obtain
      \begin{align}
            \left|2\pi N(\phi,A)-\int_{\bD_r}\fb\dd x \right|
            &\leq \int_{\{|x|>r\}} |\fb|\dd x\\
            &\leq \left(3+\frac{4}{\lambda}\right)\eta.
      \end{align}
      Combining these two estimates, we obtain \eqref{eq:circledegree}.
      Thus (iii) holds for almost every \(r\in G_R\).

      Removing the exceptional null sets of radii from \(G_R\), and still denoting the resulting set by \(G_R\), we have \(|G_R|\geq R/2\), and (i)--(iii) hold for every \(r\in G_R\).

      Finally, since \(\mathscr E\in L^1(\R^2)\), we have \(\eta(R)\to0\) as \(R\to\infty\).
      Hence, for sufficiently large \(R\), the right-hand side of \eqref{eq:circlemod} is greater than \(1/2\), so that (iii) applies to every \(r\in G_R\).
      By \eqref{eq:circledegree}, we see that \(N(\phi,A)\) is a limit of integers and therefore belongs to \(\Z\).
      Since both \(N(\phi,A)\) and \(k\) are integers, the same estimate implies that \(k=N(\phi,A)\) for every \(r\in G_R\) whenever \(R\) is sufficiently large.
      Substituting \(k=N(\phi,A)\) into \eqref{eq:circleflux}, we obtain \eqref{eq:fluxlimit}.
\end{proof}

\begin{definition}\label{def:rad}
      For \(n\in\Z\), set
      \begin{align}
            \cC^n := \{(\phi,A)\in\cC \mid N(\phi,A)=n\}.
      \end{align}
      Let \(\cR\) be the set of configurations in \(\cC\) of the form
      \begin{align}
            (\phi,A) = (f(r)e^{i\theta},a(r)\nabla\theta),
      \end{align}
      where \(f, a\in H^1_{\loc}((0,\infty);\R)\).
      Define
      \begin{align}
            \erad(\lambda) := \inf_{(\phi,A)\in\cR} E_\lambda(\phi,A).
      \end{align}
\end{definition}

\begin{proposition}\label{prop:rad}
      We have \(\cR\subset\cC^1\), and the axisymmetric vortex \(V_\lambda\) attains the minimum of \(E_\lambda\) over \(\cR\).
      In particular, \(E_\lambda(V_\lambda)=\erad(\lambda)\).
\end{proposition}
\begin{proof}
      Let \((\phi,A)=(f(r)e^{i\theta},a(r)\nabla\theta)\in\cR\).
      By Lemma~\ref{lem:circle} (ii), for sufficiently large \(R\), we have \(|f(r)|>1/2\) for every \(r\in G_R\).
      Since \(f\) is real-valued, we have
      \begin{align}
            \frac{\phi}{|\phi|}
            = \frac{f(r)}{|f(r)|}e^{i\theta}
            = \pm e^{i\theta}
            \quad\text{on }\partial\bD_r.
      \end{align}
      Thus the winding number of \(\phi/|\phi|\) on \(\partial\bD_r\) is one.
      It follows from Lemma~\ref{lem:circle} that \(N(\phi,A) = 1\).
      Hence \(\cR\subset\cC^1\).

      We next show that \(V_\lambda\) minimizes \(E_\lambda\) over \(\cR\).
      To apply Theorem~\ref{thm:BC}, we first verify that \((|f|,a)\in\mathcal F\times\mathcal A\).
      From the expressions
      \begin{align}
            |A|^2 = \frac{a^2}{r^2},\qquad
            B = \frac{a'}{r}
            \quad\text{a.e. in }\R^2\setminus\{0\},
      \end{align}
      and the assumptions \(A \in L^2_{\loc}(\R^2;\R^2)\) and \(B \in L^2(\R^2)\), we obtain
      \begin{align}
            \int_0^R\frac{a^2}{r}\dd r
            &= \frac{1}{2\pi}\int_{\bD_R}|A|^2\dd x
            < \infty \quad\text{for all }R>0,\\
            \int_0^\infty\frac{a'^2}{r}\dd r
            &= \frac{1}{2\pi}\int_{\R^2}B^2\dd x
            < \infty.
      \end{align}
      Thus \(a\in\mathcal A\).
      On the other hand, since the map \(t\mapsto|t|\) from \(\R\) to \(\R\) is Lipschitz, we have \(|f| \in H^1_{\loc}((0,\infty);\R)\).
      Moreover, by the chain rule for weak derivatives,
      \begin{align}
            \bigl(|f|'\bigr)^2 = f'^2 \quad\text{a.e. in }(0,\infty).
      \end{align}
      Since \(|f| \leq 1\), we also have
      \begin{align}
            (1-|f|)^2 \leq (1-f^2)^2.
      \end{align}
      It follows from the finite-energy condition and \eqref{eq:radenergy} with \(n=1\) that
      \begin{align}
            \int_0^\infty \left\{\bigl(|f|'\bigr)^2 + (1-|f|)^2\right\}r\dd r < \infty.
      \end{align}
      Hence \(|f|\in\mathcal F\), and thus \((|f|,a)\in\mathcal F\times\mathcal A\).
      Set
      \begin{align}
            m_\lambda := \inf_{(f,a)\in\mathcal F\times\mathcal A} \mathcal E_{\lambda,1}(f,a).
      \end{align}
      By \eqref{eq:radenergy}, we have
      \begin{align}
            E_\lambda(\phi,A)
            = \mathcal E_{\lambda,1}(f,a)
            = \mathcal E_{\lambda,1}(|f|,a)
            \geq m_\lambda.
      \end{align}
      Since \((\phi,A)\in\cR\) is arbitrary, we obtain
      \begin{align}
            \erad(\lambda)\geq m_\lambda.
      \end{align}
      By Theorems~\ref{thm:BC} and \ref{thm:Mu}, the infimum \(m_\lambda\) is attained by \((f_\lambda,a_\lambda)\).
      In particular,
      \begin{align}
            m_\lambda
            = \mathcal E_{\lambda,1}(f_\lambda,a_\lambda).
      \end{align}

      It remains to verify that \(V_\lambda\in\cR\).
      The estimates near the origin in Theorem~\ref{thm:Mu} with \(n=1\) imply that \(\phi_\lambda\) and \(A_\lambda\) extend to locally Lipschitz continuous functions on \(\R^2\) by setting \(\phi_\lambda(0)=A_\lambda(0)=0\).
      In particular,
      \begin{align}
            \phi_\lambda &\in H^1_{\loc}(\R^2;\C),\\
            A_\lambda &\in H^1_{\loc}(\R^2;\R^2) \subset L^2_{\loc}(\R^2;\R^2).
      \end{align}
      By the finiteness of \(\mathcal E_{\lambda,1}(f_\lambda,a_\lambda)\) and \eqref{eq:radenergy}, we have
      \begin{align}
            D_{A_\lambda}\phi_\lambda &\in L^2(\R^2;\C^2),\\
            \curl A_\lambda &\in L^2(\R^2),\\
            1 - |\phi_\lambda|^2 &\in L^2(\R^2).
      \end{align}
      Moreover, by Theorem~\ref{thm:Mu}, we have \(|\phi_\lambda|\leq1\).
      Hence \(V_\lambda\in\cC\), and therefore \(V_\lambda\in\cR\).

      Combining the above results, we obtain
      \begin{align}
            \erad(\lambda)
            \leq E_\lambda(V_\lambda)
            = \mathcal E_{\lambda,1}(f_\lambda,a_\lambda)
            = m_\lambda
            \leq\erad(\lambda).
      \end{align}
      Thus \(E_\lambda(V_\lambda) = \erad(\lambda)\).
\end{proof}

We finally remove the constraint \(|\phi|\leq1\).
We define the radial projection \(\mathcal T:\C\to\C\) onto the closed unit disk by
\begin{align}
    \mathcal T(w):=\frac{w}{\max\{1,|w|\}},\qquad w\in\C.
\end{align}

\begin{definition}[Extended degree]
      For \((\phi,A)\in\widetilde{\cC}\), define
      \begin{align}
            N(\phi,A):=N(\mathcal T\phi,A),
      \end{align}
      where the right-hand side is defined by \eqref{eq:degree}.
      For \(n\in\Z\), set
      \begin{align}
            \widetilde{\cC}^{\,n}
            :=\{(\phi,A)\in\widetilde{\cC}\mid N(\phi,A)=n\}.
      \end{align}
\end{definition}
The following proposition ensures that
\((\mathcal T\phi,A)\in\cC\) for every
\((\phi,A)\in\widetilde{\cC}\), so that the extended
degree is well defined.

\begin{proposition}\label{prop:trunc}
      For every \((\phi, A)\in\widetilde{\cC}\), the truncated configuration \((\mathcal T\phi,A)\) belongs to \(\cC\) and satisfies
      \begin{align}
            E_\lambda(\phi,A) - E_\lambda(\mathcal T\phi,A)
            \geq \frac{\lambda}{8}\int_{\{|\phi|>1\}}(1 - |\phi|^2)^2\dd x.
            \label{eq:truncenergy}
      \end{align}
      In particular,
      \begin{align}\label{eq:equalinf}
            \inf_{\widetilde{\cC}^{\,1}}E_\lambda = \inf_{\cC^1}E_\lambda.
      \end{align}
      Moreover, the minimizers of \(E_\lambda\) over \(\widetilde{\cC}^{\,1}\) coincide with those over \(\cC^1\).
\end{proposition}

\begin{proof}
      Let \((\phi,A)\in\widetilde{\cC}\) and set \(\rho:=|\phi|\).
      Since \(\mathcal T:\C\to\C\) is Lipschitz, we have \(\mathcal T\phi\in H^1_{\loc}(\R^2;\C)\).
      Moreover, by the definition of \(\mathcal T\), we have
      \begin{align}
      |\mathcal T\phi| = \min\{\rho,1\}\leq1 \quad\text{a.e. in }\R^2.
      \end{align}
      In particular,
      \begin{align}
            (1 - |\mathcal T\phi|^2)^2
            \leq (1 - |\phi|^2)^2
            \quad\text{a.e. in }\R^2,
      \end{align}
      and hence \(1 - |\mathcal T\phi|^2\in L^2(\R^2)\).
      Since the gauge field \(A\) is unchanged, it remains to show that \(D_A(\mathcal T\phi) \in L^2(\R^2;\C^2)\).
      In \(\{\rho\leq1\}\), we have \(\mathcal T\phi=\phi\).
      By the locality of weak derivatives, it follows that
      \begin{align}
            D_A(\mathcal T\phi)=D_A\phi
            \quad\text{a.e. on }\{\rho\leq1\}.
      \end{align}
      On \(\{\rho>1\}\), we have \(\mathcal T\phi=\phi/\rho\).
      By the chain rule for weak derivatives,
      \begin{align}
            D_A(\mathcal T\phi)
            &= \frac{D_A\phi}{\rho} - \frac{\phi}{\rho^2}\nabla\rho
            \quad\text{a.e. on }\{\rho>1\}.
      \end{align}
      Using the identity
      \begin{align}
            \operatorname{Re}(\bar\phi D_A\phi) = \rho\nabla\rho
            \quad\text{a.e. on }\{\rho>1\},
      \end{align}
      we obtain
      \begin{align}
            |D_A(\mathcal T\phi)|^2
            &= \frac{|D_A\phi|^2}{\rho^2} - \frac{2}{\rho^3} \operatorname{Re}(\bar\phi D_A\phi) \cdot \nabla\rho + \frac{|\phi|^2}{\rho^4}|\nabla\rho|^2\\
            &= \frac{1}{\rho^2} \left(|D_A\phi|^2 - |\nabla\rho|^2\right)\\
            &\leq |D_A\phi|^2
            \quad\text{a.e. on }\{\rho>1\}.
      \end{align}
      Consequently,
      \begin{align}
            |D_A(\mathcal T\phi)| \leq |D_A\phi| \quad\text{a.e. in }\R^2.
      \end{align}
      Since \(D_A\phi\in L^2(\R^2;\C^2)\), we have \(D_A(\mathcal T\phi)\in L^2(\R^2;\C^2)\).
      Thus \((\mathcal T\phi,A)\in\cC\).

      Since \(\mathcal T\phi=\phi\) on \(\{\rho\leq1\}\) and \(|\mathcal T\phi|=1\) on \(\{\rho>1\}\), we have
      \begin{align}
      E_\lambda(\phi,A)-E_\lambda(\mathcal T\phi,A)
      &=\frac{1}{2}\int_{\R^2}
      \left(|D_A\phi|^2-|D_A(\mathcal T\phi)|^2\right)\dd x\\
      &\quad+\frac{\lambda}{8}
      \int_{\{\rho>1\}}(1-\rho^2)^2\dd x\\
      &\geq\frac{\lambda}{8}
      \int_{\{\rho>1\}}(1-\rho^2)^2\dd x.
      \end{align}
      This proves \eqref{eq:truncenergy}.

      Since \(\mathcal T\phi=\phi\) for every \((\phi,A)\in\cC\), we have \(\cC^1\subset\widetilde{\cC}^{\,1}\).
      Conversely, for every \((\phi,A)\in\widetilde{\cC}^{\,1}\), the definition of the extended degree gives \((\mathcal T\phi,A)\in\cC^1\), and \eqref{eq:truncenergy} gives \(E_\lambda(\mathcal T\phi,A)\leq E_\lambda(\phi,A)\).
      These imply \eqref{eq:equalinf}.

      By \eqref{eq:equalinf}, every minimizer over \(\cC^1\) is also a minimizer over \(\widetilde{\cC}^{\,1}\).
      Conversely, if \((\phi,A)\) is a minimizer over \(\widetilde{\cC}^{\,1}\), then \eqref{eq:truncenergy} and the minimality of \((\phi,A)\) imply
      \begin{align}
      \int_{\{|\phi|>1\}}(1-|\phi|^2)^2\dd x=0.
      \end{align}
      Hence \(|\phi|\leq1\) a.e. in \(\R^2\), so that \((\phi,A)\in\cC^1\).
      Thus the two minimization problems have the same set of minimizers.
\end{proof}

The extended degree is gauge invariant, since \(\mathcal T(e^{i\chi}\phi) = e^{i\chi}\mathcal T\phi\).
It is also invariant under admissible compactly supported perturbations, since the truncated configurations have the same winding number on common sufficiently large good circles by Lemma~\ref{lem:circle}.

By Proposition~\ref{prop:trunc}, it suffices to establish Theorem~\ref{thm:mainresult} in the class \(\cC^1\).

\section{Reduction to the modulus}\label{sec:dual}
In this section, we introduce a variational quantity depending on a nonnegative function and an assignment of integer degrees at its zeros.
We then use this quantity to obtain a lower bound for the magnetic and current contributions to the energy.

\begin{definition}\label{def:modulus-classes}
      Let \(\cQ\) denote the class of bounded continuous functions \(\rho:\R^2\to[0,\infty)\) whose zero set \(Z_\rho\) is finite.
      We denote by \(\cP\) the subclass of \(\cQ\) consisting of functions \(\rho:\R^2\to[0,1)\) satisfying the following conditions:
      \begin{itemize}[leftmargin=3.2em]
            \item[(H1)] The function \(\rho\) is Lipschitz continuous, and satisfies
            \begin{align}
                  \lim_{|x|\to\infty}\rho(x) = 1.
            \end{align}
            Its zero set \(Z_\rho\) is nonempty.
            Moreover,
            \begin{align}
                  \int_{\R^2} \left(|\nabla\rho|^2 + (1-\rho^2)^2\right)\dd x < \infty.
            \end{align}

            \item[(H2)] The set
            \begin{align}
                  \{x\in\R^2 \mid \rho(x)>0,\, \nabla\rho(x) = 0\}
            \end{align}
            has Lebesgue measure zero.
      \end{itemize}
\end{definition}

\begin{definition}\label{def:test-space}
      For \(\rho\in\cQ\), we define
      \begin{align}
            \mathcal V_\rho := \left\{
                  v : \R^2\to\R \, \middle| \,
                  \begin{array}{l}
                        v\text{ is Lipschitz continuous and compactly supported,}\\
                        v\text{ is constant in a neighborhood of each }
                        z\in Z_\rho
                  \end{array}
            \right\}.
      \end{align}
      For \(v\in\mathcal V_\rho\), we set
      \begin{align}
            \|v\|_\rho^2 := \int_{\R^2} \left(
                  \rho^{-2}|\nabla v|^2 + v^2
            \right)\dd x.
      \end{align}
      Here and below, the integrand \(\rho^{-2}|\nabla v|^2\) is understood to be zero on \(Z_\rho\).
\end{definition}
Since \(v\) is constant in a neighborhood of each \(z\in Z_\rho\), its gradient vanishes in these neighborhoods.
Moreover, \(\rho\) is bounded away from zero on the remaining part of the support of \(\nabla v\).
Consequently, \(\|v\|_\rho<\infty\) for every \(v\in\mathcal V_\rho\).

\begin{definition}\label{def:dual-functional}
      For \(\rho\in\cQ\), a family of integers \(d=(d_z)_{z\in Z_\rho}\) is called a \emph{degree assignment}.
      For a given degree assignment \(d\), we define
      \begin{align}
            J_d(v) &:= 2\pi\sum_{z\in Z_\rho}d_zv(z) - \frac{1}{2}\|v\|_\rho^2, \qquad v\in\mathcal V_\rho,\\
            M(\rho; d) &:= \sup_{v\in\mathcal V_\rho}J_d(v).
      \end{align}
      For \(z_0\in Z_\rho\), we write \(J_{z_0}\) and \(M(\rho;z_0)\) for \(J_d\) and \(M(\rho;d)\), respectively, corresponding to the degree assignment
      \begin{align}
            d_z= \begin{cases}
                  1, & z = z_0,\\
                  0, & z \neq z_0.
            \end{cases}
      \end{align}
\end{definition}
Note that \(M(\rho; d)\geq0\), since \(0\in\mathcal V_\rho\) and \(J_d(0)=0\).

The following lemma relates the variational quantity \(M(\rho;d)\) to the magnetic and current contributions to the energy of a configuration.

\begin{lemma}\label{lem:weak}
      Let \((\phi,A)\in\cC\) satisfy \(\phi\in C^\infty(\R^2;\C)\) and \(A\in C^\infty(\R^2;\R^2)\), and suppose that \(\rho:=|\phi|\in\cQ\).
      For each \(z\in Z_\rho\), let \(d_z\) denote the local degree of \(\phi\) at \(z\), namely, the winding number of \(\phi/|\phi|\) on a sufficiently small counterclockwise circle centered at \(z\).
      Define the vector field \(X\) on \(\{\rho>0\}\) by
      \begin{align}
            X:= \frac{\Imm(\bar\phi D_A\phi)}{\rho^2}.
      \end{align}
      Then
      \begin{align}
            |D_A\phi|^2 = |\nabla\rho|^2 + \rho^2|X|^2
            \qquad\text{on }\{\rho>0\},
            \label{eq:modulus-decomposition}
      \end{align}
      and, for every \(v\in\mathcal V_\rho\),
      \begin{align}
            2\pi\sum_{z\in Z_\rho}d_zv(z) 
            = \int_{\R^2} vB \dd x - \int_{\R^2} X\cdot\nabla^\perp v\dd x.
            \label{eq:stokes}
      \end{align}
      Consequently,
      \begin{align}
            \frac{1}{2}\int_{\R^2} \left(\rho^2|X|^2 + B^2\right)\dd x
            \geq M(\rho;d),
            \label{eq:weak}
      \end{align}
      and
      \begin{align}
            E_\lambda(\phi,A)
            \geq \frac{1}{2}\int_{\R^2} |\nabla\rho|^2\dd x + \frac{\lambda}{8} \int_{\R^2} (1-\rho^2)^2\dd x + M(\rho;d).
            \label{eq:weak-energy}
      \end{align}
\end{lemma}

\begin{proof}
      We divide the proof into two steps.

      \medskip
      \noindent
      \textit{Step 1.}
      On \(\{\rho>0\}\), we may locally write \(\phi=\rho e^{i\vartheta}\), where \(\vartheta\) is a smooth real-valued phase.
      Using the definition of the covariant derivative, we have
      \begin{align}
            D_A\phi &= \nabla(\rho e^{i\vartheta}) - iA\rho e^{i\vartheta}\\
            &= e^{i\vartheta}\left(\nabla\rho + i\rho(\nabla\vartheta - A)\right).
      \end{align}
      It follows that
      \begin{align}
            \Imm(\bar\phi D_A\phi) = \rho^2(\nabla\vartheta - A),
      \end{align}
      and hence
      \begin{align}
            X = \nabla\vartheta - A.
            \label{eq:X-phase}
      \end{align}
      Taking the squared modulus of \(D_A\phi\), we obtain
      \begin{align}
            |D_A\phi|^2 &= |\nabla\rho|^2 + \rho^2|\nabla\vartheta - A|^2\\
            &= |\nabla\rho|^2 + \rho^2|X|^2,
      \end{align}
      which proves \eqref{eq:modulus-decomposition}.
      Moreover, \eqref{eq:X-phase} implies
      \begin{align}
            \curl X = \curl\nabla\vartheta-\curl A = -B
            \qquad\text{in }\{\rho>0\}.
            \label{eq:curl-X}
      \end{align}
      Fix \(z\in Z_\rho\) and choose \(\varepsilon>0\) sufficiently small that \(\overline{\bD_\varepsilon(z)}\) contains no zero other than \(z\).
      Let \(\tau\) denote the counterclockwise unit tangent to \(\partial\bD_\varepsilon(z)\).
      By the definition of the local degree,
      \begin{align}
            \oint_{\partial\bD_\varepsilon(z)} \nabla\vartheta\cdot\tau\dd s
            = 2\pi d_z.
      \end{align}
      Although the phase \(\vartheta\) need not be single-valued on the entire circle, its gradient is well defined there.
      On the other hand, Stokes' theorem gives
      \begin{align}
            \oint_{\partial\bD_\varepsilon(z)} A\cdot\tau\dd s
            = \int_{\bD_\varepsilon(z)} B\dd x.
      \end{align}
      Combining these identities with \eqref{eq:X-phase}, we obtain
      \begin{align}
            \oint_{\partial\bD_\varepsilon(z)} X\cdot\tau\dd s
            = 2\pi d_z - \int_{\bD_\varepsilon(z)}B\dd x.
            \label{eq:local-circulation}
      \end{align}
      We now prove \eqref{eq:stokes}.
      Fix \(v\in\mathcal V_\rho\).
      Since \(Z_\rho\) is finite and \(v\) is constant in a neighborhood of each zero, we may choose \(\varepsilon>0\) sufficiently small so that the closed disks \(\overline{\bD_\varepsilon(z)}\), \(z\in Z_\rho\), are pairwise disjoint and
      \begin{align}
            v \equiv v(z)
            \qquad\text{on }\overline{\bD_\varepsilon(z)}
      \end{align}
      for every \(z\in Z_\rho\).
      Choose \(R>0\) sufficiently large so that the support of \(v\) and all these closed disks are contained in \(\bD_R\), and set
      \begin{align}
            \Omega_{\varepsilon,R} 
            := \bD_R\setminus \bigcup_{z\in Z_\rho} \overline{\bD_\varepsilon(z)}.
      \end{align}
      On \(\Omega_{\varepsilon,R}\), the vector field \(X\) is smooth and satisfies \eqref{eq:curl-X}.
      By the product rule,
      \begin{align}
            \curl(vX) = X\cdot\nabla^\perp v + v\curl X
            \qquad\text{a.e. in }\Omega_{\varepsilon,R}.
      \end{align}
      Thus, by \eqref{eq:curl-X},
      \begin{align}
            X\cdot\nabla^\perp v = \curl(vX) + vB
            \qquad\text{a.e. in }\Omega_{\varepsilon,R}.
            \label{eq:curl-vX}
      \end{align}
      Integrating \eqref{eq:curl-vX} over \(\Omega_{\varepsilon,R}\), we obtain
      \begin{align}
            \int_{\Omega_{\varepsilon,R}} X\cdot\nabla^\perp v\dd x
            = \int_{\Omega_{\varepsilon,R}}\curl(vX)\dd x
            + \int_{\Omega_{\varepsilon,R}}vB\dd x.
      \end{align}
      Since \(vX\) is Lipschitz continuous on \(\overline{\Omega_{\varepsilon,R}}\), Stokes' theorem applies.
      The outer boundary contributes nothing because \(v\) vanishes near \(\partial\bD_R\).
      Taking into account that the inner boundaries of \(\Omega_{\varepsilon,R}\) are oriented clockwise, we have
      \begin{align}
            \int_{\Omega_{\varepsilon,R}} \curl(vX)\dd x
            &= - \sum_{z\in Z_\rho} \oint_{\partial\bD_\varepsilon(z)} vX\cdot\tau \dd s\\
            &= - \sum_{z\in Z_\rho}v(z) \oint_{\partial\bD_\varepsilon(z)} X\cdot\tau \dd s.
      \end{align}
      Substituting \eqref{eq:local-circulation} yields
      \begin{align}
            \int_{\Omega_{\varepsilon,R}} \curl(vX)\dd x
            = -2\pi\sum_{z\in Z_\rho}d_zv(z)
            + \sum_{z\in Z_\rho}v(z) \int_{\bD_\varepsilon(z)}B\dd x.
      \end{align}
      Consequently,
      \begin{align}
            \int_{\Omega_{\varepsilon,R}} X\cdot\nabla^\perp v\dd x
            &= \int_{\Omega_{\varepsilon,R}}vB\dd x
            - 2\pi\sum_{z\in Z_\rho}d_zv(z)
            + \sum_{z\in Z_\rho}v(z) \int_{\bD_\varepsilon(z)}B\dd x\\
            &= \int_{\R^2}vB\dd x
            - 2\pi\sum_{z\in Z_\rho}d_zv(z),
      \end{align}
      where the last equality follows from the fact that \(v=v(z)\) on each \(\bD_\varepsilon(z)\) and \(v=0\) outside \(\bD_R\).
      Since \(\nabla v = 0\) in the removed disks and outside \(\bD_R\), we also have
      \begin{align}
            \int_{\Omega_{\varepsilon,R}} X\cdot\nabla^\perp v\dd x
            = \int_{\R^2}X\cdot\nabla^\perp v\dd x.
      \end{align}
      This proves \eqref{eq:stokes}.

      \medskip
      \noindent
      \textit{Step 2.}
      Let \(v\in\mathcal V_\rho\).
      By Young's inequality,
      \begin{align}
            vB \leq \frac{1}{2}(v^2 + B^2).
      \end{align}
      Similarly, using \(|\nabla^\perp v|=|\nabla v|\), we obtain
      \begin{align}
            -X\cdot\nabla^\perp v
            &\leq |X||\nabla v|\\
            &= (\rho|X|)(\rho^{-1}|\nabla v|)\\
            &\leq \frac{1}{2}
            \left(
                  \rho^2|X|^2
                  +\rho^{-2}|\nabla v|^2
            \right)
      \end{align}
      almost everywhere in \(\{\rho>0\}\).
      Since \(Z_\rho\) is finite, the same inequality holds almost everywhere in \(\R^2\).
      Applying these inequalities to the right-hand side of \eqref{eq:stokes}, we obtain
      \begin{align}
            2\pi\sum_{z\in Z_\rho}d_zv(z)
            &\leq \frac{1}{2}\int_{\R^2} \left(\rho^2|X|^2 + B^2\right)\dd x
            + \frac{1}{2}\int_{\R^2} \left(\rho^{-2}|\nabla v|^2 + v^2\right)\dd x\\
            &= \frac{1}{2}\int_{\R^2} \left(\rho^2|X|^2 + B^2\right) \dd x + \frac{1}{2}\|v\|_\rho^2.
      \end{align}
      Thus, by the definition of \(J_d\), we have
      \begin{align}
            J_d(v) \leq \frac{1}{2}\int_{\R^2} \left(\rho^2|X|^2 + B^2\right) \dd x.
      \end{align}
      Taking the supremum over \(v\in\mathcal V_\rho\) gives \eqref{eq:weak}.

      Finally, by \eqref{eq:modulus-decomposition} and the fact that \(Z_\rho\) has measure zero, the energy can be written as
      \begin{align}
            E_\lambda(\phi,A)
            &= \frac{1}{2}\int_{\R^2}|\nabla\rho|^2\dd x
            + \frac{1}{2}\int_{\R^2} \left(\rho^2|X|^2 + B^2\right) \dd x
            + \frac{\lambda}{8} \int_{\R^2} (1 - \rho^2)^2\dd x.
      \end{align}
      Combining this decomposition with \eqref{eq:weak} proves \eqref{eq:weak-energy}.
\end{proof}
For a smooth configuration \((\phi,A)\in\cC\) with finitely many zeros, the additivity of the topological degree implies that the sum of the local degrees equals the winding number of \(\phi/|\phi|\) on any sufficiently large circle enclosing all the zeros.
By Lemma~\ref{lem:circle}, this winding number agrees with \(N(\phi,A)\).
Hence
\begin{align}
      \sum_{z\in Z_\rho}d_z=N(\phi,A).
      \label{eq:sum-local-degrees}
\end{align}
Moreover, Lemma~\ref{lem:weak} gives a lower bound for the magnetic and current energy in terms of \(M(\rho;d)\).

\section{Unwinding inequality}\label{sec:unwind}
In this section, we prove an inequality that allows us to replace an arbitrary degree assignment by a unit degree concentrated at a single zero, without increasing \(M(\rho;d)\).

\begin{theorem}[Unwinding inequality]\label{thm:uw}
    Let \(\rho\in\cQ\), and let \(d=(d_z)_{z\in Z_\rho}\) be an assignment of integers satisfying
    \begin{align}
        \sum_{z\in Z_\rho}d_z\geq1.
    \end{align}
    Then there exists \(z_0\in Z_\rho\) with \(d_{z_0}>0\) such that
    \begin{align}
        M(\rho;z_0)\leq M(\rho;d).
        \label{eq:unwinding}
    \end{align}
\end{theorem}
\begin{proof}
      We may assume that \(M(\rho;d)<\infty\), since otherwise the conclusion is immediate.
      Write
      \begin{align}
            Z_\rho = \{z_1,\ldots,z_k\}, \qquad d_i := d_{z_i},
      \end{align}
      and, for \(S\subset Z_\rho\), set
      \begin{align}
            d(S) := \sum_{z_i\in S}d_i.
      \end{align}
      We divide the proof into six steps.

      \medskip
      \noindent
      \textit{Step 1.}
      In this step, we introduce the space \(H_\rho\) and several related quantities that will be used in the subsequent steps.
      We first define the space
      \begin{align}
            H_\rho := \left\{v \in H^1(\R^2) \mid \|v\|_\rho < \infty\right\},
      \end{align}
      equipped with the inner product
      \begin{align}
            \langle v, w\rangle_\rho
            :=\int_{\R^2} \left(\rho^{-2}\nabla v\cdot\nabla w + vw\right) \dd x.
      \end{align}
      As before, the integrand involving \(\rho^{-2}\) is understood to be zero on \(Z_\rho\).
      By the observation following Definition~\ref{def:test-space}, we have \(\mathcal V_\rho\subset H_\rho\).
      We show that \(H_\rho\), equipped with this inner product, is a Hilbert space.
      Since \(\rho\) is bounded, there exists \(C>0\) such that
      \begin{align}
            \|v\|_{H^1}
            \leq C\|v\|_\rho
            \qquad\text{for all } v\in H_\rho.
      \end{align}
      Thus, every \(\|\cdot\|_\rho\)-Cauchy sequence is also Cauchy in \(H^1(\R^2)\).
      Let \((v_n)\) be a \(\|\cdot\|_\rho\)-Cauchy sequence in \(H_\rho\).
      By the completeness of \(H^1(\R^2)\), there exists \(v\in H^1(\R^2)\) such that
      \begin{align}
            v_n\longrightarrow v
            \quad\text{in }H^1(\R^2).
      \end{align}
      By passing to a subsequence, if necessary, we may assume that
      \begin{align}
            \nabla v_n(x)\longrightarrow\nabla v(x)
            \quad\text{for a.e. }x\in\R^2.
      \end{align}
      Fatou's lemma and the boundedness of \((v_n)\) in \(H_\rho\) give
      \begin{align}
            \int_{\R^2}\rho^{-2}|\nabla v|^2 \dd x
            &\leq \liminf_{n\to\infty} \int_{\R^2}\rho^{-2}|\nabla v_n|^2 \dd x\\
            &\leq \sup_n\|v_n\|_\rho^2
            <\infty.
      \end{align}
      Hence \(v\in H_\rho\).
      It remains to show convergence in the \(\|\cdot\|_\rho\)-norm.
      For each fixed \(n\), Fatou's lemma gives
      \begin{align}
            \int_{\R^2}\rho^{-2}|\nabla(v_n-v)|^2 \dd x
            &\leq \liminf_{m\to\infty} \int_{\R^2}\rho^{-2} |\nabla(v_n-v_m)|^2 \dd x.
      \end{align}
      Since \((v_n)\) is Cauchy in \(H_\rho\), the right-hand side tends to zero as \(n\to\infty\).
      Together with the convergence \(v_n\to v\) in \(L^2(\R^2)\), this shows that
      \begin{align}
            \|v_n-v\|_\rho \longrightarrow 0.
      \end{align}
      Therefore \(H_\rho\) is a Hilbert space.

      Next, we define the linear functional \(\ell:\mathcal V_\rho\to\R\) by
      \begin{align}
            \ell(v) := 2\pi\sum_{i=1}^k d_i v(z_i).
      \end{align}
      For every \(t\in\R\), the definition of \(M(\rho;d)\) gives
      \begin{align}
            t\ell(v) - \frac{t^2}{2}\|v\|_\rho^2
            = J_d(tv) \leq M(\rho;d).
      \end{align}
      Maximizing the left-hand side with respect to \(t\), we obtain
      \begin{align}
            |\ell(v)|^2 \leq 2M(\rho;d)\|v\|_\rho^2.
      \end{align}
      Thus \(\ell\) is continuous on \(\mathcal V_\rho\) with respect to the \(\|\cdot\|_\rho\)-norm, and hence extends uniquely to a continuous linear functional on \(\overline{\mathcal V_\rho}^{\,H_\rho}\).
      By the Riesz representation theorem, there exists \(u\in\overline{\mathcal V_\rho}^{\,H_\rho}\) such that
      \begin{align}
            \langle u,v\rangle_\rho
            =2\pi\sum_{i=1}^k d_i v(z_i)
            \qquad\text{for all }v\in\mathcal V_\rho.
            \label{eq:unwinding-u}
      \end{align}
      Moreover, completing the square gives
      \begin{align}
            J_d(v) &= \langle u,v\rangle_\rho - \frac{1}{2}\|v\|_\rho^2\\
            &= \frac{1}{2}\|u\|_\rho^2 - \frac{1}{2}\|u-v\|_\rho^2.
      \end{align}
      Since \(u\) belongs to the closure of \(\mathcal V_\rho\), taking the supremum over \(v\in\mathcal V_\rho\) yields
      \begin{align}
            \|u\|_\rho^2 = 2M(\rho; d).
            \label{eq:unwinding-u-norm}
      \end{align}
      Next, for \(v\in\mathcal V_\rho\), define
      \begin{align}
            T(v):= \int_{\R^2} \left(\rho^{-2}|\nabla u|\,|\nabla v| + |u||v|\right)\dd x.
      \end{align}
      By \eqref{eq:unwinding-u} and the Cauchy--Schwarz inequality,
      \begin{align}
            2\pi\left|\sum_{i=1}^k d_i v(z_i)\right|
            \leq T(v)
            \leq \|u\|_\rho\|v\|_\rho.
            \label{eq:unwinding-T-bound}
      \end{align}
      Finally, for each \(S\subset Z_\rho\), define
      \begin{align}
            \mathcal K(S) :=
            \left\{
                  \chi\in\mathcal V_\rho \mid
                  0\leq\chi\leq1,\,
                  \chi = 1 \text{ on }S,\,
                  \chi = 0 \text{ on }Z_\rho\setminus S
            \right\},
      \end{align}
      and define
      \begin{align}
            \operatorname{cap}(S) := \inf_{\chi\in\mathcal K(S)}T(\chi).
      \end{align}
      Since \(Z_\rho\) is finite, \(\mathcal K(S)\) is nonempty for every \(S\subset Z_\rho\).

      \medskip
      \noindent
      \textit{Step 2.}
      In this step, we show that
      \begin{align}
            \operatorname{cap}(S) \geq 2\pi|d(S)| \qquad\text{for all }S\subset Z_\rho.
            \label{eq:unwinding-cap-lower}
      \end{align}
      In particular,
      \begin{align}
            \operatorname{cap}(S) < 2\pi
            \quad\Longrightarrow\quad
            d(S) = 0.
            \label{eq:unwinding-zero-degree}
      \end{align}
      Indeed, if \(\chi\in\mathcal K(S)\), then
      \begin{align}
            \sum_{i=1}^k d_i\chi(z_i)
            = \sum_{z_i\in S}d_i
            = d(S).
      \end{align}
      Therefore, \eqref{eq:unwinding-T-bound} gives
      \begin{align}
            T(\chi) \geq 2\pi|d(S)|.
      \end{align}
      Taking the infimum over \(\chi\in\mathcal K(S)\) proves \eqref{eq:unwinding-cap-lower}.
      Since \(d(S)\) is an integer, \eqref{eq:unwinding-zero-degree} follows.

      \medskip
      \noindent
      \textit{Step 3.}
      We prove the following inequality:
      \begin{align}
            \operatorname{cap}(S\setminus S') + \operatorname{cap}(S'\setminus S)
            \leq \operatorname{cap}(S) + \operatorname{cap}(S')
            \label{eq:unwinding-submodular}
      \end{align}
      for all \(S,S'\subset Z_\rho\).

      To see this, take arbitrary \(\chi\in\mathcal K(S)\) and \(\chi'\in\mathcal K(S')\), and set
      \begin{align}
            \psi_1 := (\chi-\chi')_+, \qquad
            \psi_2 := (\chi'-\chi)_+.
      \end{align}
      Since the positive-part operation preserves Lipschitz continuity and compact support, and both \(\chi\) and \(\chi'\) are constant near every zero, we have
      \begin{align}
            \psi_1 \in \mathcal K(S\setminus S'), \qquad
            \psi_2 \in \mathcal K(S'\setminus S).
      \end{align}
      Moreover, almost everywhere,
      \begin{align}
            |\nabla\psi_1| + |\nabla\psi_2| \leq |\nabla\chi| + |\nabla\chi'|,
      \end{align}
      while
      \begin{align}
            \psi_1 + \psi_2 = |\chi - \chi'| \leq \chi + \chi'.
      \end{align}
      Consequently, by the definition of \(T\),
      \begin{align}
            T(\psi_1) + T(\psi_2) \leq T(\chi) + T(\chi').
      \end{align}
      Taking the infimum over \(\chi\in\mathcal K(S)\) and \(\chi'\in\mathcal K(S')\) proves \eqref{eq:unwinding-submodular}.

      \medskip
      \noindent
      \textit{Step 4.}
      We show that there exists a zero \(z_0\) with \(d_{z_0}>0\) such that
      \begin{align}
            \operatorname{cap}(S)\geq2\pi
            \qquad \text{for every }S\subset Z_\rho \text{ with }z_0\in S.
            \label{eq:unwinding-selected-zero}
      \end{align}

      Suppose, for contradiction, that no such zero exists.
      Since \(\sum_i d_i\geq1\), there is at least one zero with positive degree.
      By the contradiction hypothesis, for each \(z_j\) with \(d_j>0\), there exists a set \(S_j\subset Z_\rho\) such that
      \begin{align}
            z_j \in S_j, \qquad \operatorname{cap}(S_j)<2\pi.
      \end{align}
      We set
      \begin{align}
            \mathcal F:=\{S_j \mid d_j > 0\}.
      \end{align}
      Since \(Z_\rho\) is finite, so is \(\mathcal F\).
      Suppose that two sets \(S,S'\in\mathcal F\) have nonempty intersection.
      By \eqref{eq:unwinding-submodular},
      \begin{align}
            \operatorname{cap}(S\setminus S')
            +\operatorname{cap}(S'\setminus S)
            <4\pi.
      \end{align}
      Hence at least one of the two terms on the left is strictly less than \(2\pi\).
      If
      \(\operatorname{cap}(S\setminus S')<2\pi\), replace \(S\) by \(S\setminus S'\); otherwise, replace \(S'\) by \(S'\setminus S\).
      If the resulting set is empty, we discard it from \(\mathcal F\).
      This operation leaves \(\bigcup_{S\in\mathcal F}S\) unchanged, while preserving \(\operatorname{cap}(S)<2\pi\) for every \(S\in\mathcal F\).
      On the other hand, the quantity
      \begin{align}
            \sum_{S\in\mathcal F}\# S
      \end{align}
      strictly decreases, since \(S\cap S'\neq\emptyset\).
      Since this quantity is a nonnegative integer and strictly decreases at each operation, the procedure terminates after finitely many steps.
      At that point, \(\mathcal F\) consists of pairwise disjoint sets \(S_1,\ldots,S_m\), each satisfying
      \begin{align}
            \operatorname{cap}(S_i)<2\pi.
      \end{align}
      Let
      \begin{align}
      U:=\bigcup_{i=1}^m S_i.
      \end{align}
      By construction, \(U\) contains every zero \(z\in Z_\rho\) with \(d_z>0\), since the above operations preserve the union of the sets in \(\mathcal F\).

      By \eqref{eq:unwinding-zero-degree}, we have
      \(d(S_i)=0\) for every \(i\). Since the sets are pairwise disjoint,
      \begin{align}
            d(U)=\sum_{i=1}^m d(S_i)=0.
      \end{align}
      However, every zero outside \(U\) has nonpositive degree. Thus
      \begin{align}
            d(U)
            =d(Z_\rho)-d(Z_\rho\setminus U)
            \geq d(Z_\rho)
            =\sum_{i=1}^k d_i
            \geq1,
      \end{align}
      which is a contradiction.
      This proves \eqref{eq:unwinding-selected-zero}.

      \medskip
      \noindent
      \textit{Step 5.}
      Fix a zero \(z_0\) satisfying \eqref{eq:unwinding-selected-zero}.
      In this step, we show that, for every \(\chi\in\mathcal V_\rho\) satisfying
      \begin{align}
            0 \leq \chi \leq 1, \qquad
            \chi(z_0) = 1,
      \end{align}
      we have
      \begin{align}
            T(\chi) \geq 2\pi.
            \label{eq:unwinding-T-lower}
      \end{align}

      Let \(0<\varepsilon<1\) and \(0<t<1-\varepsilon\).
      Define
      \begin{align}
            \chi_t := \min\left\{1, \frac{(\chi-t)_+}{\varepsilon}\right\}.
      \end{align}
      Since \(\chi\in\mathcal V_\rho\), we also have \(\chi_t\in\mathcal V_\rho\).
      For each fixed \(t\in(0,1-\varepsilon)\), the chain rule gives
      \begin{align}
            \nabla\chi_t = \frac{1}{\varepsilon}\nabla\chi\, \mathbf 1_{\{t < \chi < t+\varepsilon\}}
            \qquad\text{a.e. in }\R^2,
      \end{align}
      and
      \begin{align}
            0 \leq \chi_t \leq \mathbf 1_{\{\chi>t\}}.
      \end{align}
      For each fixed \(x\in\R^2\), the set of \(t\in(0,1-\varepsilon)\) satisfying
      \(t<\chi(x)<t+\varepsilon\) has measure at most \(\varepsilon\).
      Consequently,
      \begin{align}
            \int_0^{1-\varepsilon} |\nabla\chi_t(x)|\dd t \leq |\nabla\chi(x)|
            \qquad\text{for a.e. }x\in\R^2.
      \end{align}
      Similarly,
      \begin{align}
            \int_0^{1-\varepsilon}\chi_t(x)\dd t
            \leq
            \int_0^1\mathbf1_{\{\chi(x)>t\}}\dd t
            =\chi(x).
      \end{align}
      Integrating these inequalities and applying Fubini's theorem, we obtain
      \begin{align}
            \int_0^{1-\varepsilon} T(\chi_t)\dd t
            \leq \int_{\R^2} \rho^{-2}|\nabla u|\,|\nabla\chi|\dd x + \int_{\R^2} |u|\chi\dd x = T(\chi).
            \label{eq:unwinding-layer-integral}
      \end{align}
      We now apply \eqref{eq:unwinding-selected-zero}.
      For each \(i=1,\ldots,k\), the value \(\chi_t(z_i)\) belongs to \(\{0,1\}\) unless
      \begin{align}
            t \in (\chi(z_i)-\varepsilon, \chi(z_i)).
      \end{align}
      We therefore define
      \begin{align}
            I_\varepsilon
            := (0, 1-\varepsilon) \setminus \bigcup_{i=1}^k (\chi(z_i)-\varepsilon, \chi(z_i)).
      \end{align}
      Since each interval has length \(\varepsilon\), we have
      \begin{align}
            |I_\varepsilon| \geq 1 - (k+1)\varepsilon.
      \end{align}
      For every \(t\in I_\varepsilon\), we have
      \begin{align}
            \chi_t(z_i)\in\{0,1\}
            \qquad\text{for all } i=1,\ldots,k.
      \end{align}
      Moreover, since \(t<1-\varepsilon\) and \(\chi(z_0)=1\), we have
      \begin{align}
            \chi_t(z_0) = 1.
      \end{align}
      Thus, for each \(t\in I_\varepsilon\), setting
      \begin{align}
            S_t := \{z_i\in Z_\rho\mid\chi_t(z_i)=1\},
      \end{align}
      we have \(z_0\in S_t\) and \(\chi_t\in\mathcal K(S_t)\).
      It follows from \eqref{eq:unwinding-selected-zero} that
      \begin{align}
            T(\chi_t)
            \geq \operatorname{cap}(S_t)
            \geq 2\pi
            \qquad\text{for all }t\in I_\varepsilon.
      \end{align}
      Consequently, using \eqref{eq:unwinding-layer-integral},
      \begin{align}
            T(\chi)
            &\geq \int_0^{1-\varepsilon} T(\chi_t) \dd t\\
            &\geq \int_{I_\varepsilon} T(\chi_t) \dd t\\
            &\geq 2\pi |I_\varepsilon|\\
            &\geq 2\pi\bigl(1-(k+1)\varepsilon\bigr).
      \end{align}
      Letting \(\varepsilon\to0\) proves \eqref{eq:unwinding-T-lower}.

      \medskip
      \noindent
      \textit{Step 6.}
      We finally prove \eqref{eq:unwinding}, using the zero \(z_0\) fixed in Step 5.
      Let \(v\in\mathcal V_\rho\).
      If \(v(z_0)\leq0\), then
      \begin{align}
            2\pi v(z_0)-\frac{1}{2}\|v\|_\rho^2
            \leq0\leq M(\rho;d).
      \end{align}
      Suppose now that \(v(z_0)>0\), and define
      \begin{align}
            \widetilde v:=\min\{v_+,v(z_0)\}.
      \end{align}
      Then \(\widetilde v\in\mathcal V_\rho\), and
      \begin{align}
            \widetilde v(z_0) = v(z_0), \qquad
            0 \leq \widetilde v \leq v(z_0), \qquad
            |\widetilde v|\leq|v|.
      \end{align}
      Moreover, the chain rule gives
      \begin{align}
            |\nabla\widetilde v|\leq|\nabla v|
            \quad\text{a.e. in }\R^2.
      \end{align}
      Consequently,
      \begin{align}
            \|\widetilde v\|_\rho\leq\|v\|_\rho.
      \end{align}
      Applying \eqref{eq:unwinding-T-lower} to \(\chi=\widetilde v/v(z_0)\), we obtain
      \begin{align}
            2\pi \leq T\left(\frac{\widetilde v}{v(z_0)}\right)
            = \frac{1}{v(z_0)}T(\widetilde v).
      \end{align}
      Hence, by \eqref{eq:unwinding-T-bound} and the preceding inequality, we obtain
      \begin{align}
            2\pi v(z_0)
            \leq T(\widetilde v)
            \leq\|u\|_\rho\|\widetilde v\|_\rho
            \leq\|u\|_\rho\|v\|_\rho.
      \end{align}
      Thus
      \begin{align}
            2\pi v(z_0) - \frac{1}{2}\|v\|_\rho^2
            &\leq \|u\|_\rho\|v\|_\rho - \frac{1}{2}\|v\|_\rho^2\\
            &\leq \frac{1}{2}\|u\|_\rho^2\\
            &= M(\rho;d),
      \end{align}
      where the last two inequalities follow from \eqref{eq:unwinding-u-norm} and
      \begin{align}
            ab - \frac{1}{2}b^2 \leq \frac{1}{2}a^2 \qquad\text{for all }a,b\in\R.
      \end{align}
      We have therefore shown that
      \begin{align}
            2\pi v(z_0)-\frac{1}{2}\|v\|_\rho^2
            \leq M(\rho;d)
            \qquad\text{for all }v\in\mathcal V_\rho.
      \end{align}
      Taking the supremum over \(v\in\mathcal V_\rho\) proves
      \begin{align}
            M(\rho;z_0) \leq M(\rho;d).
      \end{align}
      This completes the proof.
\end{proof}

For a configuration \((\phi,A)\) satisfying the assumptions of Lemma~\ref{lem:weak} with \(N(\phi,A)=1\), the local degrees satisfy
\begin{align}
      \sum_{z\in Z_\rho}d_z = 1
\end{align}
by \eqref{eq:sum-local-degrees}.
Thus, by Theorem~\ref{thm:uw}, there exists \(z_0\in Z_\rho\) with \(d_{z_0}>0\) such that
\begin{align}
      M(\rho; z_0) \leq M(\rho; d).
\end{align}
Combining this with \eqref{eq:weak-energy}, we obtain
\begin{align}
      E_\lambda(\phi,A)
      \geq \frac{1}{2}\int_{\R^2}|\nabla\rho|^2\dd x
      + \frac{\lambda}{8}\int_{\R^2}(1-\rho^2)^2\dd x
      + M(\rho;z_0).
\end{align}
Thus, the lower bound for a general degree assignment can be reduced to one involving a unit degree concentrated at a single zero.

\section{Rearrangement}
\label{sec:rearr}
Throughout this section, we assume that \(\rho\in\cP\), so that \(\rho\) satisfies \textup{(H1)} and \textup{(H2)} in Definition~\ref{def:modulus-classes}.
We denote by \(L\) a Lipschitz constant of \(\rho\).

Starting from a given modulus \(\rho\), we construct an axisymmetric comparison configuration and estimate its energy.
The resulting estimate involves a nonnegative quantity measuring the excess perimeter of the level sets over that of disks with the same area.
This quantitative estimate will be used in the subsequent comparison of the magnetic and current contributions to the energy.

\begin{lemma}\label{lem:profile}
      \begin{enumerate}[label=\textup{(\alph*)},leftmargin=2.2em]
            \item Define \(\mu:[0,1)\to[0,\infty)\) by
            \begin{align}
                  \mu(h) := |\{x\in\R^2 \mid \rho(x)<h\}|.
            \end{align}
            Then \(\mu\) is finite, continuous, and strictly increasing.
            Moreover, for every \(h_1\in(0,1)\), \(\mu\) is absolutely continuous on \([0,h_1]\), and
            \begin{align}
                  \mu'(h) = \int_{\{\rho=h\}} \frac{1}{|\nabla\rho|}\,\dd\cH
                  \qquad\text{for a.e. }h\in(0,1).
            \end{align}
            Here \(\cH\) denotes the one-dimensional Hausdorff measure.

            \item Let \(F : [0,\infty) \to [0,1)\) be the inverse of the strictly
            increasing function
            \begin{align}
                  h \longmapsto \sqrt{\frac{\mu(h)}{\pi}}.
            \end{align}
            Then \(F(0)=0\), \(F\) is strictly increasing, and
            \begin{align}
                  \lim_{r\to\infty}F(r) = 1.
            \end{align}
            Furthermore, \(F\) is Lipschitz continuous with Lipschitz constant \(L\), and
            \begin{align}
                  0 \le F(r) \le Lr.
            \end{align}
            In addition,
            \begin{align}
                  F'(r) > 0 \qquad\text{for a.e. } r > 0,
            \end{align}
            and \(F^{-1}\) is locally absolutely continuous on \([0,1)\).

            \item Define
            \begin{align}
                  \rho^\#(x) := F(|x|), \qquad
                  s := F^{-1}\circ\rho.
            \end{align}
            Then \(s\) is continuous and, for every \(t>0\),
            \begin{align}
                  \left|\{x\in\mathbb R^2 \mid s(x)<t\}\right|
                  = \left|\{x\in\mathbb R^2 \mid s(x)\le t\}\right|
                  = \pi t^2,
            \end{align}
            and hence, for every nonnegative measurable function \(\Psi\),
            \begin{align}
                  \int_{\R^2}\Psi(s(x))\,\dd x
                  = 2\pi\int_0^\infty \Psi(t)t\,\dd t
                  = \int_{\R^2} \Psi(|x|)\,\dd x.
            \end{align}
            In particular,
            \begin{align}
                  \int_{\R^2} (1-\rho^2)^2\,\dd x
                  = \int_{\R^2} (1-(\rho^\#)^2)^2\,\dd x.
            \end{align}

            \item Set
            \begin{align}
                  P(t) := \cH(\{\rho=F(t)\}), \qquad
                  y(t) := P(t) - 2\pi t.
            \end{align}
            Then,
            \begin{align}
                  P(t) &< \infty \quad\text{for a.e. }t >0,\\
                  y(t) &\ge 0 \quad\text{for a.e. }t >0.
            \end{align}
            Moreover, for every nonnegative measurable function \(\Psi\),
            \begin{equation}
                  \int_{\R^2} \Psi(s(x))|\nabla\rho(x)|\,\dd x
                  = \int_0^\infty \Psi(t)P(t)F'(t)\,\dd t.
            \end{equation}

            \item Define
            \begin{align}
                  \delta_{\mathrm{Dir}}
                  := \frac{1}{2}\int_{\R^2} \left(|\nabla\rho|^2 - |\nabla\rho^\#|^2\right)\dd x
            \end{align}
            and
            \begin{align}
                  \delta_{\mathrm{iso}}
                  := \int_0^\infty F'(t)^2 \left[y(t) + \frac{y(t)^2}{4\pi t}\right]\dd t.
            \end{align}
            Then
            \begin{align}
                  0 \le  \delta_{\mathrm{iso}}
                  \le \delta_{\mathrm{Dir}}
                  < \infty.
            \end{align}
      \end{enumerate}
\end{lemma}
We call \(F\) the \emph{profile} of \(\rho\), and \(\rho^\#\) the \emph{radial rearrangement} of \(\rho\).
The function \(s(x)\) is the radius of the disk having the same area as the sublevel set \(\{\rho<\rho(x)\}\).
The quantity \(y(t)\) measures the excess length of the level set \(\{s=t\}\) over the circumference of the disk of radius \(t\).

\begin{proof}
      \textit{(a)}
      Since \(\rho(x)\to1\) as \(|x|\to\infty\), the sublevel set \(\{\rho<h\}\) is bounded for every \(h<1\).
      Thus \(\mu(h)<\infty\).
      To prove the continuity of \(\mu\), we first show that every level set \(\{\rho=h\}\), \(0\le h<1\), has Lebesgue measure zero.
      For \(h>0\), the gradient of a Lipschitz function vanishes almost everywhere on its level sets:
      \begin{align}
            \nabla\rho=0
            \qquad\text{a.e. on }\{\rho=h\}.
      \end{align}
      Hence \textup{(H2)} implies
      \begin{align}
            |\{\rho=h\}| = 0.
      \end{align}
      For \(h=0\), the same conclusion follows from the finiteness of \(Z_\rho\).
      We now prove the continuity of \(\mu\).
      Fix \(h\in[0,1)\) and let \((h_n)\subset[0,1)\) be an arbitrary sequence converging to \(h\).
      Since \(|\{\rho=h\}|=0\), we have
      \begin{align}
            \mathbf 1_{\{\rho<h_n\}} \longrightarrow \mathbf 1_{\{\rho<h\}}
            \qquad\text{a.e. in }\mathbb R^2.
      \end{align}
      Choose \(H\) with \(h<H<1\).
      Since \(\rho(x)\to1\) as \(|x|\to\infty\), there exists \(R>0\) such that \(\rho(x)>H\) for \(|x|\ge R\).
      Thus, for all sufficiently large \(n\),
      \begin{align}
            0 \le \mathbf 1_{\{\rho<h_n\}} \le \mathbf 1_{\bD_R}.
      \end{align}
      The dominated convergence theorem yields
      \begin{align}
            \mu(h_n)\longrightarrow\mu(h).
      \end{align}
      Since \((h_n)\) is arbitrary, \(\mu\) is continuous on \([0,1)\).
      Next, we show that \(\mu\) is strictly increasing.
      Let \(0\le h_1<h_2<1\).
      Since \(\rho\) is continuous, vanishes somewhere, and tends to \(1\) at infinity, the set \(\{h_1<\rho<h_2\}\) is a nonempty open set.
      Hence
      \begin{align}
            \mu(h_2) - \mu(h_1)
            &= |\{h_1\le\rho<h_2\}|\\
            &\ge |\{h_1<\rho<h_2\}| > 0.
      \end{align}
      Thus \(\mu\) is strictly increasing.
      It remains to establish absolute continuity and the formula for \(\mu'\).
      By the coarea formula (see, e.g., \cite[Theorem 3.11]{EG}), for \(0\le h_1<h_2<1\),
      \begin{align}
            \mu(h_2)-\mu(h_1)
            &= |\{h_1<\rho<h_2\}|\\
            &= \int_{h_1}^{h_2} \left(\int_{\{\rho=h\}} \frac{1}{|\nabla\rho|}\,\dd\cH\right) \dd h.
      \end{align}
      Here we have used the fact that \(\nabla\rho\ne0\) a.e. on \(\{h_1<\rho<h_2\}\), which follows from \textup{(H2)}.
      For every \(H\in(0,1)\), the preceding identity with \(h_1=0\) gives
      \begin{align}
            \mu(h) = \int_0^h \left(\int_{\{\rho=t\}} \frac{1}{|\nabla\rho|}\,\dd\cH\right)\dd t, \qquad 0\le h\le H.
      \end{align}
      Since \(\mu(H)<\infty\), the integrand belongs to \(L^1((0,H))\).
      Hence \(\mu\) is absolutely continuous on \([0,H]\), and
      \begin{align}
            \mu'(h) = \int_{\{\rho=h\}} \frac{1}{|\nabla\rho|}\,\dd\cH
            \qquad\text{for a.e. }h\in(0,H).
      \end{align}

      \medskip
      \noindent
      \textit{(b)}
      Set
      \begin{align}
            G(h):=\sqrt{\frac{\mu(h)}{\pi}},
            \qquad 0\le h<1.
      \end{align}
      Since \(0\le\rho(x)<1\) for every \(x\in\R^2\), the sets \(\{\rho<h\}\) increase to \(\R^2\) as \(h\uparrow1\).
      Hence \(\mu(h)\to\infty\).
      By (a), \(G\) is continuous and strictly increasing, with \(G(0)=0\) and \(G(h)\to\infty\) as \(h\uparrow1\).
      Thus \(G\) maps \([0,1)\) bijectively onto \([0,\infty)\), and \(F=G^{-1}\).
      In particular, \(F(0)=0\), \(F\) is strictly increasing, and \(F(r)\to1\) as \(r\to\infty\).

      Applying the coarea formula and using the \(L\)-Lipschitz continuity of \(\rho\), we obtain, for every \(h_0\in(0,1)\),
      \begin{align}
            \int_0^{h_0}\cH(\{\rho=h\})\,\dd h
            &= \int_{\{0<\rho<h_0\}}|\nabla\rho|\,\dd x\\
            &\le L\mu(h_0)<\infty.
      \end{align}
      Hence \(\cH(\{\rho=h\})<\infty\) for a.e. \(h\in(0,1)\).
      For such \(h\), by \cite[Theorems 5.16 and 5.23]{EG} and the inclusion \(\partial\{\rho<h\}\subset\{\rho=h\}\), we have
      \begin{align}
            \cH(\{\rho=h\})
            &\ge \Per(\{\rho<h\})\\
            &\ge 2\sqrt{\pi\mu(h)},
      \end{align}
      where the second inequality follows from the isoperimetric inequality \cite[Theorem 14.1]{Ma}.
      Combining (a) with \(|\nabla\rho|\le L\) and the preceding estimate, we obtain
      \begin{align}
            \mu'(h)
            &\ge \frac{1}{L}\cH(\{\rho=h\})\\
            &\ge \frac{2\sqrt{\pi\mu(h)}}{L}
            \qquad\text{for a.e. }h\in(0,1).
            \label{eq:mu-lower}
      \end{align}
      Consequently,
      \begin{align}
            G'(h) = \frac{\mu'(h)}{2\sqrt{\pi\mu(h)}}
            \ge \frac{1}{L}
            \qquad\text{for a.e. }h\in(0,1).
            \label{eq:G-lower}
      \end{align}
      Since \(\mu\) is locally absolutely continuous and positive on \((0,1)\), so is \(G\).
      Integrating \eqref{eq:G-lower} over \([\delta,h]\) and letting \(\delta\downarrow0\), we obtain
      \begin{align}
            G(h) = \int_0^h G'(t)\,\dd t.
      \end{align}
      Here we used the continuity of \(G\) at \(0\) and the monotone convergence theorem.
      Hence \(G\) is locally absolutely continuous on \([0,1)\).
      Integrating \eqref{eq:G-lower}, we obtain
      \begin{align}
            G(h_2) - G(h_1) \ge \frac{h_2-h_1}{L}
            \qquad (0\le h_1<h_2<1).
      \end{align}
      Since \(F=G^{-1}\), it follows that
      \begin{align}
            0 \le F(r_2)-F(r_1) \le L(r_2-r_1)
            \qquad (0\le r_1<r_2).
      \end{align}
      In particular, \(F\) is \(L\)-Lipschitz and \(0\le F(r)\le Lr\).

      Finally, since \(G\) is locally absolutely continuous, it maps null sets to null sets.
      Thus, using \eqref{eq:G-lower} and the Lipschitz continuity of \(F\), we may differentiate \(G(F(r))=r\) for a.e. \(r>0\), obtaining
      \begin{align}
            G'(F(r))F'(r) = 1.
      \end{align}
      Consequently, \(F'(r)>0\) for a.e. \(r>0\).

      \medskip
      \noindent
      \textit{(c)}
      Since \(G=F^{-1}\) and \(\rho\) are continuous, the function \(s=G\circ\rho\) is continuous.
      For every \(t>0\), we have
      \begin{align}
            \{s<t\} = \{\rho<F(t)\}.
      \end{align}
      Hence, by the definition of \(F\),
      \begin{align}
            |\{s<t\}| = \mu(F(t)) = \pi t^2.
      \end{align}
      Moreover, (a) gives
      \begin{align}
            |\{s=t\}| = |\{\rho=F(t)\}| = 0.
      \end{align}
      It follows that
      \begin{align}
            |\{s\le t\}| = \pi t^2.
      \end{align}
      Thus \(s\) and the radial function \(x\mapsto|x|\) have the same distribution.
      Consequently, for every nonnegative measurable function \(\Psi\),
      \begin{align}
            \int_{\R^2} \Psi(s(x))\,\dd x
            = 2\pi\int_0^\infty \Psi(t)t\,\dd t
            = \int_{\R^2} \Psi(|x|)\,\dd x.
      \end{align}
      Taking \(\Psi(t):=(1-F(t)^2)^2\) and using \(\rho(x)=F(s(x))\) and \(\rho^\#(x)=F(|x|)\), we obtain
      \begin{align}
            \int_{\R^2}(1-\rho^2)^2\,\dd x
            = \int_{\R^2}(1-(\rho^\#)^2)^2\,\dd x.
      \end{align}

      \medskip
      \noindent
      \textit{(d)}
      Set
      \begin{align}
            P(t):=\cH(\{\rho=F(t)\}),
            \qquad
            y(t):=P(t)-2\pi t.
      \end{align}
      By the coarea formula, for every nonnegative measurable function \(\Psi\),
      \begin{align}
            \int_{\R^2}\Psi(s(x)) |\nabla\rho(x)|\,\dd x
            = \int_0^1 \Psi(F^{-1}(h))
            \cH(\{\rho=h\})\,\dd h.
      \end{align}
      Changing variables \(h=F(t)\), we obtain
      \begin{align}
            \int_{\R^2} \Psi(s(x))|\nabla\rho(x)|\,\dd x
            = \int_0^\infty \Psi(t)P(t)F'(t)\,\dd t.
      \end{align}
      Taking \(\Psi=\mathbf 1_{[0,R]}\), we see that
      \begin{align}
            \int_0^R P(t)F'(t)\,\dd t
            = \int_{\{s\le R\}}|\nabla\rho|\,\dd x
            < \infty.
      \end{align}
      Indeed, \(\{s\le R\}=\{\rho\le F(R)\}\) is bounded and \(|\nabla\rho|\le L\) a.e. in \(\R^2\).
      Since \(F'(t)>0\) for a.e. \(t\in(0,\infty)\) by (b), this implies \(P(t)<\infty\) for a.e. \(t\in(0,\infty)\).
      Furthermore, for a.e. \(t>0\), applying the perimeter bound and the isoperimetric inequality as in (b) to the bounded open set \(\{\rho<F(t)\}\), we obtain
      \begin{align}
            P(t)
            &\ge\Per(\{\rho<F(t)\})\\
            &\ge2\sqrt{\pi\mu(F(t))}
            =2\pi t.
      \end{align}
      Therefore \(y(t)\ge0\) for a.e. \(t>0\).

      \medskip
      \noindent
      \textit{(e)}
      The inequality \(\delta_{\mathrm{Dir}}\geq\delta_{\mathrm{iso}}\) corresponds to the quantitative P\'olya--Szeg\H{o} estimate in \cite[(2.17)]{CEFT}.
      For completeness, we give the proof in our setting.

      Since \(\mu(0)=0\) and \(\mu\) is strictly increasing by (a), \eqref{eq:mu-lower} gives \(\mu'(h)>0\) for a.e. \(h\in(0,1)\).
      By the Cauchy--Schwarz inequality and the identity in (a), we have, for almost every \(h\in(0,1)\),
      \begin{align}
            \cH(\{\rho=h\})^2
            &\le \left(\int_{\{\rho=h\}} |\nabla\rho|\,\dd\cH\right)
            \left(\int_{\{\rho=h\}} \frac{1}{|\nabla\rho|}\,\dd\cH\right)\\
            &= \mu'(h) \int_{\{\rho=h\}} |\nabla\rho|\,\dd\cH.
            \label{eq:profile}
      \end{align}
      Dividing by \(\mu'(h)\) and applying the coarea formula, we obtain
      \begin{align}
            \frac{1}{2}\int_{\R^2}|\nabla\rho|^2\,\dd x
            &= \frac{1}{2}\int_0^1 \left(
                  \int_{\{\rho=h\}} |\nabla\rho|\,\dd\cH
            \right)\dd h\\
            &\ge \frac{1}{2}\int_0^1 \frac{\cH(\{\rho=h\})^2}{\mu'(h)}\,\dd h.
      \end{align}
      Differentiating the identity \(\mu(F(t))=\pi t^2\), we have
      \begin{align}
            \mu'(F(t))F'(t) = 2\pi t
            \qquad\text{for a.e. }t>0.
            \label{eq:profile-chain}
      \end{align}
      Changing variables \(h=F(t)\) and using \eqref{eq:profile-chain}, we deduce that
      \begin{align}
            \frac{1}{2}\int_{\R^2}|\nabla\rho|^2\,\dd x
            &\ge \frac{1}{2}\int_0^\infty \frac{P(t)^2F'(t)}{\mu'(F(t))}\,\dd t\\
            &= \frac{1}{4\pi} \int_0^\infty F'(t)^2P(t)^2\,\frac{\dd t}{t}.
            \label{eq:profile-dir-lower}
      \end{align}
      On the other hand, since \(F\) is Lipschitz, \(\rho^\#(x)=F(|x|)\) is Lipschitz and
      \begin{align}
            \nabla\rho^\#(x)
            = F'(|x|)\frac{x}{|x|}
            \qquad\text{for a.e. }x\in\R^2.
      \end{align}
      Thus, in polar coordinates,
      \begin{align}
            \frac{1}{2}\int_{\R^2}|\nabla\rho^\#|^2\,\dd x
            = \pi\int_0^\infty F'(t)^2t\,\dd t
            = \frac{1}{4\pi} \int_0^\infty F'(t)^2(2\pi t)^2\,\frac{\dd t}{t}.
      \end{align}
      By (d), \(P(t)\ge2\pi t\) for a.e. \(t>0\).
      Hence \eqref{eq:profile-dir-lower} and the polar coordinate formula above yield
      \begin{align}
            \frac{1}{2}\int_{\R^2}|\nabla\rho^\#|^2\,\dd x
            &\le\frac{1}{4\pi}
            \int_0^\infty F'(t)^2P(t)^2\frac{\dd t}{t}\\
            &\le\frac{1}{2}\int_{\R^2}|\nabla\rho|^2\,\dd x
            <\infty,
      \end{align}
      where the last inequality follows from (H1).
      Thus \(\nabla\rho^\#\in L^2(\R^2)\) and \(\delta_{\mathrm{Dir}}<\infty\).
      Subtracting the preceding identity from \eqref{eq:profile-dir-lower}, we find that
      \begin{align}
            \delta_{\mathrm{Dir}}
            &\ge \frac{1}{4\pi} \int_0^\infty F'(t)^2 \frac{P(t)^2 - (2\pi t)^2}{t}\,\dd t\\
            &= \int_0^\infty F'(t)^2 \left[y(t) + \frac{y(t)^2}{4\pi t}\right]\dd t\\
            &=\delta_{\mathrm{iso}},
      \end{align}
      where we used \(P(t)=2\pi t+y(t)\) in the second equality.
      Since \(y(t)\ge0\) for a.e. \(t>0\) by (d), we conclude that
      \begin{align}
            0\le\delta_{\mathrm{iso}}
            \le\delta_{\mathrm{Dir}}<\infty.
      \end{align}
\end{proof}

\begin{lemma}\label{lem:radial}
      Let \(F\) be the profile given by Lemma~\ref{lem:profile}.
      For \(W\in AC_{\loc}([0,\infty);\R)\), define
      \begin{align}
            I(W) :=\int_0^\infty \left(F(r)^2W(r)^2 + W'(r)^2\right)\frac{\dd r}{r}.
      \end{align}
      Then there exists a unique minimizer \(W_0\) of \(I\) among all \(W\in AC_{\loc}([0,\infty);\R)\) satisfying
      \begin{align}
            W(0)=1, \qquad I(W)<\infty.
      \end{align}
      Set
      \begin{align}
            B_0(r) := -\frac{W_0'(r)}{r},
            \qquad r>0.
      \end{align}
      Then the following properties hold.
      \begin{enumerate}[label=\textup{(\alph*)},leftmargin=2.2em]
            \item The functions \(W_0\) and \(B_0\) belong to
            \(C^1((0,\infty))\) and satisfy
            \begin{equation}\label{eq:radial-WB}
                  W_0'=-rB_0,\qquad
                  B_0'=-\frac{F^2W_0}{r}.
            \end{equation}

            \item We have
            \begin{align}
                  0<W_0(r)<1,\qquad B_0(r)>0
                  \qquad\text{for all }r>0.
            \end{align}
            Both \(W_0\) and \(B_0\) are strictly decreasing, and
            \begin{align}
                  \lim_{r\to\infty}W_0(r)
                  =
                  \lim_{r\to\infty}B_0(r)=0.
            \end{align}
            Moreover, the limit
            \begin{align}
                  B_0(0):=\lim_{r\downarrow0}B_0(r)
            \end{align}
            exists and is finite.
            In addition, \(W_0\) satisfies
            \begin{align}
                  1 - W_0(r) \leq \frac{1}{2} B_0(0)r^2
                  \qquad\text{for all }r\geq0.
            \end{align}

            \item The minimum of \(I\) satisfies
            \begin{align}
                  I(W_0) = \int_0^\infty \left(\frac{F^2W_0^2}{r^2}+B_0^2\right)r\,\dd r
                  = B_0(0).
                  \label{eq:radial-I}
            \end{align}

            \item The axisymmetric configuration
            \begin{align}
                  c^\# := \left(F(r)e^{i\theta}, (1-W_0(r))\nabla\theta\right)
            \end{align}
            where \((r,\theta)\) are the polar coordinates on \(\R^2\), belongs to \(\mathcal R\) and satisfies
            \begin{align}
                  E_\lambda(c^\#)
                  = \frac{1}{2} \int_{\R^2} |\nabla\rho^\#|^2\dd x
                  + \frac{\lambda}{8} \int_{\R^2} (1-\rho^2)^2\dd x
                  + \pi B_0(0).
            \end{align}
      \end{enumerate}
\end{lemma}

\begin{proof}
      We first establish the existence and uniqueness of the minimizer.
      Define
      \begin{align}
            \mathcal H_F := \left\{W\in AC_{\loc}([0,\infty);\R) \;\middle|\; I(W)<\infty \right\},
      \end{align}
      and equip this space with the inner product
      \begin{align}
            \langle U, V\rangle_{\mathcal H_F}
            := \int_0^\infty \left(F^2UV + U'V'\right)\frac{\dd r}{r}.
      \end{align}
      By Lemma~\ref{lem:profile}, \(F\) is strictly increasing with \(F(0)=0\).
      In particular, \(F(r)>0\) for \(r>0\), so this defines an inner product.

      We first show that \(\mathcal H_F\) is complete.
      Let \((W_n)\) be a Cauchy sequence in \(\mathcal H_F\).
      By the completeness of \(L^2((0,\infty),\dd r/r)\), there exist \(u,v\in L^2((0,\infty),\dd r/r)\) such that
      \begin{align}
            F W_n \to u, \qquad W_n' \to v
            \quad\text{in }L^2((0,\infty),\dd r/r).
      \end{align}
      For every \(0<a<b<\infty\), we have \(F(r)\geq F(a)>0\) on \([a,b]\).
      Consequently, there exists a constant \(C_{a,b}>0\) such that
      \begin{align}
            \|U\|_{H^1(a,b)} \leq C_{a,b}\|U\|_{\mathcal H_F}
            \quad\text{for all }U\in\mathcal H_F.
      \end{align}
      It follows that there exists \(W\) such that
      \begin{align}
            W_n\to W\quad\text{in }H^1_{\loc}((0,\infty)).
      \end{align}
      Since \(F\) is locally bounded, we obtain \(FW_n\to FW\) and \(W_n'\to W'\) in \(L^2_{\loc}((0,\infty))\).
      By uniqueness of limits, we have
      \begin{align}
            u &= FW \quad\text{a.e. in }(0,\infty),\\
            v &= W' \quad\text{a.e. in }(0,\infty).
      \end{align}
      In particular, \(W'\in L^2((0,\infty),\dd r/r)\), and hence, for every \(R>0\),
      \begin{align}
            \int_0^R|W'(r)|\,\dd r
            \leq \left(\int_0^R|W'(r)|^2\frac{\dd r}{r}\right)^{1/2} \left(\int_0^Rr\,\dd r\right)^{1/2}
            <\infty.
      \end{align}
      Thus \(W\) extends to an absolutely continuous function on \([0,R]\) for every \(R>0\).
      Since \(FW,W'\in L^2((0,\infty),\dd r/r)\), we have \(W\in\mathcal H_F\), and
      \begin{align}
            \|W_n-W\|_{\mathcal H_F} \longrightarrow 0.
      \end{align}
      This proves the completeness of \(\mathcal H_F\).

      Next, we show that the evaluation map \(W\mapsto W(0)\) is continuous on \(\mathcal H_F\).
      For every \(r>0\), the Cauchy--Schwarz inequality yields
      \begin{align}
            |W(r)-W(0)|
            &\leq \left(\int_0^r |W'(t)|^2\frac{\dd t}{t}\right)^{1/2} \left(\int_0^r t\,\dd t\right)^{1/2}\\
            &\leq \frac{r}{\sqrt2}\|W\|_{\mathcal H_F}.
      \end{align}
      In particular, for \(1\leq r\leq2\),
      \begin{align}
            |W(0)| \leq |W(r)| + \sqrt2\|W\|_{\mathcal H_F}.
      \end{align}
      Squaring and integrating with respect to \(\dd r/r\) over \([1,2]\), we obtain
      \begin{align}
            |W(0)|^2\log2
            &\leq 2\int_1^2 |W(r)|^2\frac{\dd r}{r} + 4\log2\,\|W\|_{\mathcal H_F}^2\\
            &\leq \left(\frac{2}{F(1)^2} + 4\log2\right) \|W\|_{\mathcal H_F}^2.
      \end{align}
      Here we used \(F(r)\geq F(1)>0\) on \([1,2]\).
      Thus the evaluation map \(W\mapsto W(0)\) is continuous on \(\mathcal H_F\), and hence the affine subspace
      \begin{align}
            \mathcal A_F := \{W \in \mathcal H_F \mid W(0)=1\}
      \end{align}
      is closed.
      It is also nonempty.
      Indeed, choose a smooth compactly supported function \(\eta\) on \([0,\infty)\) that equals \(1\) near the origin.
      Since \(F(r)\leq Lr\) and \(\eta'=0\) near \(r=0\), we have
      \begin{align}
            \int_0^\infty \left(F^2\eta^2 + \eta'^2\right)\frac{\dd r}{r}<\infty.
      \end{align}
      Hence \(\eta\in\mathcal A_F\).
      By the Hilbert space projection theorem, there exists a unique element \(W_0\in\mathcal A_F\) that minimizes
      \begin{align}
            I(W)=\|W\|_{\mathcal H_F}^2.
      \end{align}

      \medskip
      \noindent
      \textit{(a)}
      Let \(\eta\in C_c^\infty((0,\infty))\).
      Since \(\eta(0)=0\), the function \(W_0+\varepsilon\eta\) belongs to
      \(\mathcal A_F\) for every \(\varepsilon\in\R\).
      By the minimality of \(W_0\), the first variation vanishes; that is,
      \begin{align}
            \int_0^\infty \left(F^2W_0\eta + W_0'\eta'\right)\frac{\dd r}{r}=0.
      \end{align}
      Hence, in the sense of distributions on \((0,\infty)\),
      \begin{align}
            \left(\frac{W_0'}{r}\right)'=\frac{F^2W_0}{r}.
      \end{align}
      Recalling that \(B_0=-W_0'/r\), we obtain
      \begin{align}
            B_0' = -\frac{F^2W_0}{r}
      \end{align}
      in the sense of distributions.
      Since the right-hand side is continuous, it follows that \(B_0\) admits a \(C^1\) representative.
      The identity \(W_0'=-rB_0\), initially understood in the distributional sense, then implies that \(W_0\) also admits a \(C^1\) representative.
      Thus, after choosing the \(C^1\) representatives of \(W_0\) and \(B_0\), the identities in \eqref{eq:radial-WB} hold in \((0,\infty)\).
      This proves (a).

      \medskip
      \noindent
      \textit{(b)}
      We first show that
      \begin{align}
            0 \leq W_0 \leq 1.
      \end{align}
      Indeed, the truncation
      \begin{align}
            \widetilde W_0 := \min\{\max\{W_0,0\},1\}
      \end{align}
      satisfies \(\widetilde W_0(0)=1\) and
      \begin{align}
            |\widetilde W_0|\leq|W_0|, \qquad
            |\widetilde W_0'|\leq|W_0'|
            \quad\text{a.e. in }(0,\infty).
      \end{align}
      Hence \(\widetilde W_0 \in \mathcal A_F\) and \(I(\widetilde W_0) \leq I(W_0)\).
      By the minimality and uniqueness of \(W_0\), we conclude that \(\widetilde W_0=W_0\).

      It follows from \eqref{eq:radial-WB} that \(B_0'\leq0\), so \(B_0\) is nonincreasing.
      Moreover,
      \begin{align}
            \int_0^\infty B_0(r)^2r\,\dd r
            = \int_0^\infty |W_0'(r)|^2\frac{\dd r}{r}
            \leq I(W_0) < \infty.
      \end{align}
      If \(B_0(r_0)<0\) for some \(r_0>0\), its monotonicity would imply
      \(B_0(r)\leq B_0(r_0)<0\) for all \(r\geq r_0\), contradicting the preceding integrability.
      Thus \(B_0\geq0\).
      Since \(B_0\) is nonincreasing and \(B_0^2r\) is integrable, we also obtain
      \begin{align}
            \lim_{r\to\infty}B_0(r)=0.
      \end{align}
      We next show that \(B_0\) has a finite limit at the origin.
      Using the bound \(F(r)\leq Lr\) from Lemma~\ref{lem:profile}(b), together with \(0\leq W_0\leq1\), we have
      \begin{align}
            |B_0'(r)| = \frac{F(r)^2W_0(r)}{r} \leq L^2r.
      \end{align}
      Consequently, for \(0<r<s\), we have
      \begin{align}
            |B_0(s) - B_0(r)| \leq \frac{L^2}{2}(s^2 - r^2).
      \end{align}
      Thus \(B_0(r)\) has a finite limit as \(r\downarrow0\).
      
      We next show that \(W_0\) and \(B_0\) are strictly positive in \((0,\infty)\).
      We first prove that \(W_0>0\) in \((0,\infty)\).
      We argue by contradiction and assume that \(W_0(r_0)=0\) holds for some \(r_0\in(0,\infty)\).
      Since \(W_0\geq0\), we have \(W_0'(r_0)=0\).
      Thus, the first equation in \eqref{eq:radial-WB} gives \(B_0(r_0)=0\).
      Hence, uniqueness for the initial-value problem associated with \eqref{eq:radial-WB} implies \((W_0,B_0)\equiv(0,0)\) in \((0,\infty)\).
      This contradicts \(W_0(0)=1\).
      Hence, \(W_0>0\) in \((0,\infty)\).
      It remains to show that \(B_0>0\) in \((0,\infty)\).
      Again we argue by contradiction and assume that \(B_0(r_0)=0\)
      holds for some \(r_0\in(0,\infty)\).
      Since \(B_0\geq0\) and \(B_0\) is nonincreasing, we have
      \(B_0(r)=0\) for all \(r\geq r_0\).
      Thus, the second equation in \eqref{eq:radial-WB} gives
      \(F(r)^2W_0(r)=0\) for all \(r>r_0\).
      However, this contradicts \(F>0\) and \(W_0>0\) in \((0,\infty)\).
      Hence, \(B_0>0\) in \((0,\infty)\).

      It follows from \eqref{eq:radial-WB} that
      \begin{align}
            W_0'(r)<0,\qquad B_0'(r)<0
            \qquad\text{for all }r>0.
      \end{align}
      Thus both functions are strictly decreasing, and
      \(0<W_0(r)<1\) for every \(r>0\).

      Since \(W_0\) is positive and decreasing, the limit
      \begin{align}
            \ell := \lim_{r\to\infty}W_0(r) \in [0,\infty)
      \end{align}
      exists.
      To show that \(\ell=0\), suppose on the contrary that \(\ell>0\).
      By Lemma~\ref{lem:profile}(b), \(F(r)\to1\) as \(r\to\infty\).
      Hence there exists \(R>0\) such that
      \begin{align}
            F(r) \geq \frac{1}{2}, \qquad W_0(r)\geq\ell
            \qquad\text{for all }r\geq R.
      \end{align}
      Hence, we obtain
      \begin{align}
            I(W_0) \geq
            \int_R^\infty F(r)^2W_0(r)^2\frac{\mathrm{d}r}{r}
            \geq \frac{\ell^2}{4}\int_R^\infty\frac{\mathrm{d}r}{r}
            = \infty,
      \end{align}
      which contradicts \(I(W_0)<\infty\).
      Thus \(\ell=0\), and consequently
      \begin{align}
            \lim_{r\to\infty}W_0(r) = 0.
      \end{align}

      Finally, integrating the first equation in \eqref{eq:radial-WB} from \(0\) to \(r\), we obtain
      \begin{align}
      1-W_0(r)=\int_0^r tB_0(t)\,\dd t.
      \end{align}
      Since \(B_0\) is nonincreasing and has a finite limit at the origin,
      \begin{align}
      1-W_0(r)
      \leq B_0(0)\int_0^r t\,\dd t
      =\frac{1}{2} B_0(0)r^2.
      \end{align}
      This proves (b).

      \medskip
      \noindent
      \textit{(c)}
      For \(0<\varepsilon<R\), the system \eqref{eq:radial-WB} gives
      \begin{align}
            \int_\varepsilon^R \left(F^2W_0^2+W_0'^2\right)\frac{\dd r}{r}
            &= \int_\varepsilon^R \left(-W_0B_0'-W_0'B_0\right)\dd r\\
            &= W_0(\varepsilon)B_0(\varepsilon) - W_0(R)B_0(R).
      \end{align}
      Letting \(\varepsilon\downarrow0\) and \(R\to\infty\), and using (b), we obtain
      \begin{align}
            I(W_0) = B_0(0).
      \end{align}
      By the first identity in \eqref{eq:radial-WB}, we obtain
      \begin{align}
            I(W_0) &= \int_0^\infty \left(F^2 W_0^2 + r^2 B_0^2\right)\frac{\dd r}{r}\\
            &= \int_0^\infty \left(\frac{F^2 W_0^2}{r^2} + B_0^2\right)r\,\dd r.
      \end{align}
      This proves (c).

      \medskip
      \noindent
      \textit{(d)}
      For \(x\in\R^2\setminus\{0\}\), let \((r,\theta)\) denote its polar coordinates.
      We define the radial and angular unit vectors by
      \begin{align}
            e_r=(\cos\theta,\sin\theta),
            \qquad
            e_\theta=(-\sin\theta,\cos\theta).
      \end{align}
      We then set
      \begin{align}
            \phi^\#(x)&:=F(r)e^{i\theta},\\
            A^\#(x)&:=(1-W_0(r))\nabla\theta.
      \end{align}

      We first verify that \(c^\#=(\phi^\#,A^\#)\) satisfies the conditions in Definition~\ref{def:class}.
      By Lemma~\ref{lem:profile}(b), \(F\) is \(L\)-Lipschitz, \(F(r)\leq Lr\), and \(F(r)\leq1\).
      In particular, \(|F'(r)|\leq L\) for a.e. \(r>0\).
      A direct calculation gives
      \begin{align}
            |\nabla\phi^\#|^2 = F'^2 + \frac{F^2}{r^2} \leq 2L^2
            \quad\text{a.e. in }\R^2\setminus\{0\}.
      \end{align}
      Moreover, since
      \begin{align}
            |\phi^\#(x)| = F(r) \leq Lr,
      \end{align}
      we may extend \(\phi^\#\) continuously to the origin by setting \(\phi^\#(0)=0\).
      The gradient bound then shows that this extension is Lipschitz in \(\R^2\).
      Consequently,
      \begin{align}
            \phi^\# \in H^1_{\loc}(\R^2;\C),
            \qquad |\phi^\#|\leq1.
      \end{align}
      Next, by (b), we have
      \begin{align}
            |A^\#(x)| = \frac{1-W_0(r)}{r}
            \leq\frac{1}{2} B_0(0)r.
      \end{align}
      Hence \(A^\#\in L^2_{\loc}(\R^2;\R^2)\).
      Since \(\nabla\theta = r^{-1}e_\theta\), direct calculation gives
      \begin{align}
            D_{A^\#}\phi^\# = e^{i\theta} \left(F'e_r + i\frac{FW_0}{r}e_\theta\right)
            \qquad\text{a.e. in }\R^2\setminus\{0\}.
      \end{align}
      Since \(\phi^\#\) is Lipschitz, its weak gradient agrees a.e. in \(\R^2\setminus\{0\}\) with its classical gradient away from the origin.
      Thus the preceding identity holds in the distributional sense on \(\R^2\).
      Since \(\rho^\#(x)=F(r)\), we have
      \begin{align}
            |\nabla\rho^\#|^2 = F'^2
            \quad\text{a.e. in }\R^2.
      \end{align}
      Thus, the preceding identity gives
      \begin{align}
            |D_{A^\#}\phi^\#|^2
            = |\nabla\rho^\#|^2 + \frac{F^2W_0^2}{r^2}
            \quad\text{a.e. in }\R^2.
      \end{align}
      Integrating and using polar coordinates, we obtain
      \begin{align}
            \int_{\R^2}|D_{A^\#}\phi^\#|^2\,\dd x
            = \int_{\R^2}|\nabla\rho^\#|^2\,\dd x + 2\pi\int_0^\infty F^2W_0^2\frac{\dd r}{r}
            < \infty.
      \end{align}
      Here, the first term is finite by Lemma~\ref{lem:profile}(e) and (H1), while the second is finite by the definition of \(I\) and \(I(W_0)<\infty\).
      Consequently,
      \begin{align}
            D_{A^\#}\phi^\#\in L^2(\R^2;\C^2).
      \end{align}
      Similarly, direct calculation gives
      \begin{align}
            \curl A^\# (x)
            = -\frac{W_0'(r)}{r}
            = B_0(r)
            \quad\text{for all }x \in \R^2\setminus\{0\}.
            \label{eq:radial-curl}
      \end{align}
      By (c), we have
      \begin{align}
            \int_{\R^2}B_0(r)^2\,\dd x
            = 2\pi\int_0^\infty B_0(r)^2r\,\dd r
            \leq 2\pi I(W_0) < \infty.
      \end{align}
      We now verify that
      \begin{align}
            \curl A^\# = B_0(|x|)
            \quad\text{in }\mathcal D'(\R^2).
      \end{align}
      Let \(\zeta\in C_c^\infty(\R^2)\) and set \(\Omega_\varepsilon:=\R^2\setminus\overline{\bD_\varepsilon}\).
      By \eqref{eq:radial-curl}, integrating by parts on \(\Omega_\varepsilon\), we obtain
      \begin{align}
            \int_{\Omega_\varepsilon} B_0(|x|)\zeta\,\dd x
            &= \int_{\Omega_\varepsilon} \left(A_1^\#\partial_2\zeta - A_2^\#\partial_1\zeta\right)\dd x
            + \int_{\partial\bD_\varepsilon} \zeta\left(n_1A_2^\#-n_2A_1^\#\right)\dd s,
      \end{align}
      where \(n=-e_r\) is the outward unit normal to \(\Omega_\varepsilon\) on \(\partial\bD_\varepsilon\).
      By (b), the boundary term satisfies
      \begin{align}
            \left| \int_{\partial\bD_\varepsilon} \zeta\left(n_1A_2^\#-n_2A_1^\#\right)\dd s \right|
            &\leq \|\zeta\|_\infty \frac{1}{2} B_0(0) \varepsilon \cdot 2\pi\varepsilon\\
            &=\pi B_0(0)\|\zeta\|_\infty\varepsilon^2
            \longrightarrow0.
      \end{align}
      Since \(B_0(|x|)\in L^2(\R^2)\) and \(A^\#\in L^2_{\loc}(\R^2;\R^2)\), we may let \(\varepsilon\downarrow0\) to obtain
      \begin{align}
            \int_{\R^2} B_0(|x|)\zeta\,\dd x
            = \int_{\R^2} \left(A_1^\#\partial_2\zeta - A_2^\#\partial_1\zeta\right)\dd x.
      \end{align}
      This proves the asserted distributional identity.
      Finally, by Lemma~\ref{lem:profile}(c),
      \begin{align}
            \int_{\R^2} (1-|\phi^\#|^2)^2\,\dd x
            = \int_{\R^2} (1-(\rho^\#)^2)^2\,\dd x
            = \int_{\R^2} (1-\rho^2)^2\,\dd x
            < \infty.
      \end{align}
      We have therefore verified all the conditions in Definition~\ref{def:class}, and thus \(c^\#\in\cC\).
      By Lemma~\ref{lem:profile}(b), \(F\) is Lipschitz, while (a) gives \(W_0\in C^1((0,\infty))\).
      Hence \(F,1-W_0\in H^1_{\loc}((0,\infty);\R)\).
      Since \(c^\#\) has the required axisymmetric form, Definition~\ref{def:rad} yields
      \begin{align}
            c^\#\in\cR.
      \end{align}

      It remains to compute the energy.
      Using the expression for \(D_{A^\#}\phi^\#\), we obtain
      \begin{align}
            E_\lambda(c^\#)
            = \frac{1}{2}\int_{\R^2} |\nabla\rho^\#|^2\,\dd x
            + \frac{1}{2}\int_{\R^2} \left(\frac{F^2 W_0^2}{r^2} + B_0^2\right)\dd x
            + \frac{\lambda}{8} \int_{\R^2} (1-(\rho^\#)^2)^2\,\dd x.
      \end{align}
      By (c) and Lemma~\ref{lem:profile}(c), this becomes
      \begin{align}
            E_\lambda(c^\#)
            = \frac{1}{2} \int_{\R^2} |\nabla\rho^\#|^2\,\dd x
            + \pi B_0(0) + \frac{\lambda}{8} \int_{\R^2} (1-\rho^2)^2\,\dd x.
      \end{align}
      This proves (d).
\end{proof}

Let \(W_0\) and \(B_0\) be as in Lemma~\ref{lem:radial}.
For the next lemma, we introduce the following notation.
Set
\begin{align}
      \beta := -B_0' = \frac{F^2W_0}{r}.
\end{align}
By Lemma~\ref{lem:profile}(b) and Lemma~\ref{lem:radial}(a)--(b), \(\beta\) is positive and locally Lipschitz on \((0,\infty)\).
Moreover, we have
\begin{align}
      \frac{\beta'}{\beta}
      = \frac{2F'}{F} - \frac{1}{r} - \frac{rB_0}{W_0}
      \leq \frac{2F'}{F}
      \quad\text{a.e. in }(0,\infty).
      \label{eq:logbeta}
\end{align}
For \(s\in\R\), let \(s_+ := \max\{s,0\}\) and \(s_- := \max\{-s,0\}\).
We define
\begin{align}
      \kappa(r) &:= \exp\left(\int_1^r \frac{(\beta'(t))_+}{\beta(t)}\,\dd t\right), \qquad
      \gamma(r) := \frac{\beta(r)}{\kappa(r)}.
\end{align}
For \(r>0\), we further set
\begin{align}
      q(r) &:= \frac{\kappa(r)}{F(r)^2},
      \qquad
      g(r) := \gamma(r)W_0(r).
\end{align}
We also define \(H:[0,\infty)\to[0,\infty)\) by
\begin{align}
      H(r) := \int_0^r\kappa(t)\,\dd t.
\end{align}
Finally, we define \(\Phi:[0,1)\to[0,\infty)\) by
\begin{align}
      \Phi(s):=
      \begin{cases}
            \kappa(F^{-1}(s)), & s\in(0,1),\\
            0, & s=0.
      \end{cases}
\end{align}

The functions \(\kappa,\gamma,q,g,H,\Phi\) defined above satisfy the following properties.
\begin{lemma}\label{lem:weights}
      The functions \(\kappa,\gamma,q,g\) are locally absolutely continuous on \((0,\infty)\) and the following properties hold.
      \begin{enumerate}[label=\textup{(\alph*)},leftmargin=2.2em]
            \item The function \(q\) is nonincreasing in \((0,\infty)\).

            \item The function \(\kappa\) is positive and nondecreasing on \((0,\infty)\).
            Moreover,
            \begin{align}
                  \lim_{r\downarrow0}\kappa(r) = 0,
                  \qquad
                  \sup_{r>0}\kappa(r) < \infty.
            \end{align}
            The function \(H\) is a continuous, strictly increasing bijection from \([0,\infty)\) onto \([0,\infty)\).

            \item The function \(\gamma\) is positive and nonincreasing on \((0,\infty)\).
            Moreover,
            \begin{align}
                  \lim_{r\to\infty}\gamma(r) = 0.
            \end{align}

            \item The function \(g\) is positive and nonincreasing on \((0,\infty)\), with
            \begin{align}
                  \lim_{r\to\infty}g(r) = 0.
            \end{align}
            It satisfies
            \begin{equation}\label{eq:gprime}
                  -\frac{g'(r)\kappa(r)}{r}
                  = \frac{1}{2}\bigl(-(\gamma^2)'(r)\bigr)q(r)\kappa(r)
                  + B_0(r)\beta(r),
                  \qquad\text{for a.e. }r>0.
            \end{equation}

            \item For almost every \(r>0\), we have
            \begin{align}
                  &\kappa'(r)g(r)
                  = (\beta'(r))_+ W_0(r)
                  < F'(r)^2,\\[3pt]
                  &\begin{aligned}
                        F'(r)^2 - \beta'(r)W_0(r)
                        ={}&
                        \left(F'(r) - \frac{F(r)W_0(r)^2}{r}\right)^2\\
                        &+ \frac{F(r)^2W_0(r)^2}{r^2}(1 - W_0(r)^2)
                        + F(r)^2 W_0(r) B_0(r)
                        > 0.
                  \end{aligned}\label{eq:gain}
            \end{align}

            \item The function \(\Phi\) is nondecreasing and Lipschitz continuous on \([0,1)\).
            Moreover,
            \begin{align}
                  \Phi(h) > 0
                  \qquad\text{for every }h\in(0,1).
            \end{align}
      \end{enumerate}
\end{lemma}

\begin{proof}
      Since \(\beta\) is positive and locally Lipschitz on \((0,\infty)\), the definition of \(\kappa\) gives \(\kappa\in AC_{\loc}((0,\infty))\) and \(\kappa>0\).
      Hence \(\gamma=\beta/\kappa\) is also locally absolutely continuous and positive.
      By Lemma~\ref{lem:profile}(b), \(F\) is positive and locally Lipschitz on \((0,\infty)\).
      Thus \(q=\kappa/F^2\) is locally absolutely continuous.
      Moreover, Lemma~\ref{lem:radial}(a) gives \(W_0\in C^1((0,\infty))\), and hence \(g=\gamma W_0\) is locally absolutely continuous.
      Differentiating the definitions of \(\kappa\) and \(\gamma\), we obtain
      \begin{align}
            \frac{\kappa'}{\kappa} = \frac{(\beta')_+}{\beta},\qquad
            \frac{\gamma'}{\gamma} = -\frac{(\beta')_-}{\beta}
            \quad\text{for a.e. }r>0.
            \label{eq:kappa-gamma}
      \end{align}

      \medskip
      \noindent
      \textit{(a)}
      By Lemma~\ref{lem:profile}(b), \(F(r)>0\) for every \(r>0\) and \(F'(r)>0\) for a.e. \(r>0\).
      Since \(\beta>0\), \eqref{eq:logbeta} gives
      \begin{align}
            \frac{(\beta')_+}{\beta}
            = \left(\frac{\beta'}{\beta}\right)_+
            \leq \left(\frac{2F'}{F}\right)_+
            = \frac{2F'}{F}
            \quad\text{for a.e. }r>0.
      \end{align}
      By the first identity in \eqref{eq:kappa-gamma}, we therefore have
      \begin{align}
            (\log q)'
            = \frac{\kappa'}{\kappa} - 2\frac{F'}{F}
            = \frac{(\beta')_+}{\beta} - 2\frac{F'}{F}
            \leq 0
            \quad\text{for a.e. }r>0.
      \end{align}
      Since \(q=\kappa/F^2>0\) and \(q\in AC_{\loc}((0,\infty))\), we have \(\log q\in AC_{\loc}((0,\infty))\).
      Thus, the above inequality implies that \(\log q\) is nonincreasing, and hence so is \(q\).

      \medskip
      \noindent
      \textit{(b)}
      Since \(\kappa,\beta>0\), the first identity in \eqref{eq:kappa-gamma} gives
      \begin{align}
            \kappa' = \kappa\frac{(\beta')_+}{\beta}
            \geq0
            \quad\text{for a.e. }r>0.
      \end{align}
      Since \(\kappa\in AC_{\loc}((0,\infty))\), it follows that \(\kappa\) is nondecreasing.
      In particular, since \(\kappa(1)=1\),
      \begin{align}
            \kappa(r) \leq 1
            \qquad\text{for }0<r \leq 1.
      \end{align}
      We first show that \(\kappa(r)\to0\) as \(r\downarrow0\).
      For \(0<r<1\), we have
      \begin{align}
            \int_r^1 \frac{(\beta')_+}{\beta}\,\dd t
            \geq \int_r^1 \frac{\beta'}{\beta}\,\dd t
            = \log\frac{\beta(1)}{\beta(r)}.
      \end{align}
      Using \(F(r)\leq Lr\) from Lemma~\ref{lem:profile}(b) and \(0<W_0(r)\leq1\) from Lemma~\ref{lem:radial}(b), we obtain
      \begin{align}
            0<\beta(r)
            =\frac{F(r)^2W_0(r)}{r}
            \leq L^2r
            \qquad\text{for all }r>0.
      \end{align}
      Hence \(\beta(r)\to0\) as \(r\downarrow0\).
      It follows that
      \begin{align}
            \int_r^1\frac{(\beta')_+}{\beta}\,\dd t
            \longrightarrow\infty
            \qquad\text{as }r\downarrow0.
      \end{align}
      Therefore,
      \begin{align}
            \kappa(r) = \exp\left(-\int_r^1 \frac{(\beta')_+}{\beta}\,\dd t\right)
            \longrightarrow 0
            \qquad\text{as }r\downarrow0.
      \end{align}
      We next prove that \(\kappa\) is bounded.
      By (a), \(q(r)\leq q(1)\) for \(r\geq1\).
      Since \(F(r)<1\), we obtain
      \begin{align}
            \kappa(r) = q(r)F(r)^2
            \leq q(1)F(r)^2
            \leq q(1)
            \quad\text{for all }r\ge1.
      \end{align}
      Combining this with the preceding bound \(\kappa(r)\leq1\) for \(0<r\leq1\), we obtain
      \begin{align}
            \sup_{r>0}\kappa(r)<\infty.
      \end{align}

      We now consider \(H\).
      Since \(\kappa\in AC_{\loc}((0,\infty))\), \(H\) is continuous on \((0,\infty)\).
      At the origin, since \(\kappa(r)\leq1\) for \(0<r\leq1\), we have
      \begin{align}
            0 \leq H(r) \leq r
            \qquad\text{for }0\leq r\leq1.
      \end{align}
      Thus \(H\) is continuous at \(r=0\) as well.
      Since \(\kappa>0\), \(H\) is strictly increasing.
      Furthermore, since \(\kappa\) is nondecreasing and \(\kappa(1)=1\), we have
      \begin{align}
            H(r) \geq \int_1^r \kappa(t)\,\dd t
            \geq r-1
            \qquad\text{for }r\geq1.
      \end{align}
      Thus \(H(r)\to\infty\) as \(r\to\infty\).
      Consequently, \(H\) is a strictly increasing bijection from \([0,\infty)\) onto \([0,\infty)\).

      \medskip
      \noindent
      \textit{(c)}
      Since \(\beta>0\), \(\gamma>0\).
      The second identity in \eqref{eq:kappa-gamma} gives
      \begin{align}
            \gamma' = -\gamma \frac{(\beta')_-}{\beta}
            \leq0
            \quad\text{a.e. in }(0,\infty).
      \end{align}
      Since \(\gamma\in AC_{\loc}((0,\infty))\), it follows that \(\gamma\) is nonincreasing on \((0,\infty)\).
      Since \(F(r)<1\), we have
      \begin{align}
            0 < \beta(r) = \frac{F(r)^2W_0(r)}{r}
            \leq \frac{W_0(r)}{r}
            \longrightarrow 0
            \qquad\text{as }r\to\infty,
      \end{align}
      where the convergence follows from \(W_0(r)\to0\) as \(r\to\infty\), by Lemma~\ref{lem:radial}(b).
      On the other hand, \(\kappa(r)\geq\kappa(1)=1\)
      for \(r\geq1\). Consequently,
      \begin{align}
            0<\gamma(r)
            =\frac{\beta(r)}{\kappa(r)}
            \leq\beta(r)\longrightarrow0
            \qquad\text{as }r\to\infty.
      \end{align}
      This proves (c).

      \medskip
      \noindent
      \textit{(d)}
      By (c) and Lemma~\ref{lem:radial}(b), \(\gamma\) and \(W_0\) are positive and nonincreasing.
      Hence \(g=\gamma W_0\) is also positive and nonincreasing.
      For \(r\geq1\), we have
      \begin{align}
            0 < g(r)
            = \gamma(r)W_0(r)
            \leq \gamma(1)W_0(r)
            \longrightarrow 0
            \qquad\text{as }r\to\infty,
      \end{align}
      where we used \(W_0(r)\to0\) as \(r\to\infty\) from Lemma~\ref{lem:radial}(b).

      It remains to prove \eqref{eq:gprime}.
      By definition, \(\beta=\kappa\gamma\).
      Using this identity and \(W_0' = -rB_0\) from Lemma~\ref{lem:radial}(a), we obtain
      \begin{align}
            \frac{g'\kappa}{r}
            &= \frac{\gamma'\kappa W_0}{r} + \frac{\gamma\kappa W_0'}{r}\\
            &= \frac{\gamma'\kappa W_0}{r} - \beta B_0,
            \qquad\text{for a.e. }r>0.
      \end{align}
      Since \(\beta = F^2W_0/r = \kappa\gamma\), we have
      \begin{align}
            \frac{\gamma'\kappa W_0}{r}
            = \frac{\gamma'\kappa\beta}{F^2}
            = \frac{\gamma\gamma'\kappa^2}{F^2}
            = \frac{1}{2}(\gamma^2)'q\kappa,
            \qquad\text{for a.e. }r>0,
      \end{align}
      where we used \(q=\kappa/F^2\).
      Consequently,
      \begin{align}
            -\frac{g'\kappa}{r}
            = \frac{1}{2}\bigl(-(\gamma^2)'\bigr)q\kappa + B_0\beta
            \quad\text{for a.e. }r>0.
      \end{align}

      \medskip
      \noindent
      \textit{(e)}
      We first establish the identity \eqref{eq:gain}, whose right-hand side is strictly positive.
      Differentiating \(\beta=F^2W_0/r\) and using \(W_0'=-rB_0\) from Lemma~\ref{lem:radial}(a),
      we obtain
      \begin{align}
            \beta' = \frac{2FF'W_0}{r} - F^2B_0 - \frac{F^2W_0}{r^2}
            \quad\text{for a.e. }r>0.
      \end{align}
      Consequently,
      \begin{align}
            F'^2-\beta'W_0
            &= F'^2-\frac{2FF'W_0^2}{r} + F^2W_0B_0 + \frac{F^2W_0^2}{r^2}\\
            &= \left(F'-\frac{FW_0^2}{r}\right)^2 + \frac{F^2W_0^2}{r^2}(1-W_0^2) + F^2W_0B_0
            \quad\text{for a.e. }r>0.
      \end{align}
      By Lemma~\ref{lem:profile}(b) and Lemma~\ref{lem:radial}(b), we have \(F>0\), \(0<W_0<1\), and \(B_0>0\) on \((0,\infty)\).
      Hence the right-hand side of \eqref{eq:gain} is strictly positive.
      This establishes \eqref{eq:gain}.

      We now use this identity to prove the first assertion in (e).
      Since \(\beta=\kappa\gamma\) and \(g=\gamma W_0\), the first identity in \eqref{eq:kappa-gamma} gives
      \begin{align}
            \kappa'g
            = \frac{(\beta')_+}{\beta}\beta W_0
            = (\beta')_+ W_0
            \quad\text{for a.e. }r>0.
      \end{align}
      If \(\beta'>0\), \eqref{eq:gain} yields \(\kappa'g=\beta'W_0<F'^2\).
      If \(\beta'\leq0\), we have \(\kappa'g=0<F'^2\) for a.e. \(r>0\), by Lemma~\ref{lem:profile}(b).
      Thus
      \begin{align}
            \kappa'g < F'^2
            \quad\text{for a.e. }r>0.
      \end{align}

      \medskip
      \noindent
      \textit{(f)}
      Since \(\kappa(r)>0\) for \(r>0\) by (b), and \(F^{-1}(h)>0\) for \(h\in(0,1)\) by Lemma~\ref{lem:profile}(b), we have \(\Phi(h)>0\) on \((0,1)\).
      Furthermore, (b) and Lemma~\ref{lem:profile}(b) show that both \(\kappa\) and \(F^{-1}\) are nondecreasing.
      Hence \(\Phi\) is nondecreasing on \((0,1)\).
      Together with \(\Phi(0)=0\), this shows that \(\Phi\) is nondecreasing on \([0,1)\).
      Since \(F^{-1}\) is nondecreasing and locally absolutely continuous by Lemma~\ref{lem:profile}(b), and \(\kappa\in AC_{\loc}((0,\infty))\), the composition \(\Phi=\kappa\circ F^{-1}\) is locally absolutely continuous on \((0,1)\).
      It remains to show that \(\Phi\) is Lipschitz continuous on \([0,1)\).
      We first establish its Lipschitz continuity on \((0,1)\).
      By Lemma~\ref{lem:profile}(b), \(F^{-1}\) is locally absolutely continuous and \(F'(r)>0\) for a.e. \(r>0\).
      Thus, the chain rule and the inverse function formula give
      \begin{align}
            \Phi'(h)
            = \frac{\kappa'(F^{-1}(h))}{F'(F^{-1}(h))}
            \quad\text{for a.e. }h\in(0,1).
      \end{align}
      Since \(\Phi\) is nondecreasing and locally absolutely continuous on \((0,1)\), we have \(0\leq\Phi'(h)\) for a.e. \(h\in(0,1)\).
      On the other hand, since \(q>0\), \(q\in AC_{\loc}((0,\infty))\), and \(q\) is nonincreasing by (a), we have
      \begin{align}
            0\geq(\log q(r))'
            = \frac{\kappa'(r)}{\kappa(r)} - 2\frac{F'(r)}{F(r)}
            \quad\text{for a.e. }r>0.
      \end{align}
      Since \(F\) is locally Lipschitz, the above inequality also holds after setting \(r=F^{-1}(h)\), for a.e. \(h\in(0,1)\).
      Consequently,
      \begin{align}
            0\leq\Phi'(h)
            \leq 2\frac{\kappa(F^{-1}(h))}{F(F^{-1}(h))}
            \leq 2\sup_{r>0}\frac{\kappa(r)}{F(r)}
            \quad\text{for a.e. }h\in(0,1).
      \end{align}
      Thus, to establish the Lipschitz continuity of \(\Phi\) on \((0,1)\), it remains to show that \(\kappa/F\) is bounded on \((0,\infty)\).
      For \(r\geq1\), since \(F\) is increasing by Lemma~\ref{lem:profile}(b) and \(\kappa\) is bounded by (b), we have
      \begin{align}
            \frac{\kappa(r)}{F(r)}
            \leq \frac{\sup_{t>0}\kappa(t)}{F(1)}
            <\infty.
      \end{align}
      For \(0<r<1\), the first identity in \eqref{eq:kappa-gamma} and \eqref{eq:logbeta} give
      \begin{align}
            \left(\log\frac{\kappa}{F}\right)'
            &= \frac{(\beta')_+}{\beta} - \frac{F'}{F}\\
            &\geq \frac{\beta'}{\beta} - \frac{F'}{F}\\
            &= \frac{F'}{F} - \frac{1}{r}-\frac{rB_0}{W_0}
            \quad\text{for a.e. }r>0.
      \end{align}
      Integrating from \(r\) to \(1\), we obtain
      \begin{align}
            \log\frac{\kappa(r)}{F(r)}
            &\leq \log\frac{\kappa(1)F(r)}{F(1)^2r} + \int_r^1\frac{tB_0(t)}{W_0(t)}\,\dd t\\
            &\leq \log\frac{L\kappa(1)}{F(1)^2} + \frac{B_0(0)}{2W_0(1)}.
      \end{align}
      Here we used \(F(r)\leq Lr\) from Lemma~\ref{lem:profile}(b), and \(B_0(t)\leq B_0(0)\), \(W_0(t)\geq W_0(1)>0\) from Lemma~\ref{lem:radial}(b).
      Thus there exists \(C>0\) such that
      \begin{align}
            \frac{\kappa(r)}{F(r)}\leq C
            \qquad\text{for all }r>0.
            \label{eq:kappa-F-bound}
      \end{align}
      Combining this with the preceding estimate for \(\Phi'\), we obtain
      \begin{align}
            0 \leq \Phi'(h) \leq 2C
            \quad\text{for a.e. }h\in(0,1).
      \end{align}
      Since \(\Phi\in AC_{\loc}((0,1))\), \(\Phi\) is \(2C\)-Lipschitz continuous on \((0,1)\).
      Finally, by Lemma~\ref{lem:profile}(b), \(F^{-1}(h)\to0\) as \(h\downarrow0\), while (b) gives \(\kappa(r)\to0\) as \(r\downarrow0\).
      Hence, by the definition of \(\Phi\),
      \begin{align}
            \lim_{h\downarrow0}\Phi(h)
            = \lim_{h\downarrow0}\kappa(F^{-1}(h))
            = 0
            = \Phi(0).
      \end{align}
      Thus \(\Phi\) is continuous at \(h=0\).
      The \(2C\)-Lipschitz estimate on \((0,1)\) therefore extends to \([0,1)\).
      This completes the proof.
\end{proof}

\section{Calibrated distance}\label{sec:cal}
In this section, we fix a bounded continuous function \(\nu:\R^2\to[0,\infty)\) and a point \(z_0\in\R^2\).
We assume that
\begin{enumerate}[label=\textup{(\roman*)},leftmargin=2.4em]
      \item The function \(\nu\) vanishes at \(z_0\).
      \item The zero set
      \begin{align}
            Z_\nu:=\{x\in\R^2:\nu(x)=0\}
      \end{align}
      is finite.
      \item There exist constants \(\nu_\infty>0\) and
      \(r_\infty<\infty\) such that
      \begin{align}
            |x-z_0|\ge r_\infty
            \quad\Longrightarrow\quad
            \nu(x)\ge\nu_\infty.
      \end{align}
\end{enumerate}
Our aim is to construct a Lipschitz function \(\mathsf d:\R^2\to[0,\infty)\), called the \emph{calibrated distance} from \(z_0\), such that
\begin{align}
      |\nabla\mathsf d| \le \nu
      \qquad\text{a.e. in }\R^2,
\end{align}
and whose sublevel sets are compact and convex.
We also establish a perimeter estimate for these sets.

We write
\begin{align}
      S^1 := \{\omega = (\omega_1,\omega_2)\in\R^2 \mid \omega_1^2 + \omega_2^2 = 1\},
\end{align}
and denote by \(\dd\omega\) the arc-length measure on \(S^1\).
For \(\omega\in S^1\), we denote by \(\omega^\perp:=(-\omega_2,\omega_1)\) the counterclockwise unit tangent vector to \(S^1\) at \(\omega\).
For \(p\ge0\), define the line
\begin{align}
      \ell(\omega,p) := \{x\in\R^2 \mid (x-z_0)\cdot\omega=p\}.
\end{align}
We set
\begin{align}
      m(\omega,p) := \inf_{x \in \ell(\omega,p)}\nu(x).
      \label{eq:cal-m}
\end{align}
Equivalently,
\begin{align}
      m(\omega,p) = \inf_{t\in\R} \nu(z_0 + p\omega + t\omega^\perp).
\end{align}
For each fixed \(t\in\R\), the function
\begin{align}
      (\omega,p) \mapsto \nu(z_0 + p\omega + t\omega^\perp)
\end{align}
is continuous on \(S^1\times[0,\infty)\).
Hence \(m\) is upper semicontinuous on \(S^1\times[0,\infty)\).

We first observe that
\begin{align}
      m(\omega,p) = 0
      \quad\Longleftrightarrow\quad
      \ell(\omega,p)\cap Z_\nu\ne\varnothing.
\end{align}
The reverse implication is immediate.
For the forward implication, choose \(x_n\in\ell(\omega,p)\) such that \(\nu(x_n)\to0\).
For sufficiently large \(n\), we have \(\nu(x_n)<\nu_\infty\), and hence \(|x_n-z_0|<r_\infty\).
Thus \((x_n)\) has a convergent subsequence.
Its limit belongs to \(\ell(\omega,p)\cap Z_\nu\), by the continuity of \(\nu\).
Since \(Z_\nu\) is finite, for each fixed \(\omega\in S^1\), \(m(\omega,p)=0\) for at most finitely many values of \(p\ge0\).
Consequently,
\begin{align}
      m(\omega,p) > 0
      \qquad\text{for a.e. }p>0.
      \label{eq:cal-m-positive}
\end{align}
Since \(m\) is upper semicontinuous and \(\nu\) is bounded, \(m\) is measurable and bounded.
Thus, for each \(\omega\in S^1\), we may define \(\Lambda_\omega:[0,\infty)\to[0,\infty)\) by
\begin{align}
      \Lambda_\omega(p) := \int_0^p m(\omega,p')\,\dd p',
      \qquad p\ge0.
      \label{eq:cal-Lambda}
\end{align}
By construction, \(\Lambda_\omega\) is locally absolutely continuous and satisfies
\begin{align}
      \Lambda_\omega(0) = 0, \qquad
      \Lambda_\omega'(p) = m(\omega,p)
      \quad\text{for a.e. }p>0.
\end{align}
Furthermore, \eqref{eq:cal-m-positive} implies that \(\Lambda_\omega\) is strictly increasing.
For \(p\ge r_\infty\), every \(x\in\ell(\omega,p)\) satisfies
\begin{align}
      |x-z_0|\ge p\ge r_\infty.
\end{align}
It follows that
\begin{align}
      m(\omega,p)\ge\nu_\infty
      \qquad\text{for all }p\ge r_\infty.
\end{align}
Consequently,
\begin{align}
      \Lambda_\omega(p) \ge \nu_\infty(p - r_\infty)
      \qquad\text{for all }p\ge r_\infty.
      \label{eq:cal-Lambda-lower}
\end{align}
In particular, \(\Lambda_\omega(p)\to\infty\) as \(p\to\infty\).
Thus, for every \(\eta>0\), there exists a unique \(R_\omega(\eta)>0\) satisfying
\begin{align}
      \Lambda_\omega(R_\omega(\eta)) = \eta.
      \label{eq:cal-R}
\end{align}
We also note that \(\omega\mapsto R_\omega(\eta)\) is measurable.
To see this, we first note that the upper semicontinuity of \(m\) and its boundedness imply, by the reverse Fatou lemma, that \(\omega\mapsto\Lambda_\omega(a)\) is upper semicontinuous for every \(a\ge0\).
Since \(\Lambda_\omega\) is strictly increasing,
\begin{align}
      \{\omega\in S^1:R_\omega(\eta)>a\}
      = \{\omega\in S^1:\Lambda_\omega(a)<\eta\}.
\end{align}
The right-hand side is open.
Thus \(R_\omega(\eta)\) is lower semicontinuous, and hence Borel measurable.

\begin{definition}[Calibrated distance]\label{def:calibrated-distance}
      We define the \emph{calibrated distance} associated with \(\nu\) and \(z_0\) by
      \begin{align}
            \mathsf d(x) := \sup_{\omega\in S^1} \Lambda_\omega \big(((x-z_0)\cdot\omega)_+\big),
            \qquad x\in\R^2,
            \label{eq:cal-d}
      \end{align}
      where \(t_+:=\max\{t,0\}\).
      For \(\eta>0\), we also define its sublevel set
      \begin{align}
            \widehat K(\eta) := \{x\in\R^2:\mathsf d(x)\le\eta\}.
      \end{align}
\end{definition}

\begin{lemma}\label{lem:cal}
      The calibrated distance \(\mathsf d\) and its sublevel sets \(\widehat K(\eta)\) have the following properties.
      \begin{enumerate}[label=\textup{(\alph*)},leftmargin=2.2em]
            \item For all \(x,x'\in\R^2\),
            \begin{align}
                  |\mathsf d(x) - \mathsf d(x')|
                  \le |x - x'| \int_0^1 \nu(x+t(x'-x))\,\dd t.
                  \label{eq:cal-lipschitz}
            \end{align}
            In particular, \(\mathsf d\) is Lipschitz continuous and
            \begin{align}
                  |\nabla\mathsf d|\le\nu
                  \qquad\text{a.e. in }\R^2.
            \end{align}
            Moreover,
            \begin{align}
                  \mathsf d(z_0) = 0, \qquad
                  \mathsf d(x) > 0
                  \quad\text{for }x\ne z_0.
            \end{align}

            \item For every \(\eta>0\),
            \begin{align}
                  \widehat K(\eta)
                  = \bigcap_{\omega\in S^1}
                  \{x\in\R^2 \mid  (x-z_0)\cdot\omega\le R_\omega(\eta)\}.
                  \label{eq:cal-K-halfspace}
            \end{align}
            In particular, \(\widehat K(\eta)\) is a compact convex set with \(z_0\) in its interior, and
            \begin{align}
                  \Per(\widehat K(\eta))
                  \le
                  \int_{S^1}R_\omega(\eta)\,\dd\omega.
                  \label{eq:cal-perimeter}
            \end{align}

            \item Suppose, in addition, that \(\nu\) is locally Lipschitz.
            Then, for every \(h,\eta>0\) such that \(\{\nu<h\}\) is bounded, we have
            \begin{align}
                  h\int_{S^1} R_\omega(\eta)\,\dd\omega
                  \le 2\pi\eta + \int_{\{\nu<h\}} |\nabla\nu|\,\dd x.
            \end{align}

            \item For every \(\eta>0\), we have
            \begin{align}
                  \int_{\{\mathsf d<\eta\}} |\nabla\mathsf d|\,\dd x
                  = \int_0^\eta \Per(\widehat K(\eta'))\,\dd\eta'.
                  \label{eq:cal-coarea}
            \end{align}
      \end{enumerate}
\end{lemma}

\begin{proof}
      \textit{(a)}
      For each \(\omega\in S^1\), define
      \begin{align}
            f_\omega(x) := \Lambda_\omega(((x-z_0)\cdot\omega)_+).
      \end{align}
      Then \(\mathsf d(x)=\sup_{\omega\in S^1}f_\omega(x)\).
      Fix \(x,x'\in\R^2\), and set
      \begin{align}
            x_t := x + t(x'-x), \qquad
            p(t) := (x_t - z_0)\cdot\omega,
            \qquad 0\le t\le1.
      \end{align}
      The function \(p\) is affine and
      \begin{align}
            |p'(t)| = |(x'-x)\cdot\omega| \le |x'-x|.
      \end{align}
      Since \(\Lambda_\omega\) is absolutely continuous, we have
      \begin{align}
            |f_\omega(x')-f_\omega(x)|
            &= \left|\int_{p(0)_+}^{p(1)_+} m(\omega,q)\,\dd q\right|\\
            &\le |x'-x| \int_0^1 \mathbf1_{\{p(t)>0\}} m(\omega,p(t))\,\dd t.
      \end{align}
      Whenever \(p(t)>0\), we have \(x_t\in\ell(\omega,p(t))\), and hence
      \begin{align}
            m(\omega,p(t)) \le \nu(x_t).
      \end{align}
      Therefore,
      \begin{align}
            |f_\omega(x') - f_\omega(x)|
            \le |x'-x| \int_0^1\nu(x_t)\,\dd t.
      \end{align}
      The right-hand side is independent of \(\omega\).
      Taking the supremum over \(\omega\), we obtain \eqref{eq:cal-lipschitz}.

      In particular, since \(\nu\) is bounded, \(\mathsf d\) is Lipschitz continuous and hence differentiable almost everywhere in \(\mathbb R^2\).
      At every differentiability point \(x\), \eqref{eq:cal-lipschitz} yields
      \begin{align}
            |\nabla\mathsf d(x)\cdot e|\le\nu(x)
            \qquad\text{for every }e\in S^1.
      \end{align}
      Taking the supremum over \(e\in S^1\), we obtain
      \begin{align}
            |\nabla\mathsf d|\le\nu
            \qquad\text{a.e. in }\R^2.
      \end{align}
      By definition, \(\mathsf d(z_0)=0\).
      If \(x\ne z_0\), choose
      \begin{align}
            \omega = \frac{x-z_0}{|x-z_0|}.
      \end{align}
      Then
      \begin{align}
            \mathsf d(x) \ge \Lambda_\omega(|x-z_0|) > 0,
      \end{align}
      since \(\Lambda_\omega\) is strictly increasing and \(\Lambda_\omega(0)=0\).
      This proves (a).

      \medskip
      \noindent
      \textit{(b)}
      By the definition of \(\mathsf d\), \(\mathsf d(x)\le\eta\) is equivalent to
      \begin{align}
            \Lambda_\omega(((x-z_0)\cdot\omega)_+) \le \eta
            \qquad\text{for every }\omega\in S^1.
      \end{align}
      Since \(\Lambda_\omega\) is strictly increasing and satisfies \eqref{eq:cal-R}, this is equivalent to
      \begin{align}
            (x - z_0)\cdot\omega \le R_\omega(\eta)
            \qquad\text{for every }\omega\in S^1.
      \end{align}
      Thus \eqref{eq:cal-K-halfspace} follows.

      We next show that \(\widehat K(\eta)\) is bounded.
      Set
      \begin{align}
            p_* := r_\infty+\frac{\eta}{\nu_\infty}.
      \end{align}
      By \eqref{eq:cal-Lambda-lower},
      \begin{align}
            \Lambda_\omega(p_*)
            \ge \nu_\infty(p_*-r_\infty)
            = \eta
            \qquad\text{for every }\omega\in S^1.
      \end{align}
      Since \(\Lambda_\omega\) is strictly increasing and \(\Lambda_\omega(R_\omega(\eta))=\eta\), we obtain
      \begin{align}
            R_\omega(\eta)
            \le r_\infty+\frac{\eta}{\nu_\infty}
            \qquad\text{for every }\omega\in S^1.
            \label{eq:cal-R-bound}
      \end{align}
      For any \(x\in\widehat K(\eta)\setminus\{z_0\}\), choose \(\omega=(x-z_0)/|x-z_0|\).
      By \eqref{eq:cal-K-halfspace} and \eqref{eq:cal-R-bound},
      \begin{align}
            |x-z_0|
            \le R_\omega(\eta)
            \le r_\infty + \frac{\eta}{\nu_\infty}.
      \end{align}
      Hence \(\widehat K(\eta)\) is bounded.
      It is closed by the continuity of \(\mathsf d\), and therefore compact.
      Its convexity follows from \eqref{eq:cal-K-halfspace}, since it is an intersection of closed half-planes.
      Furthermore, since \(\mathsf d\) is continuous and \(\mathsf d(z_0)=0<\eta\), we have \(z_0\in\operatorname{int}\widehat K(\eta)\).

      It remains to prove the perimeter estimate.
      Write \(K=\widehat K(\eta)\), and define its support function relative to \(z_0\) by
      \begin{align}
            h_K(\omega) := \sup_{x\in K}(x-z_0)\cdot\omega.
      \end{align}
      By \eqref{eq:cal-K-halfspace},
      \begin{align}
            h_K(\omega) \le R_\omega(\eta).
      \end{align}
      Since \(K\) is a compact convex set with nonempty interior, Cauchy's perimeter formula gives
      \begin{align}
            \cH(\partial K)
            = \int_{S^1}h_K(\omega)\,\dd\omega
            \le \int_{S^1}R_\omega(\eta)\,\dd\omega,
            \label{eq:cal-cauchy}
      \end{align}
      where \(\dd\omega\) denotes arc-length measure on \(S^1\); see \cite[Section 5.3]{Sc}.
      
      We also have
      \begin{align}
            \Per(K) = \cH(\partial K).
      \end{align}
      Indeed, \(\Omega:=\operatorname{int}K\) is a bounded convex open set and hence a Lipschitz domain by \cite[Corollary 1.2.2.3]{Gr}.
      Since  \(\partial\Omega\) has Lebesgue measure zero and  \(K=\overline\Omega\), we have \(\Per(K)=\Per(\Omega)\).
      Thus, by \cite[Proposition 3.62]{AFP},
      \begin{align}
            \Per(K)
            = \Per(\Omega)
            = \cH(\partial\Omega)
            = \cH(\partial K).
            \label{eq:cal-perimeter-identity}
      \end{align}
      Combining this identity with \eqref{eq:cal-cauchy} proves \eqref{eq:cal-perimeter}.

      \medskip
      \noindent
      \textit{(c)}
      Fix \(h,\eta>0\).
      By \eqref{eq:cal-R},
      \begin{align}
            \int_0^{R_\omega(\eta)} m(\omega,p)\,\dd p = \eta.
      \end{align}
      Since \(h\le m(\omega,p)+(h-m(\omega,p))_+\), integration over \((0,R_\omega(\eta))\) gives
      \begin{align}
            hR_\omega(\eta)
            \le \eta + \int_0^{R_\omega(\eta)} (h-m(\omega,p))_+\,\dd p.
            \label{eq:cal-hR}
      \end{align}
      We estimate the last term by considering the truncation
      \begin{align}
            \nu_h := \min\{\nu,h\}.
      \end{align}
      Since \(\{\nu<h\}\) is bounded, \(\nu_h=h\) outside a bounded set.
      For \(\omega\in S^1\) and \(p>0\), consider the function
      \begin{align}
            \varphi_{\omega,p}(t)
            := \nu_h(z_0 + p\omega + t\omega^\perp),
            \qquad t\in\R.
      \end{align}
      Since \(\nu_h\) is locally Lipschitz, so is \(\varphi_{\omega,p}\).
      Moreover, \(\varphi_{\omega,p}(t)=h\) for sufficiently large \(|t|\).
      It therefore attains its minimum at some \(t_0\in\R\), with
      \begin{align}
            \varphi_{\omega,p}(t_0) = \min\{m(\omega,p),h\}.
      \end{align}
      Choose \(T>|t_0|\) sufficiently large so that \(\varphi_{\omega,p}(-T) = \varphi_{\omega,p}(T)=h\).
      By the fundamental theorem of calculus,
      \begin{align}
            \int_{\R}|\varphi_{\omega,p}'(t)|\,\dd t
            &\ge \int_{-T}^{t_0} |\varphi_{\omega,p}'(t)|\,\dd t
            + \int_{t_0}^T |\varphi_{\omega,p}'(t)|\,\dd t \\
            &\ge |\varphi_{\omega,p}(t_0) - \varphi_{\omega,p}(-T)|
            + |\varphi_{\omega,p}(T) - \varphi_{\omega,p}(t_0)| \\
            &= 2(h-m(\omega,p))_+.
      \end{align}
      By the chain rule along lines, this yields
      \begin{align}
            2(h-m(\omega,p))_+
            \le \int_{\ell(\omega,p)} |\nabla\nu_h\cdot\omega^\perp|\,\dd\cH
            \qquad\text{for a.e. }p>0.
      \end{align}
      Integrating over \(p>0\) and \(\omega\in S^1\),
      and applying Fubini's theorem, we obtain
      \begin{align}
            &2\int_{S^1} \left(
                  \int_0^\infty (h-m(\omega,p))_+\,\dd p
            \right)\,\dd\omega \\
            \le& \int_{S^1} \left(
                  \int_0^\infty \left(
                        \int_{\ell(\omega,p)} |\nabla\nu_h\cdot\omega^\perp| \,\dd\cH
                  \right)\dd p\right)\,\dd\omega\\
            =& \int_{S^1} \left(
                  \int_{\{(x-z_0)\cdot\omega>0\}} |\nabla\nu_h(x)\cdot\omega^\perp| \,\dd x
            \right)\,\dd\omega\\
            =& \int_{\R^2} \left(
                  \int_{\substack{\omega\in S^1 \\ (x-z_0)\cdot\omega>0}} |\nabla\nu_h(x)\cdot\omega^\perp| \,\dd\omega
            \right)\dd x.
      \end{align}
      Using the identity
      \begin{align}
            \int_{\substack{\omega\in S^1 \\ (x-z_0)\cdot\omega>0}}
                  |a\cdot\omega^\perp|\,
            \dd\omega
            = 2|a|,
      \end{align}
      valid for every \(x\ne z_0\) and \(a\in\R^2\), we obtain
      \begin{align}
            2\int_{S^1} \left(
                  \int_0^\infty (h-m(\omega,p))_+\,\dd p
            \right)\,\dd\omega
            \le 2\int_{\R^2}|\nabla\nu_h|\,\dd x.
            \label{eq:cal-fubini}
      \end{align}
      Moreover, the identity
      \begin{align}
            |\nabla\nu_h| = \mathbf1_{\{\nu<h\}}|\nabla\nu|
            \qquad\text{a.e. in }\R^2
      \end{align}
      yields
      \begin{align}
            \int_{\R^2}|\nabla\nu_h|\,\dd x
            = \int_{\{\nu<h\}}|\nabla\nu|\,\dd x.
            \label{eq:cal-truncation-gradient}
      \end{align}
      Finally, integrating \eqref{eq:cal-hR} over \(\omega\in S^1\), and using \eqref{eq:cal-fubini} and \eqref{eq:cal-truncation-gradient}, we obtain
      \begin{align}
            h\int_{S^1} R_\omega(\eta)\,\dd\omega
            &\le 2\pi\eta + \int_{S^1} \left(
                  \int_0^{R_\omega(\eta)} (h-m(\omega,p))_+\,\dd p
            \right)\,\dd\omega \\
            &\le 2\pi\eta + \int_{S^1} \left(
                  \int_0^\infty (h-m(\omega,p))_+\,\dd p
            \right)\,\dd\omega \\
            &\le 2\pi\eta + \int_{\{\nu<h\}} |\nabla\nu|\,\dd x.
      \end{align}
      This proves (c).

      \medskip
      \noindent
      \textit{(d)}
      Since \(\mathsf d\) is Lipschitz by (a), the coarea formula gives
      \begin{align}
            \int_{\{\mathsf d<\eta\}} |\nabla\mathsf d|\,\dd x
            = \int_0^\eta \cH(\{\mathsf d=\eta'\})\,\dd\eta'.
            \label{eq:cal-coarea-level}
      \end{align}
      Since the level sets of \(\mathsf d\) are pairwise disjoint and \(\R^2\) is \(\sigma\)-finite, there are at most countably many values \(\eta'\) for which
      \begin{align}
            |\{\mathsf d = \eta'\}| > 0.
      \end{align}
      
      Fix \(\eta'\in(0,\eta)\) outside this exceptional set.
      The open sublevel set
      \begin{align}
            U:=\{\mathsf d<\eta'\}
            =\bigcup_{0<\eta''<\eta'}
            \widehat K(\eta'')
      \end{align}
      is convex, since each set \(\widehat K(\eta'')\), \(\eta''\in(0,\eta')\), is convex by (b).
      Moreover,
      \begin{align}
            |\widehat K(\eta')\setminus U| = |\{\mathsf d=\eta'\}|=0.
      \end{align}
      Since \(\operatorname{int}\widehat K(\eta')\setminus\overline U\) is open and has Lebesgue measure zero, it is empty.
      Hence
      \begin{align}
            \operatorname{int}\widehat K(\eta')
            \subset \overline U
            \subset \widehat K(\eta').
      \end{align}
      Here the second inclusion follows from \(U\subset\widehat K(\eta')\) and the closedness of \(\widehat K(\eta')\) by (b).
      By (b), \(\widehat K(\eta')\) is closed and convex, with nonempty interior.
      Since every closed convex set in \(\R^2\) with nonempty interior is the closure of its interior, we have
      \begin{align}
            \overline{\operatorname{int}\widehat K(\eta')}
            = \widehat K(\eta').
      \end{align}
      Since an open convex set in \(\R^2\) is the interior of its closure, we obtain \(U=\operatorname{int}\overline U\).
      Combining the preceding inclusions and identities, we obtain
      \begin{align}
            \widehat K(\eta')
            = \overline{\operatorname{int}\widehat K(\eta')}
            \subset \overline U
            \subset \widehat K(\eta'),
      \end{align}
      and hence \(\overline U=\widehat K(\eta')\).
      Consequently,
      \begin{align}
            U = \operatorname{int}\widehat K(\eta').
      \end{align}
      It follows that
      \begin{align}
            \{\mathsf d=\eta'\}
            = \widehat K(\eta')\setminus U
            = \partial\widehat K(\eta').
      \end{align}
      Applying the perimeter identity \eqref{eq:cal-perimeter-identity} established in (b), with \(K=\widehat K(\eta')\), we obtain
      \begin{align}
            \cH(\{\mathsf d=\eta'\})
            = \cH(\partial\widehat K(\eta'))
            = \Per(\widehat K(\eta')).
      \end{align}
      Substituting this identity into \eqref{eq:cal-coarea-level} proves \eqref{eq:cal-coarea}.
\end{proof}

\section{The main inequality}
\label{sec:main-ineq}
In this section, we prove a lower bound for \(M(\rho;d)\) (see Definition~\ref{def:dual-functional}) in terms of the radial rearrangement \(\rho^\#\) of \(\rho\).
Throughout this section, we assume that \(\rho\in\cP\), and use the notation introduced in Section~\ref{sec:rearr}.
In particular, we use \(F,\rho^\#,s,P,y,\delta_{\mathrm{Dir}}\), and \(\delta_{\mathrm{iso}}\) as defined in Lemma~\ref{lem:profile}, and \(W_0,B_0\) as given by Lemma~\ref{lem:radial}.
We also use the functions \(\beta,\kappa,\gamma,q,g,H\), and \(\Phi\) introduced before Lemma~\ref{lem:weights} and the properties established therein.
We define the following additional quantity:
\begin{align}
      \delta_{\mathrm{mag}}
      := \int_0^\infty \left(F'(t)^2 - (\beta'(t))_+ W_0(t)\right) \left[y(t) + \frac{y(t)^2}{4\pi t}\right]\dd t.
      \label{eq:delta-mag}
\end{align}

\begin{theorem}\label{thm:main-ineq}
      Let \(d=(d_z)_{z\in Z_\rho}\) be a degree assignment satisfying
      \begin{align}
            \sum_{z\in Z_\rho}d_z = 1.
      \end{align}
      Then
      \begin{align}
            \frac{1}{2}\int_{\R^2} |\nabla\rho|^2\dd x + M(\rho;d)
            \geq
            \frac{1}{2}\int_{\R^2} |\nabla\rho^\#|^2\dd x + \pi B_0(0)
            + \delta_{\mathrm{Dir}} - \delta_{\mathrm{iso}} + \delta_{\mathrm{mag}},
            \label{eq:main-inequality}
      \end{align}
      and
      \begin{align}
            \delta_{\mathrm{Dir}}-\delta_{\mathrm{iso}}\geq0, \qquad
            \delta_{\mathrm{mag}}\geq0.
            \label{eq:main-correction-nonnegative}
      \end{align}
      Moreover,
      \begin{align}
            \delta_{\mathrm{Dir}} - \delta_{\mathrm{iso}}=0, \qquad
            \delta_{\mathrm{mag}} = 0
            \label{eq:main-equality-condition}
      \end{align}
      if and only if there exists \(z\in\R^2\) such that
      \begin{align}
            \rho(x)=F(|x-z|)
            \qquad\text{for all }x\in\R^2.
            \label{eq:main-equality-rho}
      \end{align}
\end{theorem}

\begin{proof}
      We first establish the nonnegativity \eqref{eq:main-correction-nonnegative}.
      By Lemma~\ref{lem:profile}(e), we have
      \begin{align}
            \delta_{\mathrm{Dir}}-\delta_{\mathrm{iso}}\geq0.
      \end{align}
      Moreover, Lemma~\ref{lem:weights}(e) and Lemma~\ref{lem:profile}(d) imply
      \begin{align}
            F'(t)^2-(\beta'(t))_+W_0(t)&>0,\\
            y(t)&\geq0
            \qquad\text{for a.e. }t>0.
            \label{eq:main-mag-sign}
      \end{align}
      Hence the definition \eqref{eq:delta-mag} gives
      \begin{align}
            \delta_{\mathrm{mag}}\geq0.
      \end{align}

      Since \(\sum_{z\in Z_\rho}d_z=1\), Theorem~\ref{thm:uw} provides a zero \(z_0\in Z_\rho\) with \(d_{z_0}>0\) such that
      \begin{align}
            M(\rho;z_0) \leq M(\rho;d).
            \label{eq:main-unwinding}
      \end{align}
      Consequently, to prove \eqref{eq:main-inequality}, it suffices to establish the following lower bound for \(M(\rho;z_0)\):
      \begin{align}
            M(\rho;z_0) \geq \pi B_0(0) - \int_0^\infty (\beta'(t))_+ W_0(t) \left[y(t) + \frac{y(t)^2}{4\pi t}\right]\dd t.
            \label{eq:main-M-bound}
      \end{align}
      Indeed, the definitions of \(\delta_{\mathrm{Dir}}\), \(\delta_{\mathrm{iso}}\), and \(\delta_{\mathrm{mag}}\) give
      \begin{align}
            &\frac{1}{2}\int_{\R^2} |\nabla\rho|^2\dd x
            + \pi B_0(0)
            - \int_0^\infty (\beta'(t))_+W_0(t) \left[y(t) + \frac{y(t)^2}{4\pi t}\right]\dd t\\
            &\qquad= \frac{1}{2} \int_{\R^2} |\nabla\rho^\#|^2\dd x
            + \pi B_0(0)
            + \delta_{\mathrm{Dir}}
            - \delta_{\mathrm{iso}}
            + \delta_{\mathrm{mag}}.
      \end{align}
      Thus, \eqref{eq:main-M-bound} together with \eqref{eq:main-unwinding} yields \eqref{eq:main-inequality}.
      In what follows, we prove \eqref{eq:main-M-bound} in Steps 1--5 and establish the characterization \eqref{eq:main-equality-condition} in Step 6.

      \medskip
      \noindent
      \textit{Step 1.}
      We first define a function that will be used to estimate \(M(\rho;z_0)\).

      Since \(\kappa(0+)=0\) by Lemma~\ref{lem:weights}(b), we extend \(\kappa\) continuously to \(0\) by setting \(\kappa(0)=0\).
      Define \(\nu:\R^2\to[0,\infty)\) by
      \begin{align}
            \nu(x) := \kappa(s(x)).
      \end{align}
      By the definitions of \(s\) and \(\Phi\), we have
      \begin{align}
            \nu = \Phi\circ\rho.
      \end{align}
      By Lemma~\ref{lem:weights}(f), \(\Phi\) is nondecreasing and Lipschitz continuous on \([0,1)\), with \(\Phi(0)=0\).
      Hence \(\Phi\) is bounded on \([0,1)\).
      Since \(\rho\in\cP\) is Lipschitz continuous and takes values in \([0,1)\), the composition \(\nu=\Phi\circ\rho\) is bounded and Lipschitz continuous on \(\R^2\).
      Moreover, Lemma~\ref{lem:weights}(f) gives \(\Phi(h)>0\) for \(h\in(0,1)\).
      Together with \(\Phi(0)=0\), this yields
      \begin{align}
            Z_\nu = Z_\rho,
      \end{align}
      which is finite since \(\rho\in\cP\subset\cQ\).
      Since \(\rho(x)\to1\) as \(|x|\to\infty\), there exists \(R>0\) such that \(\rho(x)\geq1/2\) for \(|x|\geq R\).
      By the monotonicity of \(\Phi\), it follows that
      \begin{align}
            \nu(x)\geq\Phi(1/2) > 0
            \qquad\text{for all }|x|\geq R.
      \end{align}
      Thus \(\nu\) and \(z_0\) satisfy the assumptions of Section~\ref{sec:cal}.
      Let \(\mathsf d\) be the calibrated distance associated with \(\nu\) and \(z_0\), as defined in Definition~\ref{def:calibrated-distance}.
      By Lemma~\ref{lem:cal}(a), we have
      \begin{align}
            \mathsf d(z_0) &=0, \qquad
            \mathsf d(x) > 0\quad\text{for }x \neq z_0,\\
            |\nabla\mathsf d| &\leq \nu
            \quad\text{a.e. in }\R^2.
            \label{eq:main-cal-properties}
      \end{align}
      Using \(H\) and \(B_0\), we define
      \begin{align}
            \widehat\tau:=H^{-1}\circ\mathsf d, \qquad
            \widehat u:=B_0\circ\widehat\tau.
            \label{eq:main-test-function}
      \end{align}
      By Lemma~\ref{lem:weights}(b), \(H\) is a strictly increasing bijection from \([0,\infty)\) onto \([0,\infty)\).
      Hence \(\widehat\tau\) is well-defined.
      Moreover,
      \begin{align}
            \widehat\tau(z_0) = 0, \qquad
            \widehat\tau(x) > 0\quad\text{for }x\neq z_0, \qquad
            \widehat u(z_0) = B_0(0).
      \end{align}
      Since \(H'=\kappa>0\) on \((0,\infty)\), the inverse function theorem shows that \(H^{-1}\in C^1((0,\infty))\).
      Together with \(B_0\in C^1((0,\infty))\) and the Lipschitz continuity of \(\mathsf d\), this implies that \(\widehat u\) is locally Lipschitz on \(\R^2\setminus\{z_0\}\).
      Furthermore, since \(\mathsf d\) is Lipschitz continuous on \(\R^2\), \(H^{-1}\) is continuous on \([0,\infty)\) by Lemma~\ref{lem:weights}(b), and \(B_0\) is continuous on \([0,\infty)\) by Lemma~\ref{lem:radial}(a)--(b), the composition \(\widehat u=B_0\circ H^{-1}\circ\mathsf d\) is continuous on \(\R^2\).
      We next compute its gradient.
      Since \(\widehat\tau(x)>0\) for \(x\neq z_0\) and \(\kappa(t)>0\) for \(t>0\) by Lemma~\ref{lem:weights}(b), we have \(H'(\widehat\tau(x))=\kappa(\widehat\tau(x))>0\) for \(x\neq z_0\).
      Thus, by the inverse function theorem and the chain rule, for almost every \(x\neq z_0\),
      \begin{align}
            \nabla\widehat\tau(x)
            &= (H^{-1})'(\mathsf d(x))\nabla\mathsf d(x)\\
            &= \frac{1}{H'(H^{-1}(\mathsf d(x)))} \nabla\mathsf d(x)\\
            &= \frac{1}{\kappa(\widehat\tau(x))}
            \nabla\mathsf d(x).
      \end{align}
      Since \(B_0'=-\beta\) and \(\gamma=\beta/\kappa\), we obtain
      \begin{align}
            \nabla\widehat u(x)
            = -\gamma(\widehat\tau(x))\nabla\mathsf d(x)
            \qquad\text{for a.e. } x\neq z_0.
            \label{eq:main-grad-u}
      \end{align}
      Finally, using \(\rho=F\circ s\), \(\nu=\kappa\circ s\), and the definition of \(q\), we deduce from \eqref{eq:main-grad-u} and \eqref{eq:main-cal-properties} that
      \begin{align}
            \rho(x)^{-2}|\nabla\widehat u(x)|^2
            &= \frac{\gamma(\widehat\tau(x))^2}{\rho(x)^2} |\nabla\mathsf d(x)|^2\\
            &\leq \frac{\gamma(\widehat\tau(x))^2\nu(x)} {\rho(x)^2}|\nabla\mathsf d(x)|\\
            &= \gamma(\widehat\tau(x))^2q(s(x)) |\nabla\mathsf d(x)|
            \qquad\text{for a.e. }x\in\R^2.
            \label{eq:main-pointwise-gradient}
      \end{align}
      Since \(s^{-1}(\{0\})=Z_\rho\) is finite and \(q\) is defined on \((0,\infty)\), \(q(s(x))\) is defined for a.e. \(x\in\R^2\).
      Throughout, its value on \(Z_\rho\) may be assigned arbitrarily, without affecting any of the integrals below.

      \medskip
      \noindent
      \textit{Step 2.}
      In this step, we establish, for each \(R>0\), the perimeter bound for \(\widehat K(H(R))\) in \eqref{eq:main-perimeter} and the area bound for \(\{\widehat\tau<R\}\) in \eqref{eq:main-area}.
      For \(r>0\), set
      \begin{align}
            p(r) := \Per(\widehat K(H(r))), \qquad
            Y(r) := \int_0^r y(t)\kappa'(t)\,\dd t.
      \end{align}
      By Lemma~\ref{lem:profile}(d), \(y(t)\geq0\) for a.e. \(t>0\).
      Moreover, Lemma~\ref{lem:weights}(b) and the local absolute continuity of \(\kappa\) imply that \(\kappa'(t)\geq0\) for a.e. \(t>0\).
      Hence \(Y\) is nondecreasing.

      Fix \(R>0\).
      Since \(\kappa\) is nondecreasing and \(\nu=\kappa\circ s\), we have
      \begin{align}
            \{\nu<\kappa(R)\} \subset \{s<R\} = \{\rho<F(R)\}.
            \label{eq:main-sublevel-inclusion}
      \end{align}
      Since \(F(R)<1\) and \(\rho(x)\to1\) as \(|x|\to\infty\) by \textup{(H1)}, the set \(\{s<R\}\) is bounded.
      Hence \(\{\nu<\kappa(R)\}\) is bounded.
      We can therefore apply Lemma~\ref{lem:cal}(b)--(c) with \(\eta=H(R)\) and \(h=\kappa(R)\), obtaining
      \begin{align}
            \kappa(R)p(R)
            \leq
            2\pi H(R)
            +\int_{\{\nu<\kappa(R)\}}|\nabla\nu|\,\dd x.
            \label{eq:main-perimeter-1}
      \end{align}
      Since \(F'(t)>0\) for a.e. \(t>0\) by Lemma~\ref{lem:profile}(b), Lemma~\ref{lem:profile}(c) implies that \(F'(s(x))>0\) for a.e. \(x\in\R^2\).
      Thus, by the chain rule and the identity \(\Phi=\kappa\circ F^{-1}\), we obtain
      \begin{align}
            |\nabla\nu(x)|
            = \frac{\kappa'(s(x))}{F'(s(x))} |\nabla\rho(x)|
            \qquad\text{for a.e. }x\in\R^2.
      \end{align}
      Hence, applying the coarea identity in Lemma~\ref{lem:profile}(d) with
      \begin{align}
            \Psi(t) := \mathbf 1_{(0,R)}(t) \frac{\kappa'(t)}{F'(t)},
      \end{align}
      where \(\Psi\) is set to zero on the null set \(\{F'=0\}\), we obtain
      \begin{align}
            \int_{\{s<R\}}|\nabla\nu|\,\dd x
            &=\int_0^R\kappa'(t)P(t)\,\dd t\\
            &=2\pi\int_0^R t\kappa'(t)\,\dd t
            +\int_0^R y(t)\kappa'(t)\,\dd t\\
            &=2\pi R\kappa(R)-2\pi H(R)+Y(R).
            \label{eq:main-nu-gradient}
      \end{align}
      Here we used \(P(t)=2\pi t+y(t)\) in the second equality.
      The last equality follows from integration by parts, together with the definitions of \(H\) and \(Y\), and \(\lim_{t\downarrow0}\kappa(t)=0\) by Lemma~\ref{lem:weights}(b).
      Since \(\kappa(R)>0\) by Lemma~\ref{lem:weights}(b), combining \eqref{eq:main-perimeter-1}, \eqref{eq:main-sublevel-inclusion}, and \eqref{eq:main-nu-gradient}, we obtain
      \begin{align}
            p(R)\leq 2\pi R+\frac{Y(R)}{\kappa(R)}.
            \label{eq:main-perimeter}
      \end{align}
      By Lemma~\ref{lem:cal}(b), the set \(\widehat K(H(R))\) is compact and convex. Moreover,
      \begin{align}
            \{\widehat\tau<R\} = \{\mathsf d<H(R)\}
            \subset\widehat K(H(R)).
      \end{align}
      Applying the isoperimetric inequality to \(\widehat K(H(R))\), we obtain
      \begin{align}
            |\{\widehat\tau<R\}|
            \leq |\widehat K(H(R))|
            \leq \frac{p(R)^2}{4\pi}.
      \end{align}
      Combining this with \eqref{eq:main-perimeter}, we conclude that
      \begin{align}
            |\{\widehat\tau<R\}|
            &\leq \frac{1}{4\pi} \left(2\pi R + \frac{Y(R)}{\kappa(R)}\right)^2\\
            &= \pi R^2 + \frac{RY(R)}{\kappa(R)} + \frac{Y(R)^2}{4\pi\kappa(R)^2}.
            \label{eq:main-area}
      \end{align}

      \medskip
      \noindent
      \textit{Step 3.}
      In this step, we prove the following inequality:
      \begin{align}
            \int_{\R^2} \rho^{-2}|\nabla\widehat u|^2\,\dd x
            \leq \int_{\R^2} \frac{B_0'(|x|)^2}{F(|x|)^2}\,\dd x
            + \int_0^\infty \bigl(-(\gamma^2)'(\xi)\bigr)q(\xi)\xi Y(\xi)\,\dd \xi.
            \label{eq:main-gradient-estimate}
      \end{align}
      To prove this inequality, we first express \(\gamma^2\) as an integral.
      By Lemma~\ref{lem:weights}(c), \(\gamma\) is nonincreasing and \(\gamma(t)\to0\) as \(t\to\infty\).
      Since \(\gamma\) is locally absolutely continuous, we have
      \begin{align}
            \gamma(t)^2 = \int_t^\infty \bigl(-(\gamma^2)'(\xi)\bigr)\,\dd\xi
            = \int_0^\infty \mathbf 1_{\{t<\xi\}} \bigl(-(\gamma^2)'(\xi)\bigr)\,\dd\xi
            \qquad\text{for }t>0.
      \end{align}
      Substituting \(t=\widehat\tau(x)\) and applying Tonelli's theorem to \eqref{eq:main-pointwise-gradient}, we obtain
      \begin{align}
            \int_{\R^2}\rho^{-2}|\nabla\widehat u|^2\,\dd x
            &\leq \int_0^\infty \bigl(-(\gamma^2)'(\xi)\bigr) \left(
                  \int_{\{\widehat\tau<\xi\}} q(s(x))|\nabla\mathsf d(x)|\,\dd x
            \right)\,\dd\xi.
            \label{eq:main-gradient-layer}
      \end{align}
      We now estimate the inner integral.
      By \eqref{eq:main-cal-properties}, we have
      \begin{align}
            q(s(x))|\nabla\mathsf d(x)|
            \leq q(s(x))\nu(x)
            = \frac{\kappa(s(x))^2}{F(s(x))^2}
            \leq C^2
            \qquad\text{for a.e. }x \in \R^2,
      \end{align}
      where \(C>0\) is the constant in \eqref{eq:kappa-F-bound}.
      Since both \(\{\widehat\tau<\xi\}\) and \(\{s\leq\xi\}\) are bounded, all the integrals in the following comparison are finite.
      Since \(q\) is nonincreasing by Lemma~\ref{lem:weights}(a), for every \(\xi\in(0,\infty)\), we have
      \begin{align}
            q(s(x)) - q(\xi) & \geq 0 &&\text{for all }x\in\{0<s\leq\xi\},\\
            q(s(x)) - q(\xi) & \leq 0 &&\text{for all }x\in\{s>\xi\}.
      \end{align}
      Using the above sign properties we obtain
      \begin{align}
            \int_{\{\widehat\tau<\xi\}} (q(s(x))-q(\xi))|\nabla\mathsf d(x)|\,\dd x
            \leq \int_{\{s\leq\xi\}} (q(s(x))-q(\xi))|\nabla\mathsf d(x)|\,\dd x.
      \end{align}
      To see this, we split the integration domain into \(\{\widehat\tau<\xi\}\cap\{s>\xi\}\) and \(\{\widehat\tau<\xi\}\cap\{s\leq\xi\}\).
      On the former set, the integrand is nonpositive.
      On the latter, it is nonnegative.
      Moreover, it is also nonnegative throughout \(\{s\leq\xi\}\).
      Hence, we can enlarge the integration domain to \(\{s\leq\xi\}\), which gives the desired inequality.
      Since \(q(s(x))-q(\xi)\geq0\) on \(\{0<s\leq\xi\}\), the gradient bound in \eqref{eq:main-cal-properties} gives
      \begin{align}
            \int_{\{s\leq\xi\}} (q(s(x))-q(\xi))|\nabla\mathsf d(x)|\,\dd x
            \leq \int_{\{s\leq\xi\}} (q(s(x))-q(\xi))\nu(x)\,\dd x.
      \end{align}
      Writing \(q(s(x))=q(\xi)+(q(s(x))-q(\xi))\), we therefore obtain
      \begin{align}
            \int_{\{\widehat\tau<\xi\}} q(s(x))|\nabla\mathsf d(x)|\,\dd x
            &\leq q(\xi)\int_{\{\widehat\tau<\xi\}} |\nabla\mathsf d(x)|\,\dd x
            + \int_{\{s\leq\xi\}} (q(s(x))-q(\xi))\nu(x)\,\dd x\\
            &= \int_{\{s\leq\xi\}}q(s(x))\nu(x)\,\dd x\\
            &\qquad + q(\xi)\left(
                  \int_{\{\widehat\tau<\xi\}} |\nabla\mathsf d(x)|\,\dd x
                  - \int_{\{s\leq\xi\}}\nu(x)\,\dd x
            \right).
            \label{eq:main-inner-1}
      \end{align}
      Since \(\widehat\tau = H^{-1}\circ\mathsf d\), we have \(\{\widehat\tau<\xi\} = \{\mathsf d<H(\xi)\}\).
      Thus, Lemma~\ref{lem:cal}(d) gives
      \begin{align}
            \int_{\{\widehat\tau<\xi\}} |\nabla\mathsf d(x)|\,\dd x
            = \int_0^{H(\xi)} \Per(\widehat K(\eta))\,\dd\eta.
      \end{align}
      Changing variables by \(\eta=H(t)\), and using \(H'(t)=\kappa(t)\) and \(p(t)=\Per(\widehat K(H(t)))\), we obtain
      \begin{align}
            \int_{\{\widehat\tau<\xi\}} |\nabla\mathsf d(x)|\,\dd x
            &= \int_0^\xi\kappa(t)p(t)\,\dd t\\
            &\leq 2\pi\int_0^\xi t\kappa(t)\,\dd t + \int_0^\xi Y(t)\,\dd t,
      \end{align}
      where we used \eqref{eq:main-perimeter} in the last inequality.
      On the other hand, Lemma~\ref{lem:profile}(c) gives
      \begin{align}
            \int_{\{s\leq\xi\}}\nu(x)\,\dd x
            = \int_{\{s\leq\xi\}}\kappa(s(x))\,\dd x
            = 2\pi\int_0^\xi t\kappa(t)\,\dd t.
      \end{align}
      Since \(Y\) is nondecreasing, it follows that
      \begin{align}
            \int_{\{\widehat\tau<\xi\}} |\nabla\mathsf d(x)|\,\dd x - \int_{\{s\leq\xi\}}\nu(x)\,\dd x
            \leq \int_0^\xi Y(t)\,\dd t
            \leq \xi Y(\xi).
      \end{align}
      Substituting this estimate into \eqref{eq:main-inner-1}, and recalling that \(\nu=\kappa\circ s\), we obtain
      \begin{align}
            \int_{\{\widehat\tau<\xi\}} q(s(x))|\nabla\mathsf d(x)|\,\dd x
            \leq \int_{\{s\leq\xi\}} q(s(x))\kappa(s(x))\,\dd x + q(\xi) \xi Y(\xi).
            \label{eq:main-inner}
      \end{align}
      We substitute \eqref{eq:main-inner} into \eqref{eq:main-gradient-layer}.
      By Tonelli's theorem, the first term on the right-hand side can be evaluated as follows:
      \begin{align}
            &\int_0^\infty \left(\bigl(-(\gamma^2)'(\xi)\bigr)
                  \int_{\{s\leq\xi\}}q(s(x))\kappa(s(x))\,\dd x
            \right)\,\dd\xi\\
            &= \int_{\R^2} \left(
                  q(s(x))\kappa(s(x)) \left( \int_{s(x)}^\infty \bigl(-(\gamma^2)'(\xi)\bigr)\,\dd\xi
            \right)\right)\dd x\\
            &= \int_{\R^2}q(s(x))\kappa(s(x)) \gamma(s(x))^2\,\dd x\\
            &= \int_{\R^2} \frac{\beta(s(x))^2}{F(s(x))^2}\,\dd x\\
            &= \int_{\R^2} \frac{\beta(|x|)^2}{F(|x|)^2}\,\dd x\\
            &= \int_{\R^2} \frac{B_0'(|x|)^2}{F(|x|)^2}\,\dd x.
      \end{align}
      Here we used \(\lim_{\xi\to\infty}\gamma(\xi)=0\), \(q=\kappa/F^2\), \(\gamma=\beta/\kappa\), \(\beta=-B_0'\) and the integral identity in Lemma~\ref{lem:profile}(c).
      Combining this identity with \eqref{eq:main-gradient-layer} and \eqref{eq:main-inner} yields the inequality stated at the beginning of this step.

      \medskip
      \noindent
      \textit{Step 4.}
      Recall that
      \begin{align}
            \|v\|_\rho^2 := \int_{\R^2} \bigl(\rho^{-2}|\nabla v|^2 + v^2\bigr)\,\dd x.
      \end{align}
      In this step, we prove the following inequality:
      \begin{align}
            \frac{1}{2}\|\widehat u\|_\rho^2
            \leq \pi B_0(0) + \int_0^\infty (\beta'(t))_+W_0(t) \left[y(t) + \frac{y(t)^2}{4\pi t}\right]\dd t < \infty.
            \label{eq:main-u-energy}
      \end{align}

      By Lemma~\ref{lem:radial}(a)--(b), \(B_0\) is positive, decreasing, and \(C^1\) on \((0,\infty)\), with \(B_0(r)\to0\) as \(r\to\infty\).
      Hence, by the fundamental theorem of calculus and the identity \(B_0'=-\beta\), we have
      \begin{align}
            \frac{1}{2}B_0(t)^2
            &= -\frac{1}{2}\int_t^\infty (B_0^2)'(\xi)\,\dd\xi\\
            &= \int_t^\infty B_0(\xi)\beta(\xi)\,\dd\xi
            \qquad\text{for }t>0.
      \end{align}
      By the continuity of \(B_0\) at \(t=0\), the identity also holds at \(t=0\).
      Taking \(t=|x|\) and \(t=\widehat\tau(x)\), respectively, and recalling that \(\widehat u=B_0\circ\widehat\tau\), we obtain
      \begin{align}
            \frac{1}{2}B_0(|x|)^2 &= \int_0^\infty \mathbf 1_{\{|x|<\xi\}} B_0(\xi)\beta(\xi)\,\dd\xi,\\
            \frac{1}{2}\widehat u(x)^2 &= \int_0^\infty \mathbf 1_{\{\widehat\tau(x)<\xi\}} B_0(\xi)\beta(\xi)\,\dd\xi.
      \end{align}
      Applying Tonelli's theorem to both identities, we obtain
      \begin{align}
            \frac{1}{2}\int_{\R^2}B_0(|x|)^2\,\dd x &= \pi\int_0^\infty B_0(\xi)\beta(\xi)\xi^2\,\dd\xi,
            \label{eq:main-radial-L2}\\
            \frac{1}{2}\int_{\R^2}\widehat u^2\,\dd x &= \int_0^\infty B_0(\xi)\beta(\xi) |\{\widehat\tau<\xi\}|\,\dd\xi.
            \label{eq:main-u-L2}
      \end{align}
      It follows from \eqref{eq:main-u-L2} that
      \begin{align}
            \frac{1}{2} \int_{\R^2} \widehat u^2\,\dd x
            &= \int_0^\infty B_0(\xi)\beta(\xi) |\{\widehat\tau<\xi\}|\,\dd\xi\\
            &\leq \int_0^\infty B_0(\xi)\beta(\xi) \left[
                  \pi\xi^2 + \frac{\xi Y(\xi)}{\kappa(\xi)} + \frac{Y(\xi)^2}{4\pi\kappa(\xi)^2}
            \right]\dd\xi\\
            &= \frac{1}{2} \int_{\R^2}B_0(|x|)^2\,\dd x
            + \int_0^\infty B_0(\xi)\beta(\xi) \left[
                  \frac{\xi Y(\xi)}{\kappa(\xi)} + \frac{Y(\xi)^2}{4\pi\kappa(\xi)^2}
            \right]\dd\xi.
            \label{eq:main-L2-estimate}
      \end{align}
      Here the inequality follows from \eqref{eq:main-area}, and the last equality follows from \eqref{eq:main-radial-L2}.
      Combining \eqref{eq:main-gradient-estimate} and \eqref{eq:main-L2-estimate}, and using the second identity in \eqref{eq:radial-WB} (from Lemma~\ref{lem:radial}(a)) and Lemma~\ref{lem:radial}(c), we obtain
      \begin{align}
            \frac{1}{2}\|\widehat u\|_\rho^2-\pi B_0(0)
            \leq{}& \int_0^\infty \left[
                  \frac{1}{2}\bigl(-(\gamma^2)'(\xi)\bigr)q(\xi)\xi Y(\xi) + B_0(\xi)\beta(\xi)\frac{\xi Y(\xi)}{\kappa(\xi)}
            \right]\dd \xi\\
            &+ \int_0^\infty B_0(\xi)\beta(\xi) \frac{Y(\xi)^2}{4\pi\kappa(\xi)^2}\,\dd \xi.
            \label{eq:main-combined}
      \end{align}
      By Lemma~\ref{lem:weights}(d), and since \(\kappa,q,\gamma\) are positive on \((0,\infty)\) and \(\gamma\) is nonincreasing there, we have
      \begin{align}
            -\frac{g'(\xi)}{\xi}
            = \frac{1}{2}\bigl(-(\gamma^2)'(\xi)\bigr)q(\xi) + \frac{B_0(\xi)\beta(\xi)}{\kappa(\xi)}
            \geq \frac{B_0(\xi)\beta(\xi)}{\kappa(\xi)}
            \qquad\text{for a.e. }\xi>0.
      \end{align}
      Consequently, \eqref{eq:main-combined} yields
      \begin{align}
            \frac{1}{2}\|\widehat u\|_\rho^2-\pi B_0(0)
            &\leq \int_0^\infty (-g'(\xi))Y(\xi)\,\dd \xi
            + \int_0^\infty (-g'(\xi))\frac{Y(\xi)^2}{4\pi \xi\kappa(\xi)}\,\dd \xi.
            \label{eq:main-g-error}
      \end{align}
      By Lemma~\ref{lem:profile}(d) and Lemma~\ref{lem:weights}(b), (d), we have \(y\geq0\), \(\kappa'\geq0\), and \(g'\leq0\) a.e. on \((0,\infty)\).
      Thus, Tonelli's theorem, together with \(\lim_{\xi\to\infty}g(\xi)=0\) from Lemma~\ref{lem:weights}(d), gives
      \begin{align}
            \int_0^\infty (-g'(\xi))Y(\xi)\,\dd \xi
            &= \int_0^\infty y(t)\kappa'(t) \left(\int_t^\infty - g'(\xi)\,\dd \xi\right)\dd t\\
            &= \int_0^\infty y(t)\kappa'(t)g(t)\,\dd t.
            \label{eq:main-g-linear}
      \end{align}
      For the second term in \eqref{eq:main-g-error}, the Cauchy--Schwarz inequality gives
      \begin{align}
            Y(\xi)^2 &= \left(\int_0^\xi y(t)\kappa'(t)\,\dd t\right)^2\\
            &\leq \left(\int_0^\xi y(t)^2\kappa'(t)\,\dd t\right) \left(\int_0^\xi\kappa'(t)\,\dd t\right)\\
            &= \kappa(\xi)\int_0^\xi y(t)^2\kappa'(t)\,\dd t,
      \end{align}
      where we used \(\kappa(0+)=0\) by Lemma~\ref{lem:weights}(b).
      It follows from Tonelli's theorem that
      \begin{align}
            &\int_0^\infty (-g'(\xi))\frac{Y(\xi)^2}{4\pi \xi\kappa(\xi)}\,\dd \xi\\
            &\leq \frac{1}{4\pi} \int_0^\infty y(t)^2\kappa'(t) \left(\int_t^\infty\frac{-g'(\xi)}{\xi}\,\dd \xi\right)\dd t\\
            &\leq \frac{1}{4\pi} \int_0^\infty \frac{y(t)^2}{t}\kappa'(t)g(t)\,\dd t.
            \label{eq:main-g-quadratic}
      \end{align}
      In the last inequality, we used \(\xi\geq t\), \(g'\leq0\) a.e., and \(\int_t^\infty -g'(\xi)\,\dd \xi=g(t)\).

      Combining \eqref{eq:main-g-error}, \eqref{eq:main-g-linear}, and \eqref{eq:main-g-quadratic}, and using \(\kappa'(t)g(t)=(\beta'(t))_+W_0(t)\) from Lemma \ref{lem:weights}(e), we obtain
      \begin{align}
            \frac{1}{2}\|\widehat u\|_\rho^2
            \leq \pi B_0(0) + \int_0^\infty (\beta'(t))_+W_0(t) \left[y(t) + \frac{y(t)^2}{4\pi t}\right]\dd t.
      \end{align}
      Moreover, Lemma~\ref{lem:weights}(e) and Lemma~\ref{lem:profile}(e) give
      \begin{align}
            0
            \leq
            \int_0^\infty
            (\beta'(t))_+W_0(t)
            \left[y(t)+\frac{y(t)^2}{4\pi t}\right]\dd t
            \leq
            \delta_{\mathrm{iso}}
            <\infty.
      \end{align}
      Since \(B_0(0)<\infty\) by Lemma~\ref{lem:radial}(b), we obtain \eqref{eq:main-u-energy}.

      \medskip
      \noindent
      \textit{Step 5.}
      Although \(\widehat u\) is continuous on \(\R^2\) and locally Lipschitz away from \(z_0\), it need not belong to \(\mathcal V_\rho\).
      In this step, we approximate \(\widehat u\) by functions in \(\mathcal V_\rho\) to establish \eqref{eq:main-M-bound}.

      Write
      \begin{align}
            Z_\rho = \{z_1,\ldots,z_k\}, \qquad
            a_i := \widehat u(z_i).
      \end{align}
      By Lemma~\ref{lem:radial}(b), \(B_0\) is positive on \([0,\infty)\).
      Hence \(a_i>0\) for all \(i=1,\ldots,k\).
      For \(0<\varepsilon<\frac{1}{2}\min_{1\le i\le k}a_i\), define a map \(\Psi_\varepsilon:[0,\infty)\to[0,\infty)\) by
      \begin{align}
            \Psi_\varepsilon(t) := \int_0^t \mathbf 1_{\R\setminus\bigcup_{i=1}^k(a_i-\varepsilon,a_i+\varepsilon)}(\tau)\,\dd\tau.
      \end{align}
      Then \(\Psi_\varepsilon\) is nondecreasing and \(1\)-Lipschitz continuous.
      Moreover,
      \begin{align}
            &0\le\Psi_\varepsilon(t)\le t, \\
            &\Psi_\varepsilon(t)\longrightarrow t
            \quad\text{uniformly on }[0,\infty)
            \quad\text{as }\varepsilon\downarrow0.
      \end{align}
      By construction, \(\Psi_\varepsilon\) is constant on each interval \([a_i-\varepsilon,a_i+\varepsilon]\).
      Set
      \begin{align}
            \widehat u_\varepsilon := \Psi_\varepsilon\circ\widehat u.
      \end{align}
      It immediately follows that
      \begin{align}
            &\widehat u_\varepsilon\le\widehat u,\\
            &\widehat u_\varepsilon\longrightarrow\widehat u
            \qquad\text{pointwise in }\R^2.
      \end{align}
      By the continuity of \(\widehat u\), \(\widehat u_\varepsilon\) is constant in a neighborhood of each \(z_i\).
      In particular, it is constant near \(z_0\).
      Hence, \(\widehat u_\varepsilon\) is locally Lipschitz on \(\R^2\), since \(\widehat u\) is locally Lipschitz on \(\R^2\setminus\{z_0\}\) by Step 1 and \(\Psi_\varepsilon\) is Lipschitz.
      By the chain rule, we have
      \begin{align}
            \nabla\widehat u_\varepsilon(x)
            = \Psi_\varepsilon'(\widehat u(x))\nabla\widehat u(x)
            \qquad\text{for a.e. } x \in \R^2.
            \label{eq:main-u-eps-chain}
      \end{align}
      For every \(x\) such that \(\widehat u(x)\notin\{a_1,\ldots,a_k\}\), the value \(\widehat u(x)\) lies outside \(\bigcup_{i=1}^k(a_i-\varepsilon,a_i+\varepsilon)\) for all sufficiently small \(\varepsilon\).
      Hence \(\Psi_\varepsilon'(\widehat u(x))=1\).
      On the other hand, since \(\widehat u\) is locally Lipschitz on \(\R^2\setminus\{z_0\}\), we have \(\nabla\widehat u=0\) almost everywhere on each level set \(\{\widehat u=a_i\}\).
      Since \(\Psi_\varepsilon\) is constant near \(a_i\), \eqref{eq:main-u-eps-chain} also gives \(\nabla\widehat u_\varepsilon=0\) almost everywhere on \(\{\widehat u=a_i\}\).
      Consequently,
      \begin{align}
            \nabla\widehat u_\varepsilon
            \longrightarrow\nabla\widehat u
            \qquad\text{a.e. in }\R^2
      \end{align}
      as \(\varepsilon\downarrow0\).
      Since \(0\le\Psi_\varepsilon(t)\le t\) and \(|\Psi_\varepsilon'|\le1\), we have
      \begin{align}
            |\widehat u_\varepsilon-\widehat u| \le \widehat u, \qquad
            |\nabla\widehat u_\varepsilon-\nabla\widehat u| \le 2|\nabla\widehat u|
            \quad\text{a.e. in }\R^2
      \end{align}
      Combining the above convergence results with
      \(\|\widehat u\|_\rho<\infty\) by \eqref{eq:main-u-energy},
      the dominated convergence theorem yields
      \begin{align}
            \|\widehat u_\varepsilon-\widehat u\|_\rho \longrightarrow0
            \qquad\text{as }\varepsilon\downarrow0.
            \label{eq:main-flattening}
      \end{align}

      We next introduce a cut-off at infinity.
      Let \(\chi_R:\R^2\to[0,1]\) be a smooth function satisfying
      \begin{align}
            \chi_R = 1\text{ on }\bD_R,\qquad
            \chi_R = 0\text{ outside }\bD_{2R},\qquad
            |\nabla\chi_R| \le \frac{C}{R},
      \end{align}
      for some constant \(C>0\) independent of \(R\).
      Since \(Z_\rho\) is finite, we may choose \(R\) sufficiently large that \(Z_\rho\subset\bD_R\).
      For such \(R\), set
      \begin{align}
            v_{\varepsilon,R} := \chi_R\widehat u_\varepsilon.
      \end{align}
      Since \(\chi_R\) and \(\widehat u_\varepsilon\) are locally Lipschitz, so is \(v_{\varepsilon,R}\).
      Moreover, \(v_{\varepsilon,R}\) is compactly supported, and hence globally Lipschitz.
      Finally, since \(\chi_R=1\) on \(\bD_R\), \(v_{\varepsilon,R}=\widehat u_\varepsilon\) in a neighborhood of each \(z_i\).
      Thus \(v_{\varepsilon,R}\) is constant in a neighborhood of each \(z_i\), and consequently \(v_{\varepsilon,R}\in\mathcal V_\rho\).

      We now show that \(v_{\varepsilon,R}\) approximates \(\widehat u_\varepsilon\) in the norm \(\|\cdot\|_\rho\).
      For fixed \(\varepsilon>0\), since \(\chi_R\to1\) pointwise as \(R\to\infty\), the dominated convergence theorem gives
      \begin{align}
            \int_{\R^2} (1-\chi_R)^2\widehat u_\varepsilon^2\,\dd x &\longrightarrow0,\\
            \int_{\R^2} \rho^{-2}(1-\chi_R)^2 |\nabla\widehat u_\varepsilon|^2\,\dd x &\longrightarrow0
      \end{align}
      as \(R\to\infty\).
      Moreover, by \textup{(H1)}, there exists \(R_0>0\) such that
      \(\rho(x)\ge1/2\) for \(|x|\ge R_0\).
      For \(R\ge R_0\), we have
      \begin{align}
            \int_{\R^2} \rho^{-2}\widehat u_\varepsilon^2 |\nabla\chi_R|^2\,\dd x
            &\le \frac{4C^2}{R^2} \int_{\{R\leq|x|\leq2R\}}\widehat u^2\,\dd x\\
            &\le \frac{4C^2}{R^2} \int_{\R^2}\widehat u^2\,\dd x
            \longrightarrow0
      \end{align}
      as \(R\to\infty\).
      Combining these estimates with
      \begin{align}
            \nabla(v_{\varepsilon,R}-\widehat u_\varepsilon)
            = (\chi_R-1)\nabla\widehat u_\varepsilon + \widehat u_\varepsilon\nabla\chi_R
            \quad\text{a.e. in } \R^2,
      \end{align}
      we conclude that
      \begin{align}
            \|v_{\varepsilon,R} - \widehat u_\varepsilon\|_\rho \longrightarrow 0
            \qquad\text{as }R\to\infty.
      \end{align}
      Combining this with \eqref{eq:main-flattening}, we can choose a sequence \((\varepsilon_n,R_n)\) such that
      \begin{align}
            v_n := v_{\varepsilon_n,R_n}\in\mathcal V_\rho, \qquad
            \|v_n-\widehat u\|_\rho \longrightarrow 0.
      \end{align}
      Since \(z_0\in Z_\rho\subset\bD_{R_n}\), we have \(\chi_{R_n}(z_0)=1\).
      Hence
      \begin{align}
            v_n(z_0) = \Psi_{\varepsilon_n}(B_0(0))
            \longrightarrow B_0(0)
            \quad\text{as } n\to \infty.
      \end{align}

      By the definition of \(M(\rho;z_0)\), it follows that
      \begin{align}
            M(\rho;z_0) &\ge \lim_{n\to\infty} \left(
                  2\pi v_n(z_0) - \frac{1}{2}\|v_n\|_\rho^2
            \right)\\
            &= 2\pi B_0(0) - \frac{1}{2}\|\widehat u\|_\rho^2.
      \end{align}
      Combining this with \eqref{eq:main-u-energy}, we obtain
      \begin{align}
            M(\rho;z_0) \ge \pi B_0(0) - \int_0^\infty (\beta'(t))_+W_0(t)
            \left[y(t)+\frac{y(t)^2}{4\pi t}\right]\dd t.
      \end{align}
      This proves \eqref{eq:main-M-bound}.

      \medskip
      \noindent
      \textit{Step 6.}
      In this step, we characterize the configurations satisfying \eqref{eq:main-equality-condition}.
      
      We first show that if there exists \(z\in\R^2\) such that
      \begin{align}
            \rho(x) = F(|x-z|)
            \qquad\text{for all }x\in\R^2,
      \end{align}
      then \eqref{eq:main-equality-condition} holds.
      Indeed, in this case, \(s(x)=|x-z|\), and hence
      \begin{align}
            P(t) = 2\pi t, \qquad 
            y(t) = 0
            \quad\text{for all }t>0.
      \end{align}
      Thus \(\delta_{\mathrm{iso}}=\delta_{\mathrm{mag}}=0\).
      Moreover, translation invariance gives
      \begin{align}
            \int_{\R^2}|\nabla\rho|^2\,\dd x
            = \int_{\R^2}|\nabla\rho^\#|^2\,\dd x,
      \end{align}
      so that \(\delta_{\mathrm{Dir}}=0\).

      Conversely, suppose that \eqref{eq:main-equality-condition} holds.
      We will show that there exists \(z\in\R^2\) such that
      \begin{align}
            \rho(x) = F(|x-z|)
            \qquad\text{for all }x\in\R^2.
      \end{align}
      The proof is divided into the following four substeps.

      \medskip
      \noindent
      \textit{(i)}
      In this substep, we show that, for every \(t>0\), there exists \(z(t)\in\R^2\) such that
      \begin{align}
            \{s<t\}=\bD_t(z(t)).
      \end{align}

      By \eqref{eq:main-mag-sign}, the condition \(\delta_{\mathrm{mag}}=0\) implies
      \begin{align}
            y(t)=0
            \qquad\text{for a.e. }t>0.
      \end{align}
      Thus \(P(t)=2\pi t\) for a.e. \(t>0\).
      Let \(G\subset(0,\infty)\) be a full-measure set such that
      \begin{align}
            P(t)=2\pi t
            \qquad\text{for every }t\in G.
      \end{align}
      For \(t\in G\), set
      \begin{align}
            U_t := \{s<t\}.
      \end{align}
      By Lemma~\ref{lem:profile}(c) and \textup{(H1)}, \(U_t\) is a bounded open set with \(|U_t|=\pi t^2\) and \(\partial U_t\subset\{s=t\}\).
      Hence
      \begin{align}
            2\pi t = 2\sqrt{\pi|U_t|}
            \le \Per(U_t)
            \le \cH(\partial U_t)
            \le \cH(\{s=t\})
            = P(t)
            = 2\pi t
            \quad\text{for all }t \in G.
      \end{align}
      By the equality case of the planar isoperimetric inequality (see \cite[Theorem 14.1]{Ma}), there exists \(z_t\in\mathbb R^2\) such that \(U_t\) coincides with \(\bD_t(z_t)\) up to a set of Lebesgue measure zero.
      Since both sets are open, it follows that
      \begin{align}
            U_t\subset\bD_t(z_t),
            \qquad
            \overline{U_t}=\overline{\bD_t(z_t)}.
      \end{align}
      Let \(t,t'\in G\) with \(t<t'\).
      Since \(U_t\subset U_{t'}\), we have
      \begin{align}
            \overline{\bD_t(z_t)} \subset \overline{\bD_{t'}(z_{t'})}.
      \end{align}
      Consequently,
      \begin{align}
            |z_t-z_{t'}| \le t'-t.
      \end{align}
      Therefore, the map \(t\mapsto z_t\), initially defined on \(G\), extends uniquely to a \(1\)-Lipschitz continuous map \(z:(0,\infty)\to\R^2\).

      We now show that
      \begin{align}
            U_t = \bD_t(z(t))
            \qquad\text{for every }t>0.
            \label{eq:main-sublevel-disks}
      \end{align}
      Since \(s\) is continuous and \(G\) is dense, we have
      \begin{align}
            U_t = \bigcup_{\substack{t'\in G\\t'<t}}U_{t'}.
      \end{align}
      For \(x\in U_{t'}\), the inclusion \(U_{t'}\subset\bD_{t'}(z(t'))\) and the Lipschitz continuity of \(z\) give
      \begin{align}
            |x - z(t)|
            \le |x - z(t')| + |z(t') - z(t)|
            < t' + (t - t')=t.
      \end{align}
      Hence \(U_t\subset\bD_t(z(t))\).

      Conversely, let \(x\in\bD_t(z(t))\).
      By the continuity of \(z\) and the density of \(G\), we can choose \(t'\in G\cap(0,t)\) sufficiently close to \(t\) such that \(x\in\bD_{t'}(z(t'))\).
      Since \(U_{t'}\) is dense in \(\bD_{t'}(z(t'))\), there exists a sequence \(x_n\in U_{t'}\) with \(x_n\to x\).
      The continuity of \(s\) then gives
      \begin{align}
            s(x) = \lim_{n\to\infty}s(x_n) \le t'<t.
      \end{align}
      Thus \(x\in U_t\), proving \eqref{eq:main-sublevel-disks}.
      In particular,
      \begin{align}
            s = t\qquad\text{on }\partial\bD_t(z(t))
            \quad\text{for every }t>0.
            \label{eq:main-s-boundary}
      \end{align}

      \medskip
      \noindent
      \textit{(ii)}
      We next show that
      \begin{align}
            |\nabla\rho(x)|=F'(s(x))
            \qquad\text{for a.e. }x\in\R^2.
            \label{eq:main-gradient-equality}
      \end{align}

      By the coarea formula, we have
      \begin{align}
            \frac{1}{2}\int_{\R^2} |\nabla\rho|^2\,\dd x
            = \frac{1}{2}\int_0^1 \left(
                  \int_{\{\rho=h\}}|\nabla\rho|\,\dd\cH
            \right)\dd h.
      \end{align}
      Moreover, changing variables \(h=F(t)\) and using \eqref{eq:profile-chain}, we obtain
      \begin{align}
            \frac{1}{2}\int_0^1 \frac{\cH(\{\rho=h\})^2}{\mu'(h)}\,\dd h
            = \frac{1}{4\pi}\int_0^\infty \frac{F'(t)^2P(t)^2}{t}\,\dd t.
      \end{align}
      On the other hand, by the polar coordinate formula,
      \begin{align}
            \frac{1}{2}\int_{\R^2} |\nabla\rho^\#|^2\,\dd x
            = \frac{1}{4\pi}\int_0^\infty F'(t)^2(2\pi t)^2\,\frac{\dd t}{t}.
      \end{align}
      Recalling the definition of \(\delta_{\mathrm{iso}}\), we therefore obtain
      \begin{align}
            \frac{1}{2}\int_0^1 \frac{\cH(\{\rho=h\})^2}{\mu'(h)}\,\dd h
            = \frac{1}{2}\int_{\R^2}|\nabla\rho^\#|^2\,\dd x + \delta_{\mathrm{iso}}.
      \end{align}
      Combining these identities with the definition of \(\delta_{\mathrm{Dir}}\), we conclude that
      \begin{align}
            \delta_{\mathrm{Dir}} - \delta_{\mathrm{iso}}
            = \frac{1}{2}\int_0^1 \left[
                  \int_{\{\rho=h\}} |\nabla\rho|\,\dd\cH
                  - \frac{\cH(\{\rho=h\})^2}{\mu'(h)}
            \right]\dd h.
      \end{align}
      By the Cauchy--Schwarz inequality established in the proof of Lemma~\ref{lem:profile}(e), namely \eqref{eq:profile}, the integrand in square brackets is nonnegative, and the assumption \(\delta_{\mathrm{Dir}} - \delta_{\mathrm{iso}}=0\) implies equality in \eqref{eq:profile} for a.e. \(h\in(0,1)\).
      The equality condition then shows that
      \begin{align}
            |\nabla\rho(x)| = \frac{\cH(\{\rho=h\})}{\mu'(h)} 
            \quad\text{for }\cH\text{-a.e. }x\in\{\rho=h\},
            \quad\text{for a.e. }h\in(0,1).
      \end{align}
      Since \(F^{-1}\) is locally absolutely continuous by Lemma~\ref{lem:profile}(b), the preceding identity holds with \(h=F(t)\) for a.e. \(t>0\).
      By \eqref{eq:profile-chain} and Step 6(i), we have
      \begin{align}
            &\mu'(F(t))F'(t)=2\pi t
            &&\quad\text{for a.e. }t>0,\\
            &\cH(\{\rho=F(t)\})=P(t)=2\pi t
            &&\quad\text{for a.e. }t>0.
      \end{align}
      Consequently,
      \begin{align}
            |\nabla\rho(x)|
            = \frac{\cH(\{\rho=F(t)\})}{\mu'(F(t))}
            = F'(t) = F'(s(x))
      \end{align}
      for \(\cH\)-a.e. \(x\in\{\rho=F(t)\}\), for a.e. \(t>0\).
      Let
      \begin{align}
            E := \{x\in\R^2\mid\rho(x)>0,\ |\nabla\rho(x)|\ne F'(s(x))\}.
      \end{align}
      By the coarea formula and the change of variables \(h=F(t)\), we obtain
      \begin{align}
            \int_E|\nabla\rho|\,\dd x
            &= \int_0^1 \cH(E\cap\{\rho=h\})\,\dd h\\
            &= \int_0^\infty \cH(E\cap\{\rho=F(t)\})F'(t)\,\dd t\\
            &= 0.
      \end{align}
      Hence \(\nabla\rho=0\) a.e. on \(E\), and \textup{(H2)} implies \(|E|=0\).
      Since \(Z_\rho\) is finite, this proves \eqref{eq:main-gradient-equality}.

      \medskip
      \noindent
      \textit{(iii)}
      We now show that \(s\) is \(1\)-Lipschitz continuous.

      Fix a direction \(e\in S^1\).
      By Fubini's theorem and \eqref{eq:main-gradient-equality}, for almost every line parallel to \(e\), we have
      \begin{align}
      |\nabla\rho|=F'(s)
      \qquad\text{a.e. on that line}.
      \end{align}
      Given two points \(x,x'\) on such a line, after interchanging them if necessary, write \(x'=x+Le\), where \(L:=|x'-x|\), and define \(\psi:[0,L]\to\R\) by
      \begin{align}
            \psi(\tau):=\rho(x+\tau e).
      \end{align}
      Then \(\psi\) is Lipschitz continuous and
      \begin{align}
            |\psi'(\tau)|
            \le |\nabla\rho(x+\tau e)|
            = F'(s(x+\tau e))
            \qquad\text{for a.e. }\tau\in(0,L).
            \label{eq:psi-derivative-bound}
      \end{align}
      By Lemma~\ref{lem:profile}(b), \(F'(t)>0\) for a.e. \(t>0\), and \(F^{-1}\) is locally absolutely continuous.
      Thus, there exists a null set \(N\subset(0,\infty)\) such that
      \begin{align}
            (F^{-1})'(F(t))=\frac{1}{F'(t)}>0
            \qquad\text{for every }t\in(0,\infty)\setminus N.
            \label{eq:inverse-derivative}
      \end{align}
      Since \(F\) is Lipschitz, \(F(N)\) has measure zero.
      We fix a finite nonnegative measurable representative of \((F^{-1})'\), setting it equal to zero on \(F(N)\).
      Applying the one-dimensional area formula to \(\psi\)  (see \cite[Theorem 3.9]{EG}), we obtain
      \begin{align}
            \int_{\psi^{-1}(F(N))} |\psi'(\tau)|\,\dd\tau
            = \int_{F(N)}\mathcal N_\psi(h)\,\dd h
            = 0,
      \end{align}
      where
      \begin{align}
            \mathcal N_\psi(h) := \#\{\tau\in[0,L]\mid\psi(\tau)=h\}
      \end{align}
      denotes the multiplicity of \(\psi\) at \(h\).
      Hence \(\psi'=0\) a.e. on  \(\psi^{-1}(F(N))\).
      Since \(Z_\rho\) is finite, we have \(s(x+\tau e)>0\) for a.e. \(\tau\in(0,L)\).
      Moreover, \(\psi(\tau)=F(s(x+\tau e))\) implies \(s(x+\tau e)\notin N\) whenever \(\tau\notin\psi^{-1}(F(N))\).
      Thus, applying \eqref{eq:inverse-derivative} with \(t=s(x+\tau e)\), we obtain
      \begin{align}
            (F^{-1})'(\psi(\tau)) = \frac{1}{F'(s(x+\tau e))} > 0
            \quad\text{for a.e. } \tau\in(0,L)\setminus\psi^{-1}(F(N)).
      \end{align}
      Consequently, combining the above identities with \eqref{eq:psi-derivative-bound}, we obtain
      \begin{align}
            (F^{-1})'(\psi(\tau))|\psi'(\tau)| \le 1
            \qquad\text{for a.e. }\tau\in(0,L).
      \end{align}
      Applying the one-dimensional area formula to \(\psi\) once more on \([0,L]\), we obtain
      \begin{align}
            \int_0^L (F^{-1})'(\psi(\tau))|\psi'(\tau)|\,\dd\tau
            &= \int_{[0,1)} (F^{-1})'(h)\mathcal N_\psi(h)\,\dd h\\
            &\ge \int_{\min\{\psi(0),\psi(L)\}}^{\max\{\psi(0),\psi(L)\}} (F^{-1})'(h)\,\dd h\\
            &= \left|\int_{\psi(0)}^{\psi(L)} (F^{-1})'(h)\,\dd h\right|,
      \end{align}
      where we used that \((F^{-1})'(h)\ge0\) for a.e. \(h\in(0,1)\), since \(F^{-1}\) is increasing and locally absolutely continuous by Lemma~\ref{lem:profile}(b), and that \(\mathcal N_\psi(h)\ge1\) for every \(h\) between \(\psi(0)\) and \(\psi(L)\), by the continuity of \(\psi\).
      Since \(F^{-1}\) is locally absolutely continuous and \(F^{-1}(\psi(0))=s(x)\),
      \(F^{-1}(\psi(L))=s(x')\), the fundamental theorem of calculus gives
      \begin{align}
            |s(x')-s(x)| &= \left|\int_{\psi(0)}^{\psi(L)} (F^{-1})'(h)\,\dd h\right|\\
            &\le \int_0^L (F^{-1})'(\psi(\tau))|\psi'(\tau)|\,\dd\tau\\
            &\le L.
      \end{align}
      Thus the desired estimate holds for points on almost every line parallel to \(e\).
      Approximating an arbitrary line by such lines and using the continuity of \(s\), we conclude that
      \begin{align}
            |s(x')-s(x)|\le|x'-x|
            \qquad\text{for all }x,x'\in\R^2.
            \label{eq:main-s-lipschitz}
      \end{align}

      \medskip
      \noindent
      \textit{(iv)}
      Finally, we show that the centers \(z(t)\) are independent of \(t\).

      Let \(0<t<t'\).
      By \eqref{eq:main-s-boundary}, \(s=t\) on \(\partial\bD_t(z(t))\).
      On the other hand, \eqref{eq:main-sublevel-disks} gives \(s\ge t'\) on \(\R^2\setminus\bD_{t'}(z(t'))\).
      Hence \eqref{eq:main-s-lipschitz} implies
      \begin{align}
            \operatorname{dist}\left(
                  \partial\bD_t(z(t)),
                  \R^2\setminus\bD_{t'}(z(t'))
            \right)
            \ge t'-t.
      \end{align}
      Since \(\bD_t(z(t))\subset\bD_{t'}(z(t'))\), the distance on the left is
      \begin{align}
            t'-t - |z(t)-z(t')|.
      \end{align}
      It follows that \(z(t)=z(t')\).
      Thus there exists \(z\in\R^2\) such that \(z(t)=z\) for every \(t>0\).
      By \eqref{eq:main-sublevel-disks}, we conclude that
      \begin{align}
            \{s<t\} = \bD_t(z)
            \qquad\text{for every }t > 0.
      \end{align}
      Consequently,
      \begin{align}
            s(x) = |x-z|, \qquad
            \rho(x) = F(|x-z|)
            \qquad\text{for all }x\in\R^2.
      \end{align}
      This completes the proof.
\end{proof}

\begin{corollary}[Magnetic Pólya--Szegő inequality]
      \label{cor:mps}
      Let \((\phi,A)\in\cC^1\) satisfy \(\phi\in C^\infty(\R^2;\C)\) and \(A\in C^\infty(\R^2;\R^2)\), and suppose that \(\rho:=|\phi|\in\cP\).
      Let \(c^\#\in\cR\) be the axisymmetric configuration determined by \(\rho\) in
      Lemma~\ref{lem:radial}(d).
      Then the following inequalities hold:
      \begin{align}
            E_\lambda(\phi,A)
            \geq E_\lambda(c^\#) + \delta_{\mathrm{Dir}} - \delta_{\mathrm{iso}} + \delta_{\mathrm{mag}}
            \geq \erad(\lambda).
      \end{align}
\end{corollary}
\begin{proof}
      Let \(Z_\rho=\{z_1,\ldots,z_k\}\) be the zero set of \(\rho\).
      For each \(z\in Z_\rho\), let
      \begin{align}
            d_z := \deg\left(
                  \left.\frac{\phi}{|\phi|}\right|_{\partial\bD_\varepsilon(z)}
            \right),
      \end{align}
      where \(\varepsilon>0\) is chosen sufficiently small so that \(\overline{\bD_\varepsilon(z)}\) contains no zero of \(\rho\) other than \(z\), and \(\partial\bD_\varepsilon(z)\) is traversed counterclockwise.
      We regard \(d=(d_z)_{z\in Z_\rho}\) as a degree assignment for \(\rho\).

      Since \((\phi,A)\in\cC^1\), we have \(N(\phi,A)=1\).
      Hence \eqref{eq:sum-local-degrees} gives
      \begin{align}
            \sum_{z\in Z_\rho}d_z = 1.
      \end{align}
      By Lemma~\ref{lem:weak}, we obtain
      \begin{align}
            E_\lambda(\phi,A)
            \geq \frac{1}{2}\int_{\R^2}|\nabla\rho|^2\dd x
            + \frac{\lambda}{8}\int_{\R^2}(1-\rho^2)^2\dd x
            + M(\rho;d).
      \end{align}
      Since \(\rho\in\cP\), applying Theorem~\ref{thm:main-ineq}, we obtain
      \begin{align}
            \frac{1}{2}\int_{\R^2} |\nabla\rho|^2\dd x + M(\rho;d)
            \geq \frac{1}{2}\int_{\R^2}|\nabla\rho^\#|^2\dd x + \pi B_0(0)
            + \delta_{\mathrm{Dir}}
            - \delta_{\mathrm{iso}}
            + \delta_{\mathrm{mag}}.
      \end{align}
      Combining these inequalities, we obtain
      \begin{align}
            E_\lambda(\phi,A)
            \geq \frac{1}{2}\int_{\R^2}|\nabla\rho^\#|^2\dd x + \frac{\lambda}{8}
            \int_{\R^2}(1-\rho^2)^2\dd x + \pi B_0(0)
            + \delta_{\mathrm{Dir}}
            - \delta_{\mathrm{iso}}
            + \delta_{\mathrm{mag}}.
      \end{align}
      By Lemma~\ref{lem:radial}(d), the first three terms on the right-hand side equal \(E_\lambda(c^\#)\).
      Thus
      \begin{align}
            E_\lambda(\phi,A)
            \geq E_\lambda(c^\#) + \delta_{\mathrm{Dir}} - \delta_{\mathrm{iso}} + \delta_{\mathrm{mag}}.
      \end{align}
      By \eqref{eq:main-correction-nonnegative} and \(c^\#\in\cR\) from Lemma~\ref{lem:radial}(d), we obtain
      \begin{align}
            E_\lambda(\phi,A)
            \geq E_\lambda(c^\#)
            \geq \erad(\lambda).
      \end{align}
      This completes the proof.
\end{proof}

\section{Approximation of general configurations}\label{sec:approx}
Corollary~\ref{cor:mps} applies to smooth configurations in \(\cC^1\) whose moduli belong to \(\cP\).
In this section, we approximate an arbitrary configuration in \(\cC^1\) by such configurations.

\begin{lemma}
      \label{lem:cut}
      Let \((\phi,A)\in\cC^1\).
      For every \(\epsilon>0\), there exist \((\widehat\phi,\widehat A)\in\cC^1\) with \(\widehat\phi\in C^\infty(\R^2;\C)\) and \(\widehat A\in C^\infty(\R^2;\R^2)\), and \(R_1<\infty\) such that
      \begin{align}
            |\widehat\phi|&\leq1,\\
            (\widehat\phi,\widehat A) &= (e^{i\theta},\nabla\theta)
            \quad\text{for }|x|\geq R_1,\\
            E_\lambda(\widehat\phi,\widehat A) &\leq E_\lambda(\phi,A)+\epsilon,
      \end{align}
      where \(\theta\) denotes the angular coordinate in polar coordinates.
\end{lemma}
\begin{proof}
      Set \(\rho:=|\phi|\) and let \(\eta(R)\) be as in Lemma~\ref{lem:circle}.
      Since \(\mathscr E\in L^1(\R^2)\), we have \(\eta(R)\to0\) as \(R\to\infty\).
      Throughout the proof, we use polar coordinates \((r,\theta)\) and write
      \begin{align}
            \tau(\theta) := (-\sin\theta,\cos\theta)
      \end{align}
      for the counterclockwise unit tangent vector to the circles centered at the origin.
      We divide the proof into three steps.

      \medskip
      \noindent
      \textit{Step 1.}
      In this step, we modify the configuration on an annulus so that it agrees with a vacuum configuration outside a sufficiently large disk.

      Choose \(\eta_0>0\) sufficiently small that
      \begin{align}
            1 - 4\sqrt{\pi\eta_0} - \sqrt{\frac{8\eta_0}{\pi\lambda}} > \frac{1}{2}, \qquad
            \left(43 + \frac{12}{\lambda}\right)\eta_0 < \frac{\epsilon}{2}.
            \label{eq:eta0-choice}
      \end{align}
      Take \(R\geq1\) sufficiently large that \(\eta(R)\leq\eta_0\) and the winding-number conclusion of Lemma~\ref{lem:circle} holds.
      By Lemma~\ref{lem:circle}, we can choose \(r_0\in(R,2R)\) such that \(\partial\bD_{r_0}\) is a good circle.
      By Lemma~\ref{lem:circle}(i)--(ii), we have
      \begin{align}
            \rho>\frac{1}{2}
            \quad\text{on }\partial\bD_{r_0}, \qquad
            \oint_{\partial\bD_{r_0}}\mathscr E\dd s
            \leq\frac{2\eta_0}{R}.
      \end{align}
      Set
      \begin{align}
            \rho_0(\theta):=\rho(r_0,\theta), \qquad
            a_0(\theta):=A_\tau(r_0,\theta).
      \end{align}
      Here \(A_\tau=A\cdot\tau\) denotes the tangential component of \(A\) in polar coordinates, as in Lemma~\ref{lem:circle}(i).
      By the winding-number conclusion of Lemma~\ref{lem:circle}, the winding number of \(\phi/|\phi|\) on \(\partial\bD_{r_0}\) is one.
      Hence there exists a periodic function
      \(\zeta\in H^1(S^1;\R)\) such that
      \begin{align}
            \phi(r_0,\theta) = \rho_0(\theta)e^{i(\theta + \zeta(\theta))}.
      \end{align}
            Recall that \(X_\tau=j\cdot\tau/\rho^2\) was defined
      in the proof of Lemma~\ref{lem:circle}.
      Denote its restriction to \(\partial\bD_{r_0}\) by
      \(X_{\tau,0}\).
      In view of the above representation of \(\phi\), we have
      \begin{align}
            X_{\tau,0}(\theta)
            = \frac{1}{r_0}(1+\zeta'(\theta))-a_0(\theta),
      \end{align}
      where primes denote weak derivatives with respect to \(\theta\).
      Choose \(\widetilde\zeta\in C^\infty(S^1)\) such that
      \begin{align}
            \|\widetilde\zeta - \zeta\|_{H^1(S^1)}^2 \leq \eta_0.
            \label{eq:cut-phase-approx}
      \end{align}

      Using polar coordinates \((r,\theta)\), define \(\phi^{(1)}\) and \(A^{(1)}\) by
      \begin{align}
            \phi^{(1)} &:=
            \begin{cases}
                  \phi, & r<r_0,\\[2pt]
                  \big[(1-t)\rho_0+t\big] e^{i(\theta+(1-t)\zeta+t\widetilde\zeta)}, & r_0\leq r\leq2r_0,\\[2pt]
                  e^{i(\theta+\widetilde\zeta)}, & r>2r_0,
            \end{cases}\\
            A^{(1)} &:=
            \begin{cases}
                  A, & r<r_0,\\[2pt]
                  \dfrac{1}{r} \big[(1-t)r_0a_0+t(1+\widetilde\zeta')\big] e_\theta, & r_0\leq r\leq2r_0,\\[2pt]
                  \nabla(\theta+\widetilde\zeta), & r>2r_0,
            \end{cases}
      \end{align}
      where \(t=(r-r_0)/r_0\) on the annulus \(\mathcal A=\{r_0\leq r\leq2r_0\}\).
      By construction, the traces of \(\phi^{(1)}\) agree across the interfaces \(r=r_0\) and \(r=2r_0\).
      Since \(\phi^{(1)}\) belongs to \(H^1_{\mathrm{loc}}\) in each of the three regions, the standard gluing property of Sobolev spaces yields
      \begin{align}
            \phi^{(1)}\in H^1_{\mathrm{loc}}(\mathbb R^2;\mathbb C).
      \end{align}
      Similarly, the tangential traces of \(A^{(1)}\) agree across both interfaces.
      Since \(A^{(1)}\) and its curl, computed separately in each of the three regions, belong to \(L^2_{\loc}\), the agreement of the tangential traces ensures that no interface terms appear in the distributional curl.
      Hence
      \begin{align}
            \curl A^{(1)}\in L^2_{\loc}(\R^2).
      \end{align}
      Moreover, a direct calculation gives \(\curl A^{(1)}=0\) for \(r>2r_0\).
      Since \(\curl A^{(1)}\in L^2_{\loc}(\R^2)\), we conclude that
      \begin{align}
            \curl A^{(1)}\in L^2(\R^2).
      \end{align}
      Furthermore, for \(r>2r_0\), we have \(D_{A^{(1)}}\phi^{(1)}=0\) and \(|\phi^{(1)}|=1\).
      Thus the energy density vanishes on \(\{r>2r_0\}\).

      We now estimate the energy on \(\mathcal A\) in terms of the energy on \(\partial\bD_{r_0}\).
      Set
      \begin{align}
            \alpha:=\theta+(1-t)\zeta+t\widetilde\zeta.
      \end{align}
      On \(\mathcal A\), a direct calculation gives
      \begin{equation}
            \begin{aligned}
                  D_r\phi^{(1)}
                  &= e^{i\alpha} \left[
                        \frac{1-\rho_0}{r_0} + i|\phi^{(1)}|\frac{\widetilde\zeta-\zeta}{r_0}
                  \right],\\
                  D_\tau\phi^{(1)} &= e^{i\alpha}\frac{r_0}{r}(1-t) \left[
                        \frac{\rho_0'}{r_0} + i|\phi^{(1)}|X_{\tau,0}
                  \right],\\
                  \curl A^{(1)} &= \frac{1}{rr_0} \left[
                        r_0X_{\tau,0} + (\widetilde\zeta'-\zeta')
                  \right].
            \end{aligned}
            \label{eq:cut-derivatives}
      \end{equation}
      Here \(D_r\) and \(D_\tau\) denote the radial and tangential components of \(D_{A^{(1)}}\), respectively.
      Since \((\phi,A)\in\cC^1\), we have \(0\leq\rho_0\leq1\).
      By the definition of \(\phi^{(1)}\), we also have
      \begin{align}
            0 \leq 1-|\phi^{(1)}|^2 \leq 1-\rho_0^2
            \quad\text{on }\mathcal A.
            \label{eq:cut-potential-bound}
      \end{align}
      We first estimate the tangential covariant derivative.
      On \(\partial\bD_{r_0}\), the representation of \(\phi\) gives
      \begin{align}
            |D_\tau\phi|^2 = \left(\frac{\rho_0'}{r_0}\right)^2 + \rho_0^2X_{\tau,0}^2.
      \end{align}
      Since \(\rho_0\geq1/2\), we obtain
      \begin{align}
            \left(\frac{\rho_0'}{r_0}\right)^2 + X_{\tau,0}^2
            \leq 4|D_\tau\phi|^2
            \leq 4|D_A\phi|^2
            \leq 8\mathscr E
            \quad\text{on }\partial\bD_{r_0}.
            \label{eq:cut-boundary-estimate}
      \end{align}
      By \eqref{eq:cut-derivatives} and the bounds \(0\leq|\phi^{(1)}|\leq1\), \(r_0/r\leq1\), and \(0\leq1-t\leq1\) on \(\mathcal A\), we obtain
      \begin{align}
            |D_\tau\phi^{(1)}|^2 \leq \left(\frac{\rho_0'}{r_0}\right)^2 + X_{\tau,0}^2
            \quad\text{on }\mathcal A.
      \end{align}
      Integrating in polar coordinates and using \eqref{eq:cut-boundary-estimate} and \eqref{eq:circleenergy}, we obtain
      \begin{align}
            \int_{\mathcal A}|D_\tau\phi^{(1)}|^2\dd x
            &\leq \frac{3r_0^2}{2} \int_{S^1} \left[\left(\frac{\rho_0'}{r_0}\right)^2 + X_{\tau,0}^2\right]\dd\theta\\
            &\leq \frac{3r_0^2}{2}\cdot\frac{8}{r_0} \oint_{\partial\bD_{r_0}}\mathscr E\dd s\\
            &\leq 24\frac{r_0}{R}\eta_0
            \leq 48\eta_0.
      \end{align}
      Next, we estimate the radial covariant derivative.
      By \eqref{eq:cut-derivatives}, \(|\phi^{(1)}|\leq1\), and integration in polar coordinates, we obtain
      \begin{align}
            \int_{\mathcal A}|D_r\phi^{(1)}|^2\dd x
            &\leq
            \frac{3}{2}\int_{S^1}
            \left[
                  (1-\rho_0)^2+
                  (\widetilde\zeta-\zeta)^2
            \right]\dd\theta.
      \end{align}
      Since \(0\leq\rho_0\leq1\), we have \((1-\rho_0)^2\leq(1-\rho_0^2)^2\).
      Hence, by \eqref{eq:circleenergy},
      \begin{align}
            \int_{S^1}(1-\rho_0)^2\dd\theta
            &\leq
            \frac{1}{r_0}
            \oint_{\partial\bD_{r_0}}
            (1-\rho^2)^2\dd s\\
            &\leq
            \frac{16\eta_0}{\lambda r_0R}
            \leq\frac{16\eta_0}{\lambda}.
      \end{align}
      On the other hand, \eqref{eq:cut-phase-approx} gives
      \begin{align}
            \int_{S^1}(\widetilde\zeta-\zeta)^2\dd\theta
            \leq\eta_0.
      \end{align}
      Consequently,
      \begin{align}
            \int_{\mathcal A}|D_r\phi^{(1)}|^2\dd x
            \leq \frac{24\eta_0}{\lambda} + \frac{3\eta_0}{2}.
      \end{align}
      For the nonlinear potential term, using \eqref{eq:cut-potential-bound} and \eqref{eq:circleenergy}, we obtain
      \begin{align}
            \int_{\mathcal A}(1-|\phi^{(1)}|^2)^2\dd x
            \leq \frac{3r_0}{2} \oint_{\partial\bD_{r_0}}(1-\rho^2)^2\dd s
            \leq \frac{48\eta_0}{\lambda}.
      \end{align}
      Finally, using \eqref{eq:cut-derivatives}, \eqref{eq:cut-boundary-estimate}, \eqref{eq:cut-phase-approx}, and \eqref{eq:circleenergy}, and integrating in polar coordinates, we obtain
      \begin{align}
            \int_{\mathcal A}|\curl A^{(1)}|^2\dd x
            &\leq 2\log2 \left[
                  \int_{S^1}X_{\tau,0}^2\dd \theta
                  + \frac{1}{r_0^2} \int_{S^1} |\widetilde\zeta'-\zeta'|^2\dd\theta
            \right]\\
            &\leq 2\log2 \left[
                  \frac{8}{r_0} \oint_{\partial\bD_{r_0}}\mathscr E\dd s
                  + \frac{\eta_0}{r_0^2}
            \right]\\
            &\leq 2\log2 \left[
                  \frac{16\eta_0}{r_0R}
                  +\frac{\eta_0}{r_0^2}
            \right]\\
            &\leq24\eta_0,
      \end{align}
      where we have used \(34\log2<24\).
      Combining the estimates on \(\mathcal A\) and the fact that \((\phi^{(1)},A^{(1)})=(\phi,A)\) on \(\{r<r_0\}\) and has zero energy density on \(\{r>2r_0\}\), we obtain
      \begin{align}
            E_\lambda(\phi^{(1)},A^{(1)})
            \leq E_\lambda(\phi,A) + \left(43+\frac{12}{\lambda}\right)\eta_0.
            \label{eq:cut-interpolation-energy}
      \end{align}

      \medskip
      \noindent
      \textit{Step 2.}
      In this step, we apply a gauge transformation to put the configuration in the form required by the lemma outside \(\bD_{2r_0}\).

      Choose \(\varkappa\in C^\infty([0,\infty))\) such that
      \begin{align}
            \varkappa(r) = 0\quad\text{for }r\leq r_0, \qquad
            \varkappa(r) = 1\quad\text{for }r\geq2r_0.
      \end{align}
      Define
      \begin{align}
            \chi(x):=-\widetilde\zeta(\theta)\varkappa(|x|).
      \end{align}
      Since \(\varkappa\) vanishes near the origin, \(\chi\) is smooth on \(\R^2\).
      Set
      \begin{align}
            (\phi^{(2)},A^{(2)}) := (e^{i\chi}\phi^{(1)},A^{(1)}+\nabla\chi).
      \end{align}
      By gauge invariance,
      \begin{align}
            E_\lambda(\phi^{(2)},A^{(2)}) = E_\lambda(\phi^{(1)},A^{(1)}).
      \end{align}
      Moreover, for \(|x|\geq2r_0\), we have
      \begin{align}
            \phi^{(2)} = e^{i\theta}, \qquad
            A^{(2)} = \nabla\theta.
      \end{align}
      Furthermore, gauge covariance and \(\curl\nabla\chi=0\) give
      \begin{align}
            D_{A^{(2)}}\phi^{(2)} &= e^{i\chi}D_{A^{(1)}}\phi^{(1)},\\
            \curl A^{(2)} &= \curl A^{(1)}.
      \end{align}
      Hence, by Step 1,
      \begin{align}
            D_{A^{(2)}}\phi^{(2)} \in L^2(\R^2;\C^2),\qquad
            \curl A^{(2)} \in L^2(\R^2).
      \end{align}

      \medskip
      \noindent
      \textit{Step 3.}
      We finally smooth the configuration, leaving it unchanged outside a compact set.

      Let \(\varsigma\in C^\infty(\R^2)\) satisfy
      \begin{align}
            0\leq\varsigma\leq1,\qquad
            \supp\varsigma\subset\bD_{4r_0},
            \qquad
            \varsigma=1\text{ on }\bD_{3r_0}.
      \end{align}
      Let \(J_\delta\) be a nonnegative mollifier supported in \(\bD_\delta\), normalized by
      \begin{align}
            \int_{\R^2}J_\delta\dd x=1,
      \end{align}
      where \(0<\delta<r_0\).
      Set
      \begin{align}
            \phi_\delta &:= \phi^{(2)} + \varsigma(\phi^{(2)}*J_\delta-\phi^{(2)}),\\
            A_\delta &:= A^{(2)} + \varsigma(A^{(2)}*J_\delta-A^{(2)}).
      \end{align}
      Here, \(*\) denotes convolution on \(\R^2\), taken componentwise for vector-valued fields.
      Since \((\phi^{(2)},A^{(2)})\) is smooth on \(\{|x|>2r_0\}\) and \(\delta<r_0\), the pair \((\phi_\delta,A_\delta)\) is smooth on \(\R^2\).
      Since \(|\phi^{(2)}|\leq1\), \(0\leq\varsigma\leq1\), and \(J_\delta\) is nonnegative with unit integral, the definition of \(\phi_\delta\) gives
      \begin{align}
            |\phi_\delta| \leq 1.
      \end{align}
      Also, since \(\varsigma=0\) outside \(\bD_{4r_0}\),
      \begin{align}
            (\phi_\delta,A_\delta) = (e^{i\theta},\nabla\theta)
            \quad\text{for }|x|\geq4r_0.
      \end{align}

      It remains to show that the energy converges as \(\delta\downarrow0\).
      Since \(\phi^{(2)}\in H^1_{\loc}(\R^2)\),
      \(A^{(2)}\in L^2_{\loc}(\R^2)\), and
      \(\supp\varsigma\subset\bD_{4r_0}\),
      standard properties of mollification give
      \begin{align}
            \phi_\delta-\phi^{(2)}
            &\longrightarrow0
            &&\text{in }H^1(\R^2),\\
            A_\delta-A^{(2)}
            &\longrightarrow0
            &&\text{in }L^2(\R^2).
      \end{align}
      After passing to a subsequence, we may further assume that \(\phi_\delta\to\phi^{(2)}\) almost everywhere in \(\R^2\).
      We write
      \begin{align}
            A_\delta\phi_\delta - A^{(2)}\phi^{(2)}
            = (A_\delta-A^{(2)})\phi_\delta + A^{(2)}(\phi_\delta-\phi^{(2)}).
      \end{align}
      The first term on the right-hand side converges to zero in \(L^2(\R^2)\), since \(|\phi_\delta|\leq1\).
      The second term also converges to zero in \(L^2(\R^2)\) by the dominated convergence theorem, since
      \begin{align}
            |A^{(2)}(\phi_\delta-\phi^{(2)})|^2 \leq 4|A^{(2)}|^2
            \in L^1(\bD_{4r_0}),
      \end{align}
      and \(\phi_\delta=\phi^{(2)}\) outside \(\bD_{4r_0}\).
      By Step 2, we have \(D_{A^{(2)}}\phi^{(2)}\in L^2(\R^2)\).
      Hence
      \begin{align}
            D_{A_\delta}\phi_\delta
            \longrightarrow D_{A^{(2)}}\phi^{(2)}
            \qquad\text{in }L^2(\R^2).
      \end{align}
      A direct calculation gives
      \begin{align}
            \curl A_\delta
            = \curl A^{(2)}
            + \varsigma\big((\curl A^{(2)})*J_\delta - \curl A^{(2)}\big)
            + \nabla\varsigma \times (A^{(2)}*J_\delta-A^{(2)}).
      \end{align}
      Since \(\curl A^{(2)}\in L^2(\R^2)\) by Step 2, the first correction term converges to zero in \(L^2(\R^2)\) by the standard convergence property of mollification.
      The second correction term also converges to zero in \(L^2(\R^2)\), since \(\supp\nabla\varsigma\subset\bD_{4r_0}\), \(\nabla\varsigma\) is bounded, and \(A^{(2)}*J_\delta\to A^{(2)}\) in \(L^2(\bD_{5r_0})\).
      Thus
      \begin{align}
            \curl A_\delta \longrightarrow \curl A^{(2)}
            \qquad\text{in }L^2(\R^2).
      \end{align}
      Finally, since \(|\phi_\delta|,|\phi^{(2)}|\leq1\), \(\phi_\delta=\phi^{(2)}\) outside \(\bD_{4r_0}\), and \(\phi_\delta\to\phi^{(2)}\) almost everywhere, the dominated convergence theorem gives
      \begin{align}
            1 - |\phi_\delta|^2 \longrightarrow 1 - |\phi^{(2)}|^2
            \qquad\text{in }L^2(\R^2).
      \end{align}
      Combining the above \(L^2\) convergence results for \(D_{A_\delta}\phi_\delta\), \(\curl A_\delta\), and \(1-|\phi_\delta|^2\), we obtain
      \begin{align}
            E_\lambda(\phi_\delta,A_\delta)
            \longrightarrow E_\lambda(\phi^{(2)},A^{(2)})
            \qquad\text{as }\delta\downarrow0
      \end{align}
      along the chosen subsequence.

      By the energy convergence above, we may choose \(\delta\) sufficiently small along the chosen subsequence that
      \begin{align}
            E_\lambda(\phi_\delta,A_\delta)
            \leq E_\lambda(\phi^{(2)},A^{(2)})
            +\frac{\epsilon}{2}.
      \end{align}
      Set
      \begin{align}
            (\widehat\phi,\widehat A) := (\phi_\delta,A_\delta), \qquad
            R_1 := 4r_0.
      \end{align}
      By construction, \((\widehat\phi,\widehat A)\) is smooth and agrees with \((\phi^{(2)},A^{(2)})\) outside \(\bD_{4r_0}\).
      Hence
      \begin{align}
            \widehat\phi = e^{i\theta}, \qquad
            \widehat A = \nabla\theta
            \quad\text{for }|x|\geq R_1.
      \end{align}
      Finally, by gauge invariance and \eqref{eq:cut-interpolation-energy}, we obtain
      \begin{align}
            E_\lambda(\widehat\phi,\widehat A)
            &\leq E_\lambda(\phi^{(2)},A^{(2)}) + \frac{\epsilon}{2}\\
            &= E_\lambda(\phi^{(1)},A^{(1)}) + \frac{\epsilon}{2}\\
            &\leq E_\lambda(\phi,A) + \left(43+\frac{12}{\lambda}\right)\eta_0 + \frac{\epsilon}{2}\\
            &< E_\lambda(\phi,A) + \epsilon,
      \end{align}
      where the last inequality follows from \eqref{eq:eta0-choice}.

      The energy bound above and \(|\widehat\phi|\leq1\) imply that \((\widehat\phi,\widehat A)\in\cC\).
      Moreover, since \(\widehat\phi=e^{i\theta}\) for \(|x|\geq R_1\), the winding number of \(\widehat\phi/|\widehat\phi|\) on every circle of radius \(r>R_1\) is one.
      By Lemma~\ref{lem:circle}, we conclude that \(N(\widehat\phi,\widehat A)=1\).
      Hence
      \begin{align}
            (\widehat\phi,\widehat A) \in \cC^1.
      \end{align}
      This completes the proof.

\end{proof}

\begin{lemma}
      \label{lem:gen}
      Let \(\phi\in C^\infty(\R^2;\C)\) and \(A\in C^\infty(\R^2;\R^2)\) satisfy \(|\phi|\leq1\) and
      \begin{align}
            (\phi,A) = (e^{i\theta},\nabla\theta)
            \quad\text{for }|x|\geq R_0,
      \end{align}
      where \(\theta\) denotes the angular coordinate in polar coordinates.
      For every \(\epsilon>0\), there exists a real-analytic function \(\phi^*:\R^2\to\C\) such that, writing \(\rho^*:=|\phi^*|\), the following hold:
      \begin{enumerate}[label=\textup{(\alph*)},leftmargin=2.2em]
            \item The energy of \((\phi^*,A)\) satisfies
            \begin{align}
                  E_\lambda(\phi^*,A) \leq E_\lambda(\phi,A) + \epsilon.
            \end{align}

            \item The modulus \(\rho^*\) belongs to the class \(\cP\) defined in Definition~\ref{def:modulus-classes}.

            \item The pair \((\phi^*,A)\) belongs to \(\cC^1\).
      \end{enumerate}
\end{lemma}

\begin{proof}
      Let
      \begin{align}
            K_t(x) := \frac{1}{4\pi t}e^{-|x|^2/(4t)}
      \end{align}
      be the heat kernel.
      For \(0<t\leq1\) and \(\xi\in\C\), set
      \begin{align}
            \phi_t := K_t*\phi, \qquad
            G(x) := e^{-|x|^2}, \qquad
            \phi_{t,\xi} := \phi_t-\xi G.
      \end{align}
      We divide the proof into three steps.

      \medskip
      \noindent
      \textit{Step 1.}
      In this step, we show that, for a sufficiently small choice of \(t>0\), one can choose \(\xi\in\mathbb C\) sufficiently small (depending on \(t\)) so that
      \begin{align}
            E_\lambda(\phi_{t,\xi},A) \leq E_\lambda(\phi,A) + \epsilon.
            \label{eq:gen-energy}
      \end{align}
      Since
      \begin{align}
            \Delta\phi = -\frac{e^{i\theta}}{|x|^2}
            \quad\text{for }|x|\geq R_0,
      \end{align}
      and \(\nabla\Delta\phi=O(|x|^{-3})\) there, we have
      \begin{align}
            \Delta\phi\in H^1(\R^2).
      \end{align}
      Since \(\partial_s(K_s*\phi)=K_s*\Delta\phi\) for \(s>0\), integrating over \((0,t)\) gives
      \begin{align}
            \phi_t - \phi = \int_0^t K_s*\Delta\phi\,\dd s.
      \end{align}
      Taking the \(H^1\)-norm and using the contraction property of the heat semigroup on \(H^1(\R^2)\), we obtain
      \begin{align}
            \|\phi_t-\phi\|_{H^1}
            &\leq \int_0^t \|K_s*\Delta\phi\|_{H^1}\,\dd s\\
            &\leq t\|\Delta\phi\|_{H^1}.
      \end{align}
      In particular,
      \begin{align}
            \phi_t - \phi\longrightarrow0
            \qquad\text{in }H^1(\R^2) \quad\text{as }t\downarrow0.
      \end{align}
      Since \(A\) is bounded, we obtain
      \begin{align}
            D_A\phi_t\longrightarrow D_A\phi
            \qquad\text{in }L^2(\R^2).
      \end{align}
      Moreover, the positivity and normalization of the heat kernel imply \(|\phi_t|\leq1\).
      Hence
      \begin{align}
            \big||\phi_t|^2 - |\phi|^2\big| \leq 2|\phi_t - \phi|,
      \end{align}
      and therefore
      \begin{align}
            1 - |\phi_t|^2 \longrightarrow 1 - |\phi|^2
            \qquad\text{in }L^2(\R^2).
      \end{align}
      These convergences yield
      \begin{align}
            E_\lambda(\phi_t,A)
            \longrightarrow E_\lambda(\phi,A)
            \quad\text{as }t\downarrow0.
      \end{align}
      Since \(G\in H^1(\R^2)\) and \(A\) is bounded, we have, for each fixed \(t>0\),
      \begin{align}
            D_A(\phi_{t,\xi} - \phi_t) = -\xi D_AG
            \longrightarrow0
            \qquad\text{in }L^2(\R^2)
            \quad\text{as }\xi\to0.
      \end{align}
      Also, for \(|\xi|\leq1\), we have
      \begin{align}
            \big||\phi_{t,\xi}|^2 - |\phi_t|^2\big|
            \leq (2 + |\xi|)|\xi|G.
      \end{align}
      Consequently,
      \begin{align}
            E_\lambda(\phi_{t,\xi},A)
            \longrightarrow E_\lambda(\phi_t,A)
            \quad\text{as }\xi\to0.
      \end{align}
      Combining these convergence results, we first choose \(t>0\) sufficiently small and then \(\xi\in\C\) sufficiently small so that \eqref{eq:gen-energy} holds.

      \medskip
      \noindent
      \textit{Step 2.}
      In this step, we show that, for each fixed \(t\in(0,1]\), \(|\phi_{t,\xi}|<1\) on \(\R^2\) for all sufficiently small \(|\xi|\), and that
      \begin{align}
            \frac{\phi_{t,\xi}(x)}{e^{i\theta}} \longrightarrow 1
            \qquad\text{as }|x|\to\infty.
            \label{eq:gen-perturbed-phase-limit}
      \end{align}

      We first show that
      \begin{align}
            |\phi_t(x)| < 1
            \qquad\text{for every }x\in\R^2.
      \end{align}
      Fix \(x_0\in\R^2\), and write \(K(x):=K_t(x_0-x)\).
      Since \(\int_{\R^2}K(x)\,\dd x=1\), we have
      \begin{align}
            1 - |\phi_t(x_0)|^2
            = \int_{\R^2} K(x)(1-|\phi(x)|^2)\,\dd x+V,
      \end{align}
      where
      \begin{align}
            V:= \int_{\R^2} K(x)|\phi(x)|^2\,\dd x
            - \left|\int_{\R^2} K(x)\phi(x)\,\dd x\right|^2.
      \end{align}
      For every \(c\in\C\), we have
      \begin{align}
            \int_{\R^2}K(x)|\phi(x)-c|^2\,\dd x
            = V + |c-\phi_t(x_0)|^2.
      \end{align}
      Thus
      \begin{align}
            V = \min_{c\in\C} \int_{\R^2} K(x)|\phi(x)-c|^2\,\dd x > 0,
            \label{eq:gen-variance}
      \end{align}
      where the strict inequality follows from the fact that \(\phi\) is not constant in \(\R^2\) and \(K>0\).
      Together with \(|\phi|\leq1\), this gives \(|\phi_t(x_0)|<1\).
      Since \(x_0\) was arbitrary, the desired inequality follows.

      We next establish a lower bound for \(1-|\phi_t|^2\) at infinity.
      Increasing \(R_0\) if necessary, we may assume \(R_0\geq1\).
      Fix \(x_0\in\R^2\) with \(|x_0|\geq R_0+1\), let \(\theta_{x_0}\) denote the polar angle of \(x_0\), and set
      \begin{align}
            \tau_{x_0} := (-\sin\theta_{x_0},\cos\theta_{x_0}).
      \end{align}
      Define
      \begin{align}
            \psi(x) := \operatorname{Im} \big(e^{-i\theta_{x_0}}\phi(x)\big).
      \end{align}
      Since \(0<t\leq1\), for every \(x\in\mathbb D_{\sqrt t}(x_0)\), we have
      \begin{align}
            |x| \geq |x_0|-|x-x_0| > |x_0|-\sqrt t \geq R_0.
      \end{align}
      Thus \(\phi(x)=e^{i\theta}\) on \(\mathbb D_{\sqrt t}(x_0)\), and hence
      \begin{align}
            \psi(x) = \sin(\theta-\theta_{x_0})
            = \frac{x\cdot\tau_{x_0}}{|x|}
            \quad\text{for all }x \in \mathbb D_{\sqrt t}(x_0).
      \end{align}
      For every \(c\in\C\), we have
      \begin{align}
            |\phi(x)-c| \geq \left|\psi(x) - \operatorname{Im}(e^{-i\theta_{x_0}}c)\right|.
      \end{align}
      By \eqref{eq:gen-variance} with this \(x_0\), we obtain
      \begin{align}
            V \geq \min_{c\in\R} \int_{\mathbb D_{\sqrt t}(x_0)} K(x)(\psi(x)-c)^2\,\dd x.
      \end{align}
      Reflection across the line through \(0\) and \(x_0\) leaves the disk, the heat kernel \(K_t(x_0-x)\), and \(|x|\) invariant, while changing the sign of \(x\cdot\tau_{x_0}\).
      Consequently,
      \begin{align}
            \int_{\mathbb D_{\sqrt t}(x_0)} K(x)\psi(x)\,\dd x = 0.
      \end{align}
      Hence the minimum in the preceding inequality is attained at \(c=0\), and
      \begin{align}
            V \geq \int_{\mathbb D_{\sqrt t}(x_0)} K_t(x_0-x) \frac{(x\cdot\tau_{x_0})^2}{|x|^2}\,\dd x.
      \end{align}
      Making the change of variables \(x=x_0+\sqrt t\,y\), we find
      \begin{align}
            V 
            &\geq \int_{\bD_1} K_1(y) \frac{t(y\cdot\tau_{x_0})^2}{|x_0+\sqrt t\,y|^2}\,\dd y\\
            &\geq \frac{t}{(|x_0|+1)^2} \int_{\bD_1}K_1(y)(y\cdot\tau_{x_0})^2\,\dd y\\
            &\geq \frac{c_0t}{|x_0|^2},
      \end{align}
      where
      \begin{align}
            c_0 := \frac{1}{8}\int_{\bD_1} K_1(y)|y|^2\,\dd y > 0,
      \end{align}
      and the last inequality follows from \(|x_0|\geq1\).
      Since \(1-|\phi(x)|^2\geq0\), it follows that
      \begin{align}
            1 - |\phi_t(x_0)|^2 \geq \frac{c_0t}{|x_0|^2}.
      \end{align}
      Since \(x_0\) was arbitrary, we have proved
      \begin{align}
            1 - |\phi_t(x)|^2 \geq \frac{c_0t}{|x|^2}
            \qquad\text{for }|x|\geq R_0+1.
            \label{eq:gen-far-lower}
      \end{align}

      We next show the asymptotic behavior of \(\phi_t\).
      Fix \(x_0\in\R^2\) with \(|x_0|\geq2R_0+2\).
      We estimate the difference between \(\phi_t(x_0)\) and \(e^{i\theta_{x_0}}\).
      Using \(\int_{\R^2}K_t(w)\,\dd w=1\), we write
      \begin{align}
            \phi_t(x_0)-e^{i\theta_{x_0}}
            = \int_{\R^2}K_t(w) \bigl(\phi(x_0-w) - e^{i\theta_{x_0}}\bigr)\,\dd w.
      \end{align}
      We split the integral into two regions
      \begin{align}
            W_1 := \left\{w\in\R^2 \mid |w|<\frac{|x_0|}{2}\right\}, \qquad
            W_2 := \left\{w\in\R^2 \mid |w|>\frac{|x_0|}{2}\right\}.
      \end{align}
      On \(W_1\), we have \(x_0-w \in \bD_{|x_0|/2}(x_0)\).
      For \(x\in\bD_{|x_0|/2}(x_0)\), we have
      \begin{align}
            |x| \geq |x_0|-|x-x_0|
            \geq \frac{|x_0|}{2}
            \geq R_0 + 1.
      \end{align}
      Hence \(\phi(x)=e^{i\theta}\) on this disk.
      Moreover,
      \begin{align}
            |\nabla\phi(x)| = \frac{1}{|x|}
            \leq \frac{2}{|x_0|}.
      \end{align}
      Thus \(\phi\) is Lipschitz continuous on \(\bD_{|x_0|/2}(x_0)\) with Lipschitz constant at most \(2/|x_0|\).
      Since \(\phi(x_0)=e^{i\theta_{x_0}}\), it follows that
      \begin{align}
            |\phi(x_0-w)-e^{i\theta_{x_0}}|
            = |\phi(x_0-w)-\phi(x_0)|
            \leq \frac{2}{|x_0|}|w|
            \qquad\text{for all }w\in W_1.
      \end{align}
      On \(W_2\), we simply use \(|\phi|\leq1\) to obtain
      \begin{align}
            |\phi(x_0-w) - e^{i\theta_{x_0}}| \leq 2.
      \end{align}
      Combining these estimates, we get
      \begin{align}
            |\phi_t(x_0) - e^{i\theta_{x_0}}|
            &\leq \frac{2}{|x_0|} \int_{W_1}K_t(w)|w|\,\dd w + 2\int_{W_2}K_t(w)\,\dd w\\
            &\leq \frac{2}{|x_0|} \int_{\R^2}K_t(w)|w|\,\dd w + 2\int_{W_2}K_t(w)\,\dd w,
      \end{align}
      where we have used \(K_t\geq0\).
      By polar coordinates, we have
      \begin{align}
            \int_{\R^2} K_t(w)|w|\,\dd w
            &= \frac{1}{2t} \int_0^\infty r^2e^{-r^2/(4t)}\,\dd r
            = \sqrt{\pi t}, \\
            \int_{W_2} K_t(w)\,\dd w
            &= \frac{1}{2t} \int_{|x_0|/2}^\infty re^{-r^2/(4t)}\,\dd r
            = e^{-|x_0|^2/(16t)}.
      \end{align}
      Consequently,
      \begin{align}
            |\phi_t(x_0) - e^{i\theta_{x_0}}|
            \leq \frac{2\sqrt{\pi t}}{|x_0|} + 2e^{-|x_0|^2/(16t)}.
      \end{align}
      In particular,
      \begin{align}
            \frac{\phi_t(x)}{e^{i\theta}} \longrightarrow 1
            \qquad\text{as }|x|\to\infty.
            \label{eq:gen-phase-limit}
      \end{align}

      We now show that, for each fixed \(t\in(0,1]\), \(|\phi_{t,\xi}|<1\) on \(\R^2\) if \(|\xi|\) is sufficiently small.
      Since \(|\phi_t|<1\), continuity and compactness give
      \begin{align}
            m_t := \min_{|x|\leq R_0+1}(1-|\phi_t(x)|) > 0.
      \end{align}
      On the other hand, \eqref{eq:gen-far-lower} implies
      \begin{align}
            1 - |\phi_t(x)| \geq \frac{1}{2}(1-|\phi_t(x)|^2)
            \geq \frac{c_0t}{2|x|^2}
            \qquad\text{for }|x|\geq R_0+1.
      \end{align}
      Since
      \begin{align}
            G(x) = e^{-|x|^2}
            \leq \frac{e^{-1}}{|x|^2}
            \qquad\text{for }|x|\geq1,
      \end{align}
      choosing
      \begin{align}
            |\xi| < \min\left\{m_t,\frac{ec_0t}{2}\right\}
            \label{eq:gen-xi-bound}
      \end{align}
      ensures that
      \begin{align}
            |\xi|G(x)<1-|\phi_t(x)|
            \qquad\text{for every }x\in\R^2.
      \end{align}
      Consequently,
      \begin{align}
            |\phi_{t,\xi}(x)|<1
            \qquad\text{for every }x\in\R^2.
            \label{eq:gen-strict-bound}
      \end{align}
      Finally, \eqref{eq:gen-phase-limit} and \(G(x)\to0\) as \(|x|\to\infty\) imply \eqref{eq:gen-perturbed-phase-limit}.

      \medskip
      \noindent
      \textit{Step 3.}
      Choose \(t\in(0,1]\) sufficiently small as in Step 1, and fix it.
      Define
      \begin{align}
            \Xi_t := \frac{\phi_t}{G}:\R^2\to\C.
      \end{align}
      Since \(G>0\), the equation \(\phi_{t,\xi}(x)=0\) is equivalent to \(\Xi_t(x)=\xi\).
      Since \(\Xi_t\in C^\infty(\R^2;\C)\), Sard's theorem implies that the set of critical values of \(\Xi_t\) has Lebesgue measure zero.
      We may therefore choose a sufficiently small regular value \(\xi\) of \(\Xi_t\) so that \eqref{eq:gen-energy} and \eqref{eq:gen-xi-bound} hold.
      Set
      \begin{align}
            \phi^* := \phi_{t,\xi}, \qquad
            \rho^* := |\phi^*|.
      \end{align}
      Since \(\phi_t\) is the convolution of a bounded function with a Gaussian kernel, it is real-analytic.
      Since \(G\) is also real-analytic and \(\phi^* = \phi_t - \xi G\), the function \(\phi^*\) is real-analytic.
      
      Since \eqref{eq:gen-phase-limit} holds, we have \(|\phi_t(x)|\geq1/2\) for sufficiently large \(|x|\).
      Consequently,
      \begin{align}
            |\Xi_t(x)| = \frac{|\phi_t(x)|}{G(x)}
            \geq \frac{1}{2}e^{|x|^2}
            \longrightarrow \infty
            \qquad\text{as }|x|\to\infty.
      \end{align}
      It follows that \(\Xi_t^{-1}(\xi)\) is bounded.
      Since this preimage is closed, it is compact.
      Moreover, since \(\xi\) is a regular value, the inverse function theorem implies that every point of \(\Xi_t^{-1}(\xi)\) is isolated.
      Therefore \(\Xi_t^{-1}(\xi)\) is finite, and hence \(Z_{\rho^*}\) is finite.

      By \eqref{eq:gen-perturbed-phase-limit}, the winding number of \(\phi^*/|\phi^*|\) on every sufficiently large circle is one.
      Since \((\phi^*,A)\in\cC\), Lemma~\ref{lem:circle} gives \(N(\phi^*,A)=1\).
      Thus \((\phi^*,A)\in\cC^1\).
      In particular, \(Z_{\rho^*}\) is nonempty.

      Since \(0\leq\rho^*<1\) by \eqref{eq:gen-strict-bound} in Step 2, it remains to verify \textup{(H1)} and \textup{(H2)}.
      We first verify \textup{(H1)}.
      Since
      \begin{align}
            \|\nabla\phi_t\|_{L^\infty}
            \leq
            \|\nabla K_t\|_{L^1}\|\phi\|_{L^\infty}
            <\infty,
      \end{align}
      and \(\nabla G\) is bounded, \(\nabla\phi^*\) is bounded.
      Thus \(\rho^*\) is Lipschitz continuous.
      Moreover, \eqref{eq:gen-perturbed-phase-limit} gives
      \begin{align}
            \rho^*(x)\longrightarrow1
            \qquad\text{as }|x|\to\infty.
      \end{align}
      By the identity in Lemma~\ref{lem:weak}, we have
      \begin{align}
            |\nabla\rho^*| \leq |D_A\phi^*|
            \qquad\text{a.e. in }\R^2.
      \end{align}
      Hence, by \eqref{eq:gen-energy},
      \begin{align}
            \int_{\R^2} \bigl[|\nabla\rho^*|^2 + (1-(\rho^*)^2)^2\bigr]\,\dd x
            < \infty.
      \end{align}
      Together with the properties established above, this verifies \textup{(H1)}.

      We next verify \textup{(H2)}.
      Set
      \begin{align}
            f := (\rho^*)^2 = |\phi^*|^2.
      \end{align}
      Since \(\phi^*\) is real-analytic, so is \(f\).
      Moreover, \(f\) is nonconstant because \(\rho^*<1\) everywhere and \(\rho^*\to1\) at infinity.
      Hence there exists \(j\in\{1,2\}\) such that \(\partial_j f\) is a nontrivial real-analytic function.
      Since the zero set of a nontrivial real-analytic function has Lebesgue measure zero, we obtain
      \begin{align}
            |\{x\in\R^2 \mid \nabla f(x)=0\}| = 0.
      \end{align}
      On \(\{\rho^*>0\}\), we have
      \begin{align}
            \nabla f = 2\rho^*\nabla\rho^*.
      \end{align}
      Therefore
      \begin{align}
            \left|\{x\in\R^2 \mid \rho^*(x)>0,\,\nabla\rho^*(x)=0\}\right| = 0.
      \end{align}
      Thus \textup{(H2)} holds, and consequently \(\rho^*\in\cP\).

      This completes the proof.
\end{proof}

\section{Proof of the main theorem}
\label{sec:minimizers}
In this section, we prove that \(E_\lambda\) attains its minimum over \(\widetilde{\cC}^{\,1}\), and that every minimizer is obtained from \(V_\lambda\) by a translation and a gauge transformation.

Let \((\phi,A)\in\widetilde{\cC}^{\,1}\) be a minimizer of \(E_\lambda\).
Since admissible compactly supported perturbations preserve the degree, the first variation of \(E_\lambda\) gives the Euler--Lagrange equations
\begin{equation}
      \begin{cases}
            -D_A D_A\phi = \dfrac{\lambda}{2}(1-|\phi|^2)\phi,\\[2mm]
            \nabla^\perp B = -\Imm(\bar\phi D_A\phi),
      \end{cases}
      \label{eq:EL}
\end{equation}
in the distributional sense.

The following regularity and decay properties of nontrivial finite-energy solutions to \eqref{eq:EL} follow from the results of Jaffe and Taubes \cite[Chapter III, Theorems 1.3, 1.4, and 1.6]{JT}.
\begin{enumerate}[label=\textup{(R\arabic*)},leftmargin=3em]
      \item There exists a real-valued function \(\chi\in H^1_{\loc}(\R^2)\) such that the gauge transformation \eqref{eq:gauge} gives
      \begin{align}
            e^{i\chi}\phi\in C^\infty(\R^2;\C), \qquad
            A+\nabla\chi\in C^\infty(\R^2;\R^2).
      \end{align}
      Moreover, locally, both fields can be made real-analytic by a (possibly different) gauge transformation.
      In particular, the gauge-invariant function \(|\phi|^2\) is real-analytic on \(\R^2\).

      \item We have
      \begin{align}
            |\phi(x)| < 1 \qquad\text{for every }x\in\R^2,
      \end{align}
      and
      \begin{align}
            |\phi(x)|\longrightarrow1, \qquad
            |D_A\phi(x)|\longrightarrow0
            \qquad\text{as }|x|\to\infty.
      \end{align}
      In particular, \(D_A\phi\in L^\infty(\R^2;\C^2)\).
\end{enumerate}

\begin{remark}
      To justify the application of the above results, we note that Jaffe and Taubes \cite[Chapter II, Section 1]{JT} impose the local regularity condition
      \begin{align}
            \phi \in H^1_{\loc}(\R^2;\C), \qquad
            A \in H^1_{\loc}(\R^2;\R^2).
      \end{align}
      Our definition only requires \(A\in L^2_{\loc}(\R^2;\R^2)\).
      Nevertheless, for every configuration \((\phi,A)\in\widetilde{\cC}\), there exists a gauge function \(\chi\in H^1_{\loc}(\R^2;\R)\) such that the gauge-transformed fields satisfy their local regularity condition.
      Indeed, since \(B=\curl A\in L^2(\R^2)\), we can find \(u\in H^2_{\loc}(\R^2;\R)\) satisfying \(\Delta u = B\).
      Set \(\widetilde A = \nabla^\perp u\).
      Since \(\curl(\widetilde A - A)=0\) and \(\R^2\) is simply connected, there exists \(\chi\in H^1_{\loc}(\R^2;\R)\) such that
      \begin{align}
            \nabla\chi = \widetilde A - A.
      \end{align}
      Thus, the gauge-transformed fields
      \begin{align}
            \phi' = e^{i\chi}\phi, \qquad
            A' = A + \nabla\chi = \widetilde A
      \end{align}
      satisfy \(A'\in H^1_{\loc}(\R^2;\R^2)\).
      Moreover, by gauge covariance,
      \begin{align}
            \nabla\phi'
            =e^{i\chi}D_A\phi+iA'\phi'
            \in L^2_{\loc}(\R^2;\C^2),
      \end{align}
      where we have used the Sobolev embedding \(H^1_{\loc}(\R^2)\hookrightarrow L^4_{\loc}(\R^2)\) and the identity \(|\phi'|=|\phi|\).
      Hence \(\phi'\in H^1_{\loc}(\R^2;\C)\).
\end{remark}

For the remainder of this section, we apply a gauge transformation as in \eqref{eq:gauge} so that \(\phi\in C^\infty(\R^2;\C)\) and \(A\in C^\infty(\R^2;\R^2)\), and continue to use the same notation for the transformed fields.
We write \(\rho:=|\phi|\).
By \textup{(R1)}, \(\rho^2\) is real-analytic on \(\R^2\), while \textup{(R2)} gives \(\rho(x)\to1\) as \(|x|\to\infty\).
We first show that the zero set \(Z_\rho := \{x\in\R^2\mid\rho(x)=0\}\) is finite.

\begin{lemma}\label{lem:finite-zeros}
      The zero set \(Z_\rho\) is finite.
\end{lemma}
\begin{proof}
      Since \(\rho(x)\to1\) as \(|x|\to\infty\), the set \(Z_\rho\) is compact.
      Moreover, since \(\rho^2\) is a nontrivial real-analytic function on \(\R^2\), its zero set \(Z_\rho\) is semianalytic and has empty interior.
      Suppose, for contradiction, that \(Z_\rho\) is infinite.
      By the triangulation theorem for compact semianalytic sets \cite[Theorem 1]{Lo}, there exist a finite simplicial complex \(K\) and a homeomorphism \(h:|K|\to Z_\rho\), where \(|K|\) denotes the geometric realization of \(K\).
      Since \(Z_\rho\) has empty interior, \(K\) contains no simplices of dimension greater than one; moreover, since \(Z_\rho\) is infinite, \(K\) contains at least one \(1\)-simplex.
      By the local structure theorem for real-analytic plane curves \cite[Lemma A.1]{GH}, for every non-isolated point \(p\in Z_\rho\), there exists a neighborhood \(U\) of \(p\) such that \(Z_\rho\cap U\) is a finite union of real-analytic branches through \(p\).
      Consequently, every vertex of \(K\) incident to a \(1\)-simplex has valence at least two.
      Since \(K\) is finite and contains at least one \(1\)-simplex, its one-dimensional part contains a cycle.
      The image of this cycle under \(h\) is a simple closed curve \(\Gamma\subset Z_\rho\).

      Let \(\Omega\) denote the bounded component of \(\R^2\setminus\Gamma\).
      Since \(\partial\Omega=\Gamma\subset Z_\rho\), we have \(\phi=0\) on \(\partial\Omega\).
      Define
      \begin{align}
            \widetilde\phi := (1 - 2\,\mathbf 1_\Omega)\phi.
      \end{align}
      Since \(\phi\) is smooth and vanishes on \(\partial\Omega\), the function \(\widetilde\phi\) is locally Lipschitz.
      Moreover, its weak covariant derivative is given by
      \begin{align}
            D_A\widetilde\phi = (1 - 2\,\mathbf 1_\Omega)D_A\phi
            \quad\text{a.e. in }\R^2.
      \end{align}
      Consequently,
      \begin{align}
            |\widetilde\phi| = |\phi|, \qquad
            |D_A\widetilde\phi| = |D_A\phi|
            \quad\text{a.e. in }\R^2.
      \end{align}
      Since \(|\widetilde\phi| = |\phi| = \rho < 1\) by (R2), the local Lipschitz continuity of \(\widetilde\phi\) and the preceding derivative identity show that \((\widetilde\phi,A)\in\cC\).
      Moreover, by the definition of \(N\) in \eqref{eq:degree}, we obtain
      \begin{align}
            N(\widetilde\phi,A) = N(\phi,A) = 1.
      \end{align}
      Thus \((\widetilde\phi,A)\in\cC^1\).
      The energy densities of the two configurations also agree almost everywhere, and hence
      \begin{align}
            E_\lambda(\widetilde\phi,A) = E_\lambda(\phi,A).
      \end{align}
      Since \((\phi,A)\) minimizes \(E_\lambda\) over \(\widetilde{\cC}^{\,1}\) and \((\widetilde\phi,A)\in\widetilde{\cC}^{\,1}\) has the same energy, \((\widetilde\phi,A)\) is also a minimizer of \(E_\lambda\) over \(\widetilde{\cC}^{\,1}\).

      Both \(\phi\) and \(\widetilde\phi\) therefore satisfy the first equation in \eqref{eq:EL}.
      Since \(|\widetilde\phi|=|\phi|=\rho\), their difference \(w:=\widetilde\phi-\phi\) satisfies
      \begin{align}
            -D_A D_A w = \frac{\lambda}{2}(1-\rho^2)w
            \qquad\text{in }\mathcal D'(\R^2).
      \end{align}
      Since \(A\) and \(\rho^2\) are smooth, standard elliptic regularity gives \(w\in C^\infty(\R^2;\C)\).
      Moreover, by construction,
      \begin{align}
            w = 0 \qquad\text{in }\R^2\setminus\overline\Omega.
      \end{align}
      The unique continuation theorem \cite{Ar} implies that
      \begin{align}
            w\equiv0 \qquad\text{in }\R^2.
      \end{align}
      In particular, since \(w\equiv0\) and \(\widetilde\phi=-\phi\) in \(\Omega\), we have \(\rho^2=0\) on \(\Omega\).
      The identity theorem for real-analytic functions then gives \(\rho^2\equiv0\) on \(\R^2\), contradicting \(\rho(x)\to1\) as \(|x|\to\infty\).
      Therefore, \(Z_\rho\) is finite.
\end{proof}

We are now ready to prove Theorem \ref{thm:mainresult}.
\begin{proof}[Proof of Theorem \ref{thm:mainresult}]
      We divide the proof into four steps.

      \medskip
      \noindent
      \textit{Step 1.}
      In this step, we establish the existence of a global minimizer and determine the minimum energy.

      Let \((\phi,A)\in\cC^1\) and \(\varepsilon>0\).
      By Lemma~\ref{lem:cut}, there exist \((\widehat\phi,\widehat A)\in\cC^1\), with
      \begin{align}
            \widehat\phi\in C^\infty(\R^2;\C), \qquad
            \widehat A\in C^\infty(\R^2;\R^2),
      \end{align}
      and \(R_1<\infty\) such that
      \begin{align}
            |\widehat\phi| &\leq 1,\\
            (\widehat\phi,\widehat A) &= (e^{i\theta},\nabla\theta)
            \quad\text{for }|x|\geq R_1,
      \end{align}
      and
      \begin{align}
            E_\lambda(\widehat\phi,\widehat A) \leq E_\lambda(\phi,A) + \frac{\varepsilon}{2}.
      \end{align}
      Applying Lemma~\ref{lem:gen} to this configuration, we obtain a real-analytic function \(\phi^*\) such that, with \(\rho^*:=|\phi^*|\),
      \begin{align}
            \rho^*\in\cP,\qquad
            (\phi^*,\widehat A)\in\cC^1,
      \end{align}
      and
      \begin{align}
            E_\lambda(\phi^*,\widehat A)
            \leq E_\lambda(\widehat\phi,\widehat A)
            +\frac{\varepsilon}{2}.
      \end{align}
      Applying Corollary~\ref{cor:mps} to \((\phi^*,\widehat A)\), we obtain
      \begin{align}
            E_\lambda(\phi^*,\widehat A)
            \geq \erad(\lambda).
      \end{align}
      Combining these estimates, we obtain
      \begin{align}
            E_\lambda(\phi,A)+\varepsilon
            \geq \erad(\lambda).
      \end{align}
      Letting \(\varepsilon\downarrow0\), we conclude that
      \begin{align}
            E_\lambda(\phi,A)\geq\erad(\lambda)
            \qquad\text{for every }(\phi,A)\in\cC^1.
      \end{align}
      By Proposition~\ref{prop:trunc}, the infima over \(\cC^1\) and \(\widetilde{\cC}^{\,1}\) coincide.
      On the other hand, Proposition~\ref{prop:rad} gives
      \begin{align}
            V_\lambda\in\cR\subset\cC^1, \qquad
            E_\lambda(V_\lambda) = \erad(\lambda).
      \end{align}
      Consequently,
      \begin{align}
            \inf_{(\phi,A)\in\widetilde{\cC}^{\,1}} E_\lambda(\phi,A)
            = \erad(\lambda)
            = E_\lambda(V_\lambda).
            \label{eq:final-minimum}
      \end{align}
      In particular, \(V_\lambda\) is a global minimizer over \(\widetilde{\cC}^{\,1}\).

      \medskip
      \noindent
      \textit{Step 2.}
      In this step, we show that the modulus of a minimizer coincides with that of a translate of \(V_\lambda\).

      Let \((\phi,A)\in\widetilde{\cC}^{\,1}\) be a minimizer.
      By Proposition~\ref{prop:trunc}, we have \((\phi,A)\in\cC^1\).
      By \textup{(R1)}, after applying a gauge transformation \eqref{eq:gauge} with some \(\chi_0\in H^1_{\loc}(\R^2;\R)\), we may assume that
      \begin{align}
            \phi\in C^\infty(\R^2;\C), \qquad
            A\in C^\infty(\R^2;\R^2).
      \end{align}
      Set \(\rho:=|\phi|\).
      By Lemma~\ref{lem:finite-zeros}, \(Z_\rho\) is finite.
      We first verify that \(\rho\in\cP\).
      By the diamagnetic inequality \eqref{eq:diamagnetic} and \textup{(R2)}, we have
      \begin{align}
            |\nabla\rho|\leq |D_A\phi|\in L^\infty(\R^2).
      \end{align}
      Hence \(\rho\) is Lipschitz continuous.
      Moreover,
      \begin{align}
            \int_{\R^2}|\nabla\rho|^2\dd x
            \leq \int_{\R^2}|D_A\phi|^2\dd x
            < \infty,
      \end{align}
      while
      \begin{align}
            \int_{\R^2}(1-\rho^2)^2\dd x<\infty
      \end{align}
      follows from the finite-energy condition.
      By \textup{(R2)}, we also have
      \begin{align}
            0 \leq \rho(x) < 1,\qquad
            \rho(x) \longrightarrow 1
            \quad\text{as }|x|\to\infty.
      \end{align}
      Furthermore, \(Z_\rho\) is nonempty, since the sum of the local degrees equals \(N(\phi,A)=1\), by \eqref{eq:sum-local-degrees}.
      It remains to verify \textup{(H2)}.
      Since \(f:=\rho^2\) is nonconstant and real-analytic by \textup{(R1)}, there exists \(i\in\{1,2\}\) such that \(\partial_i f\) is a nontrivial real-analytic function.
      Since \(\partial_i f=2\rho\,\partial_i\rho\), the set \(\{\rho>0,\ \nabla\rho=0\}\) is contained in the zero set of the nontrivial real-analytic function \(\partial_i f\), which has measure zero.
      Thus \textup{(H2)} holds, and hence \(\rho\in\cP\).

      Let \(c^\#\in\cR\) be the axisymmetric configuration associated with \(\rho\) in Lemma \ref{lem:radial}(d).
      By Corollary~\ref{cor:mps}, we have
      \begin{align}
            E_\lambda(\phi,A)
            \geq E_\lambda(c^\#) + \delta_{\mathrm{Dir}}-\delta_{\mathrm{iso}} + \delta_{\mathrm{mag}}
            \geq \erad(\lambda).
      \end{align}
      Since \((\phi,A)\) is a minimizer, we have \(E_\lambda(\phi,A)=\erad(\lambda)\).
      Moreover, \(c^\#\in\cR\) implies \(E_\lambda(c^\#)\geq\erad(\lambda)\).
      Together with \eqref{eq:main-correction-nonnegative} in Theorem~\ref{thm:main-ineq}, the preceding inequalities force
      \begin{equation}
            \begin{aligned}
                  E_\lambda(c^\#) &= \erad(\lambda),\\
                  \delta_{\mathrm{Dir}} - \delta_{\mathrm{iso}} &= 0, \qquad
                  \delta_{\mathrm{mag}} = 0.
            \end{aligned}
            \label{eq:final-equality}
      \end{equation}
      By the equality characterization in Theorem~\ref{thm:main-ineq}, there exists \(z\in\R^2\) such that
      \begin{align}
            \rho(x) = F(|x-z|)
            \qquad\text{for every }x\in\R^2.
      \end{align}
      Since \(F\) is strictly increasing and \(F(0)=0\) by Lemma~\ref{lem:profile}(b), we have
      \begin{align}
            Z_\rho = \{z\}.
      \end{align}
      Let \(d_z\) denote the local degree of \(\phi/|\phi|\) around \(z\).
      Then identity \eqref{eq:sum-local-degrees} gives
      \begin{align}
            d_z=1.
            \label{eq:final-local-degree}
      \end{align}
      We next show that \(c^\#\) coincides with the axisymmetric vortex \(V_\lambda\).
      By Lemma~\ref{lem:radial}(d), we have
      \begin{align}
            c^\# = \left(F(r)e^{i\theta}, (1-W_0(r))\nabla\theta\right)\in\cR.
      \end{align}
      As in the proof of Proposition~\ref{prop:rad}, we have
      \begin{align}
            (F,1-W_0)\in\mathcal F\times\mathcal A.
      \end{align}
      Moreover, by \eqref{eq:radenergy} with \(n=1\), \eqref{eq:final-equality}, \eqref{eq:final-minimum}, and \eqref{eq:radminimum}, we have
      \begin{align}
            \mathcal E_{\lambda,1}(F,1-W_0)
            = E_\lambda(c^\#)
            = \erad(\lambda)
            = E_\lambda(V_\lambda)
            = \mathcal E_{\lambda,1}(f_\lambda,a_\lambda)
            = \min_{(f,a)\in\mathcal F\times\mathcal A} \mathcal E_{\lambda,1}(f,a).
      \end{align}
      Thus \((F,1-W_0)\) is a minimizer of \(\mathcal E_{\lambda,1}\).
      The first variation of \(\mathcal E_{\lambda,1}\) gives \eqref{eq:radEL} in the weak sense.
      The boundary conditions \eqref{eq:radBC} follow from Lemmas~\ref{lem:profile}(b) and \ref{lem:radial}(b).
      Standard regularity theory for ODEs implies that
      \begin{align}
            F,\,1-W_0\in C^2((0,\infty)).
      \end{align}
      By the uniqueness in Theorem~\ref{thm:Mu}, we obtain
      \begin{align}
            F = f_\lambda, \qquad
            1-W_0 = a_\lambda.
      \end{align}
      Consequently,
      \begin{align}
            c^\# = V_\lambda.
            \label{eq:final-comparison-vortex}
      \end{align}

      \medskip
      \noindent
      \textit{Step 3.}
      We now determine the magnetic field and the current of the original minimizer.
      We use the notation introduced in Sections 5--7, with the calibrated distance taken with respect to the zero \(z\).

      Set
      \begin{align}
            r_z := |x-z|, \qquad
            \theta_z := \arg(x-z), \qquad
            e_{\theta_z} := (-\sin\theta_z,\cos\theta_z).
      \end{align}
      In particular,
      \begin{align}
            \nabla\theta_z=\frac{1}{r_z}e_{\theta_z}.
      \end{align}
      Recall that \(s=F^{-1}\circ\rho\) and \(\nu=\kappa\circ s\).
      Since \(\rho(x)=F(|x-z|)\), we have
      \begin{align}
            s(x) = r_z, \qquad
            \nu(x) = \kappa(r_z).
      \end{align}
      For every \(\omega\in S^1\) and \(p\geq0\), the definition \eqref{eq:cal-m} and the monotonicity of \(\kappa\) established in Lemma~\ref{lem:weights}(b) give
      \begin{align}
            m(\omega, p)
            = \inf_{t\in\R} \kappa\left(\sqrt{p^2+t^2}\right)
            = \kappa(p).
      \end{align}
      Consequently, \eqref{eq:cal-Lambda} gives
      \begin{align}
            \Lambda_\omega(p) = H(p).
      \end{align}
      By the definition of the calibrated distance \eqref{eq:cal-d} and the monotonicity of \(H\) from Lemma \ref{lem:weights}(b), we obtain
      \begin{align}
            \mathsf d(x) &= \sup_{\omega\in S^1} H\bigl(((x-z)\cdot\omega)_+\bigr)\\
            &= H(|x-z|).
      \end{align}
      Hence, by \eqref{eq:main-test-function},
      \begin{align}
            \widehat\tau(x) = r_z,\qquad
            \widehat u(x) = B_0(r_z).
      \end{align}
      By Step~5 of the proof of Theorem~\ref{thm:main-ineq}, there exists a sequence \((v_n)\subset\mathcal V_\rho\) such that, as \(n\to\infty\),
      \begin{align}
            \|v_n - \widehat u\|_\rho\longrightarrow0, \qquad
            v_n(z)\longrightarrow B_0(0).
            \label{eq:final-test-sequence}
      \end{align}
      We first compute the norm of \(\widehat u\).
      Since \(\rho(x)=F(r_z)\) and \(\nabla \widehat u=B_0'(r_z)(x-z)/r_z\), polar integration centered at \(z\) gives
      \begin{align}
            \frac{1}{2} \|\widehat u\|_\rho^2
            &= \pi\int_0^\infty \left(B_0(t)^2 + \frac{B_0'(t)^2}{F(t)^2}\right)t\,\dd t\\
            &= \pi\int_0^\infty \left(B_0(t)^2 + \frac{F(t)^2W_0(t)^2}{t^2}\right)t\,\dd t\\
            &=\pi B_0(0),
            \label{eq:final-u-norm}
      \end{align}
      where we used \eqref{eq:radial-WB} and \eqref{eq:radial-I}.
      By the definition of \(M(\rho;z)\), together with \eqref{eq:final-test-sequence} and \eqref{eq:final-u-norm}, we obtain
      \begin{align}
            M(\rho;z)
            &\geq \lim_{n\to\infty} \left(2\pi v_n(z) - \frac{1}{2}\|v_n\|_\rho^2\right)\\
            &= 2\pi B_0(0) - \pi B_0(0)\\
            &= \pi B_0(0).
            \label{eq:final-M-lower}
      \end{align}
      On the other hand, since \(\rho(x)=F(|x-z|)\) and \(E_\lambda(\phi,A)=E_\lambda(c^\#)\), Lemmas~\ref{lem:weak} and \ref{lem:radial}(d) give
      \begin{align}
            \frac{1}{2}\int_{\R^2} \left(\rho^2|X|^2 + B^2\right)\dd x
            = \pi B_0(0),
            \label{eq:final-mag-energy}
      \end{align}
      where
      \begin{align}
            B := \curl A, \qquad
            X := \frac{\operatorname{Im}(\overline\phi D_A\phi)}
            {\rho^2}
            \quad\text{on }\{\rho>0\}.
      \end{align}
      Combining \eqref{eq:final-M-lower}, \eqref{eq:final-mag-energy}, and the lower bound in Lemma~\ref{lem:weak}, we conclude that
      \begin{align}
            \frac{1}{2} \int_{\R^2} \left(\rho^2|X|^2 + B^2\right)\dd x
            = M(\rho;z)
            = \pi B_0(0).
            \label{eq:final-M-equality}
      \end{align}
      We now use this equality to determine \(B\) and \(X\).
      For every \(v\in\mathcal V_\rho\), the identity \eqref{eq:stokes} in Lemma~\ref{lem:weak} gives
      \begin{align}
            \frac{1}{2} \int_{\R^2} \left(\rho^2|X|^2 + B^2\right)\dd x - J_z(v)
            = \frac{1}{2} \int_{\R^2}(B-v)^2\dd x
            + \frac{1}{2} \int_{\R^2} \left|\rho X + \rho^{-1}\nabla^\perp v\right|^2\dd x.
      \end{align}
      Applying this identity to \(v_n\), we obtain
      \begin{align}
            &\int_{\R^2}(B-v_n)^2\dd x
            +\int_{\R^2} \left|\rho X + \rho^{-1}\nabla^\perp v_n\right|^2\dd x\\
            &\qquad= 2\left(\frac{1}{2} \int_{\R^2} (\rho^2|X|^2 + B^2)\dd x - J_z(v_n)\right)
            \longrightarrow0,
      \end{align}
      where we used \eqref{eq:final-test-sequence}, \eqref{eq:final-u-norm}, and \eqref{eq:final-M-equality}.

      Since \(v_n\to\widehat u\) in the norm \(\|\cdot\|_\rho\), we have
      \begin{align}
            v_n \longrightarrow \widehat u
            \quad\text{in }L^2(\R^2), \qquad
            \rho^{-1}\nabla v_n \longrightarrow \rho^{-1}\nabla\widehat u
            \quad\text{in }L^2(\R^2).
      \end{align}
      Passing to the limit, we obtain
      \begin{align}
            B = \widehat u, \qquad
            \rho X = -\rho^{-1}\nabla^\perp\widehat u
            \quad\text{a.e. in }\R^2.
      \end{align}
      In particular, on \(\{\rho>0\}\),
      \begin{align}
            X &= -\rho^{-2}\nabla^\perp\widehat u\\
            &= -\frac{B_0'(r_z)}{F(r_z)^2}e_{\theta_z}\\
            &= \frac{W_0(r_z)}{r_z}e_{\theta_z}\\
            &= W_0(r_z)\nabla\theta_z,
            \label{eq:final-current}
      \end{align}
      where we used \(B_0'=-F^2W_0/r\) from \eqref{eq:radial-WB}.

      \medskip
      \noindent
      \textit{Step 4.}
      We finally show that \((\phi,A)\) is gauge equivalent to the translated axisymmetric vortex.

      On \(\R^2\setminus\{z\}\), define
      \begin{align}
            g(x) := e^{-i\theta_z}\frac{\phi(x)}{\rho(x)}.
      \end{align}
      Then \(g\) is smooth and takes values in \(\{w\in\C\mid|w|=1\}\).
      By \eqref{eq:final-local-degree}, \(g\) has degree zero around \(z\).
      Hence, by the standard lifting criterion for the covering map \(t\mapsto e^{it}\), there exists a global smooth lift
      \begin{align}
            \chi\in C^\infty(\mathbb R^2\setminus\{z\};\mathbb R)
      \end{align}
      such that
      \begin{align}
            g = e^{i\chi}.
      \end{align}
      Consequently,
      \begin{align}
            \phi(x) = e^{i\chi(x)}F(r_z)e^{i\theta_z}.
            \label{eq:final-phase}
      \end{align}
      By the definition of \(X\) and \eqref{eq:final-phase}, we have
      \begin{align}
            X = \nabla\theta_z + \nabla\chi-A
            \quad\text{on }\R^2\setminus\{z\}.
      \end{align}
      Combining this with \eqref{eq:final-current}, we obtain
      \begin{align}
            A = (1-W_0(r_z))\nabla\theta_z + \nabla\chi
            \quad\text{on }\R^2\setminus\{z\}.
            \label{eq:final-potential}
      \end{align}
      It remains to verify that \(\chi\) extends across \(z\) as an \(H^1_{\loc}\) function.
      By Lemma~\ref{lem:radial}(b), we have
      \begin{align}
            |(1-W_0(r_z))\nabla\theta_z|
            = \frac{1-W_0(r_z)}{r_z}
            \leq \frac{1}{2} B_0(0)r_z
            \quad\text{on }\R^2\setminus\{z\}.
      \end{align}
      Since \(A\) is smooth, \eqref{eq:final-potential} and this estimate imply that \(\nabla\chi\) is bounded near \(z\).
      This bound implies that \(\chi\) admits a Lipschitz continuous extension to \(z\).
      Identifying \(\chi\) with this extension, we have
      \begin{align}
            \chi\in H^1_{\loc}(\R^2;\R).
      \end{align}
      Combining \eqref{eq:final-phase}, \eqref{eq:final-potential}, and \eqref{eq:final-comparison-vortex}, we obtain
      \begin{align}
            \phi(x) &= e^{i\chi(x)}\phi_\lambda(x-z),\\
            A(x) &= A_\lambda(x-z) + \nabla\chi(x),
      \end{align}
      for a.e. \(x\in\R^2\).
      Recall that the smooth representative was obtained from the original minimizer by a gauge transformation with gauge function \(\chi_0\in H^1_{\loc}(\R^2;\R)\).
      Since \(\chi\in H^1_{\loc}(\R^2;\R)\), we have \(\chi-\chi_0 \in H^1_{\loc}(\R^2;\R)\).
      Thus the original minimizer is a gauge transform of the translate of \(V_\lambda\) centered at \(z\), with gauge function \(\chi-\chi_0\).

      Conversely, suppose that a configuration \((\phi,A)\in\widetilde{\cC}^{\,1}\) has the form
      \begin{align}
            \phi(x) = e^{i\chi(x)}\phi_\lambda(x-z), \qquad
            A(x) = A_\lambda(x-z)+\nabla\chi(x)
      \end{align}
      for some \(z\in\R^2\) and \(\chi\in H^1_{\loc}(\R^2;\R)\).
      By gauge invariance and translation invariance,
      \begin{align}
            E_\lambda(\phi,A) = E_\lambda(V_\lambda)
            = \erad(\lambda).
      \end{align}
      Hence \((\phi,A)\) is a minimizer.

      This completes the proof.
\end{proof}

\section*{Acknowledgments}
\noindent
The author would like to thank Norihisa Ikoma for his helpful advice on mathematical writing.
This work was supported by JST SPRING, Japan Grant Number JPMJSP2123.

\section*{AI assistance}
The main results of this paper were initially obtained by Claude Fable 5.2.
The author subsequently verified all mathematical arguments and claims, simplified the proofs, and rewrote the entire manuscript.
ChatGPT was used to assist with English-language editing and stylistic improvements.
The author takes full responsibility for the mathematical correctness and all other aspects of this paper.


\begin{thebibliography}{CEFT}
\bibitem[Ab]{Ab} A. A. Abrikosov, The magnetic properties of superconducting alloys, \emph{J. Phys. Chem. Solids} {\bf 2} (1957), no.~3, 199--208.
\bibitem[ABG]{ABG} S. Alama, L. Bronsard and T. Giorgi, Uniqueness of symmetric vortex solutions in the Ginzburg-Landau model of superconductivity, \emph{J. Funct. Anal.} {\bf 167} (1999), no.~2, 399--424.
\bibitem[AFP]{AFP} L. Ambrosio, N. Fusco, D. Pallara, \emph{Functions of Bounded Variation and Free Discontinuity Problems}, Oxford, Clarendon Press, 2000.
\bibitem[Ar]{Ar} N. Aronszajn, A unique continuation theorem for solutions of elliptic partial differential equations or inequalities of second order, \emph{J. Math. Pures Appl.} (9) {\bf 36} (1957), 235--249.
\bibitem[BC]{BC} M.~S. Berger and Y.-Y. Chen, Symmetric vortices for the Ginzburg-Landau equations of superconductivity and the nonlinear desingularization phenomenon, \emph{J. Funct. Anal.} {\bf 82} (1989), no.~2, 259--295.
\bibitem[Bo]{Bo} E. B. Bogomolny, Stability of Classical Solutions, \emph{Sov. J. Nucl. Phys.} {\bf 24} (1976), 449.
\bibitem[CEFT]{CEFT} A. Cianchi, L. Esposito, N. Fusco, and C. Trombetti, A quantitative P\'olya-Szeg\"o{} principle, \emph{J. Reine Angew. Math.} {\bf 614} (2008), 153--189.
\bibitem[CJ]{CJ} M. Czubak and R.~L. Jerrard, Topological defects in the abelian Higgs model, \emph{Discrete Contin. Dyn. Syst.} {\bf 35} (2015), no.~5, 1933--1968.
\bibitem[Cl]{Cl} C.~B. Clemons, An existence and uniqueness result for symmetric vortices for the Ginzberg [Ginzburg]-Landau equations of superconductivity, \emph{J. Differential Equations} {\bf 157} (1999), no.~1, 150--162.
\bibitem[EG]{EG} L. C. Evans and R. F. Gariepy, \emph{Measure Theory and Fine Properties of Functions}, Revised Edition, CRC Press, 2015.
\bibitem[GL]{GL} V. L. Ginzburg, L. D. Landau, On the theory of superconductivity, \emph{Zh. Eksp. Teor. Fiz.} {\bf 20} (1950), 1064--1082.
\bibitem[Gr]{Gr} P. Grisvard, \emph{Elliptic problems in nonsmooth domains}, SIAM ed., Society for Industrial and Applied Mathematics, Philadelphia, PA, 2011.
\bibitem[GH]{GH} M. Ghomi and R.~E. Howard, Tangent cones and regularity of real hypersurfaces, \emph{J. Reine Angew. Math.} {\bf 697} (2014), 221--247.
\bibitem[GS]{GS} S.~J. Gustafson and I.~M. Sigal, The stability of magnetic vortices, \emph{Comm. Math. Phys.} {\bf 212} (2000), no.~2, 257--275.
\bibitem[JT]{JT} A. Jaffe, C. Taubes, \emph{Vortices and monopoles : structure of static gauge theories}, Rev. ed., Birkhäuser, Boston, 1980.
\bibitem[LL]{LL} E. H. Lieb and M. Loss, \emph{Analysis}, 2nd ed., American Mathematical Society, Providence, RI, 2001.
\bibitem[Lo]{Lo} S. \L ojasiewicz, Triangulation of semi-analytic sets, \emph{Ann. Scuola Norm. Sup. Pisa Cl. Sci.} (3) {\bf 18} (1964), 449--474.
\bibitem[Ma]{Ma} F. Maggi, \emph{Sets of Finite Perimeter and Geometric Variational Problems: An Introduction to Geometric Measure Theory}, Cambridge University Press, Cambridge, 2012.
\bibitem[Mu]{Mu} K. Murakami, Uniqueness of axisymmetric vortices in the magnetic Ginzburg--Landau equations, \href{https://arxiv.org/abs/2611.11360}{arXiv:2611.11360} (2026).
\bibitem[NO]{NO} H.~B.~Nielsen and P.~Olesen, Vortex-line models for dual strings, \emph{Nucl. Phys. B} {\bf 61} (1973), 45--61.
\bibitem[Pl]{Pl} B.~J. Plohr, The behavior at infinity of isotropic vortices and monopoles, \emph{J. Math. Phys.} {\bf 22} (1981), no.~10, 2184--2190.
\bibitem[Ri]{Ri} T. Rivi\`ere, Towards Jaffe and Taubes conjectures in the strongly repulsive limit, \emph{Manuscripta Math.} {\bf 108} (2002), no.~2, 217--273.
\bibitem[Sc]{Sc} R. Schneider, \emph{Convex Bodies: The Brunn--Minkowski Theory}, Cambridge University Press, Cambridge, 1993.
\bibitem[T1]{T1} C.~H. Taubes, Arbitrary $N$-vortex solutions to the first order Ginzburg-Landau equations, \emph{Comm. Math. Phys.} {\bf 72} (1980), no.~3, 277--292.
\bibitem[T2]{T2} C.~H. Taubes, On the equivalence of the first and second order equations for gauge theories, \emph{Comm. Math. Phys.} {\bf 75} (1980), no.~3, 207--227.
\bibitem[WW]{WW} J. Wei and Y.~Z. Wu, Local uniqueness of the magnetic Ginzburg-Landau equation, \emph{J. Elliptic Parabol. Equ.} {\bf 6} (2020), no.~1, 187--209.
\end{thebibliography}
\end{document}